\documentclass[11pt, letterpaper]{amsart}

\usepackage[backend=biber,style=numeric,autocite=inline,maxbibnames=999]{biblatex}

\AtBeginBibliography{\emergencystretch=2em}
\DeclareFieldFormat{postnote}{#1}			
\DeclareFieldFormat{multipostnote}{#1}		
\DeclareFieldFormat*{title}{\textit{#1}}
\DeclareFieldFormat{journaltitle}{#1\isdot}
\DeclareFieldFormat[article]{volume}{#1}
\DeclareFieldFormat[article]{number}{\bibstring{number}\addnbspace #1}
\DeclareFieldFormat[article]{pages}{#1}
\renewbibmacro*{in:}{\ifentrytype{article}{}{\printtext{\bibstring{in}\intitlepunct}}}
\renewbibmacro*{journal+issuetitle}{%
  \usebibmacro{journal}%
  \setunit*{\addspace}%
  \iffieldundef{series}{}{\printfield{series}\setunit{\addspace}}%
  \printfield{volume}%
  \setunit{\addspace}%
  \printtext[parens]{\usebibmacro{date}}%
  \setunit*{\addcomma\space}%
  \printfield{number}%
  \setunit*{\addcomma\space}%
  \printfield{eid}%
  \newunit}
\renewbibmacro*{note+pages}{%
  \ifentrytype{article}
    {\setunit{\addcomma\space}\printfield{pages}\newunit\printfield{note}}
    {\printfield{note}\setunit{\bibpagespunct}\printfield{pages}}%
  \newunit}

\DeclareSourcemap{
  \maps[datatype=bibtex]{
    \map{
      \step[fieldset=doi, null]		
      \step[fieldset=url, null]		
      \step[fieldset=urlyear, null]	
      \step[fieldset=issn, null]		
      \step[fieldset=isbn, null]		
    }
    \map{
      \pertype{article}
      \step[fieldset=eprint, null]
      \step[fieldset=eprinttype, null]
      \step[fieldset=eprintclass, null]
    }
  }
}

\usepackage{geometry}				
\usepackage{float} 
\usepackage{needspace} 

\usepackage{comment} 

\usepackage{array}
\usepackage{hyphenat}

\usepackage{manfnt} 
\reversemarginpar 

\usepackage[svgnames]{xcolor}

\usepackage{url}

\usepackage{footmisc}

\usepackage{amsmath}
\usepackage{amsthm}
\usepackage{amssymb}
\usepackage{stmaryrd}

\allowdisplaybreaks 

\usepackage{amscd}

\usepackage{accents}

\usepackage{tikz-cd}
\usetikzlibrary{decorations.markings}

\usepackage{bbm}

\usepackage{mathrsfs} 

\usepackage[OMLmathsfit]{isomath}

\usepackage{booktabs}
\usepackage{longtable}

\usepackage{leftindex}

\usepackage{enumitem}
\setlist{noitemsep}

\usepackage{stackengine}

\usepackage[colorlinks=true,
            linkcolor=blue!60!black,
            citecolor=green!40!black,
            urlcolor=blue!70!black]{hyperref}

\newtheoremstyle{exercise}
  {3pt} 
  {3pt} 
  {\small\rmfamily} 
  {
} 
  {\rmfamily\scshape} 
  {.} 
  {.5em} 
  {} 

\newtheoremstyle{newplain}
  {5pt}
  {5pt}
  {\itshape}
  {}
  {\rmfamily\scshape}
  { ---}
  {.5em}
  {}

\newtheoremstyle{newremark}
  {5pt}
  {5pt}
  {\rmfamily}
  {}
  {\rmfamily\scshape}
  { ---}
  {.5em}
  {}

\theoremstyle{newplain}
\newtheorem*{Theorem*}{Theorem} 
\newtheorem*{Hm}{$(\calH_m)$}

\theoremstyle{newplain}
\newtheorem{Theorem}{Theorem}
\newtheorem{Lemma}[Theorem]{Lemma}
\newtheorem{Corollary}[Theorem]{Corollary}
\newtheorem{Proposition}[Theorem]{Proposition}
\newtheorem{Conjecture}[Theorem]{Conjecture}
\newtheorem{Definition}[Theorem]{Definition}

\theoremstyle{newremark}

\newtheorem{Claim}[Theorem]{Claim}

\theoremstyle{exercise}

\numberwithin{Theorem}{section}

\newcommand{\N}{\mathbb{N}}

\newcommand{\Z}{\mathbb{Z}}

\newcommand{\R}{\mathbb{R}}

\newcommand{\RZP}{\mathbb{R}_{>0}}

\newcommand{\calA}{\mathscr{A}}
\newcommand{\calB}{\mathscr{B}}

\newcommand{\calD}{\mathscr{D}}
\newcommand{\calDDR}{\mathscr{D}^{\mathrm{dR}}}
\newcommand{\calDnucl}{\mathscr{D}^{\mathrm{nucl}}}

\newcommand{\calF}{\mathscr{F}}
\newcommand{\calFnucl}{\mathscr{F}^{\mathrm{nucl}}}
\newcommand{\calFb}{\mathscr{F}_{\mathrm{b}}}

\newcommand{\calH}{\mathscr{H}}
\newcommand{\calI}{\mathscr{I}}

\newcommand{\calL}{\mathscr{L}}
\newcommand{\calM}{\mathscr{M}}
\newcommand{\calN}{\mathscr{N}}

\newcommand{\calR}{\mathscr{R}}

\newcommand{\boldx}{\boldsymbol{x}}

\newcommand{\bF}{\mathbf{F}}

\newcommand{\bH}{\mathbf{H}}

\newcommand{\bM}{\mathbf{M}}

\newcommand{\bN}{\mathbf{N}}

\DeclareMathOperator{\rmcl}{\mathrm{cl}}          

\DeclareMathOperator{\rmdiv}{\mathrm{div}}            

\newcommand{\rmid}{\mathrm{id}}                       
\DeclareMathOperator{\rmLip}{Lip}            
\newcommand{\rmLipb}{\rmLip_{\mathrm{b}}}

\DeclareMathOperator{\rmsign}{\mathrm{sign}}          
\DeclareMathOperator{\rmspan}{\mathrm{span}}          
\DeclareMathOperator{\rmspt}{\mathrm{spt}}            

\newcommand{\ind}{\mathbbm{1}}

\def\XXint#1#2#3{{%
\setbox0=\hbox{$#1{#2#3}{\int}$}
\vcenter{\hbox{$#2#3$}}\kern-.5\wd0}}

\newcommand{\wstarto}{\overset{\ast}{\rightharpoonup}}

\newcommand{\ie}{{\it i.e.}\ }
\newcommand{\eg}{{\it e.g.}\ }

\renewcommand{\leq}{\leqslant}
\renewcommand{\geq}{\geqslant}

\renewcommand{\subset}{\subseteq}

\makeatletter
\ifcsname phantomsection\endcsname
    \newcommand*{\qrr@gobblenexttocentry}[5]{}
\else
    \newcommand*{\qrr@gobblenexttocentry}[4]{}
\fi
\newcommand*{\addsubsection}{%
    \addtocontents{toc}{\protect\qrr@gobblenexttocentry}%
    \subsection}
\makeatother

\begin{document}



\title[]{Nuclear currents: A characterization of flat chains among metric currents via projective tensor products of Lipschitz-free spaces}

\author[Ph. Bouafia]{Philippe Bouafia}
\author[Th. De Pauw]{Thierry De Pauw}

\address{Fédération de Mathématiques FR3487 \\
  CentraleSupélec \\
  3 rue Joliot Curie \\
  91190 Gif-sur-Yvette \\
  France
}

\email{philippe.bouafia@centralesupelec.fr}

\address{Institute for Theoretical Sciences / School of Science, Westlake University\\
No. 600, Dunyu Road, Xihu District, Hangzhou, Zhejiang, 310030, China}

\email{thierry.depauw@westlake.edu.cn}




\begin{abstract}
We consider metric $m$-currents in a sense close to Lang's, without any finite mass assumption: multilinear functionals acting on $(m+1)$-tuples of Lipschitz functions, subject to locality and continuity axioms.
We call such a current nuclear if it can be written as an absolutely convergent series of products of weak* continuous linear functionals on Lipschitz functions, that is, if it belongs to the canonical image of a projective tensor product of Lipschitz-free spaces.
Our main result is that, in $\R^d$, nuclear metric $m$-currents are exactly the flat $m$-chains, the natural correspondence being a Banach space isomorphism.
By contrast, metric currents in $\R^d$ are characterized by membership in the corresponding injective tensor product together with the locality axiom.
In view of the recent disproof of the flat chain conjecture of Ambrosio and Kirchheim by Alberti, Bellettini, Marchese and Tak\'a\v{c}, the distinction between the two tensor products persists even for currents of finite mass in every dimension $2\leq m<d$.
The main analytical ingredient is an extension theorem for flat differential forms off the diagonal, subject to differential constraints arising from tensor-product duality.
Replacing the continuity axiom of Ambrosio and Kirchheim by the stronger requirement of nuclearity yields an alternative theory of metric currents in complete separable metric spaces.
Nuclear currents form a chain complex of Banach spaces and are preserved by pushforwards under Lipschitz maps.
All rectifiable metric currents are nuclear, so that the boundary rectifiability theorem, the closure and compactness theorems for integral currents, and the existence theorems for the integral Plateau problem are retained.
Moreover, Wenger's compactness theorem for integral currents in varying metric spaces yields convergence in the nuclear norm after suitable isometric embeddings.
Thus the resulting theory retains the principal geometric features of the Ambrosio--Kirchheim theory while satisfying the flat chain conjecture in every dimension in Euclidean space, with or without the finite mass condition.
\end{abstract}

\maketitle
%


\section{Introduction}
The theory of normal currents and flat chains of Federer and Fleming \cite{FF60,Federer1969} rests on the duality between currents and smooth differential forms, and therefore on the linear structure of $\R^d$.
Ambrosio and Kirchheim \cite{AmbrosioKirchheim2000} developed a theory of currents in complete metric spaces, following ideas of De Giorgi, where differential forms $f\,d\pi_1\wedge\cdots\wedge d\pi_m$ are replaced by formal $(m+1)$-tuples $(f,\pi_1,\dots,\pi_m)$ of Lipschitz functions.
A metric $m$-current is then a multilinear functional acting on such tuples, subject to a locality axiom, a continuity axiom and a finite mass condition.
Lang \cite{Lang2011} later dispensed with the finite mass condition.

The objects studied in this paper are close to Lang's.
Since the terminology varies in the literature, where the term ``metric current'' often implicitly includes the finite mass condition, we fix it at once.
Let $X$ be a complete separable metric space with a base point.
A metric $m$-current is an $(m+1)$-linear functional $T$ on $\rmLipb(X)\times\rmLip_0(X)^m$ satisfying a locality axiom and a joint sequential weak* continuity axiom (see \S\ref{subsec:metric}); no mass condition is imposed.
These currents form a Banach space $\calD_m(X)$.
We denote by $\calM_m(X) \subset \calD_m(X)$ the subspace of metric currents of finite mass, which is exactly the class introduced by Ambrosio and Kirchheim (\S\ref{subsec:metric}).

In Euclidean space, Ambrosio and Kirchheim showed that normal metric currents correspond exactly to the normal currents of Federer and Fleming.
This raises the question of which metric currents in $\R^d$ correspond to flat chains.
Ambrosio and Kirchheim conjectured that all metric currents of finite mass do.
This so-called flat chain conjecture is now settled in every dimension: it holds for $m = 0$ (see~\S\ref{subsec:Lipb}), $m = 1$ and $m = d$, and fails for $2\leq m<d$.
For $m = 1$, it was first proved by Schioppa~\cite{Sch16} using Alberti representations, that is, representations of measures as superpositions of measures carried by rectifiable curves.
Other proofs followed: one by Alberti, Bate and Marchese~\cite{ABM25}, based on the closability of differential operators, and several more direct ones, by Marchese and Merlo~\cite{MM26}, Arroyo-Rabasa and Bouchitt\'e~\cite{ARB25}, Bate, Caputo, Tak\'a\v{c}, Valentine and Wald~\cite{BCTVW25}, and the present authors~\cite{bouafia2026another}, some of which rely on Lipschitz-free spaces (see below).
For $m = d$, the conjecture follows from the structure theory of $\calA$-free measures of De Philippis and Rindler~\cite[Theorem~1.15]{DPR16}: the mass of a top-dimensional metric current of finite mass is absolutely continuous with respect to Lebesgue measure.
We provide another proof in~\S\ref{subsec:FCC}, using the representation of Lipschitz-free spaces by divergences of $L^1$ vector fields and a maximal function characterization of absolutely continuous measures due to Bru\`e, Nguyen and Stefani~\cite{BNS19}.
While the present manuscript was being finalized, Alberti, Bellettini, Marchese and Tak\'a\v{c}~\cite{ABMT26} disproved the flat chain conjecture in all the remaining dimensions, namely $2\leq m<d$, by constructing metric currents of finite mass that are not flat chains.
The analogous conjecture for currents without finite mass, formulated by Lang, had already been shown to fail by Tak\'a\v{c}~\cite{Takac2025}, except in the special cases $m = 0$ and $m = d = 1$.

The spaces $\rmLip_0(X)$ and $\rmLipb(X)$ are dual Banach spaces, whose canonical preduals are the Lipschitz-free spaces $\calF(X)$ and $\calFb(X)$, respectively (see \cite{GodefroyKalton2003,weaver2018lipschitz}).
Every elementary tensor $\alpha\otimes\beta_1\otimes\cdots\otimes\beta_m$ with $\alpha\in\calFb(X)$ and $\beta_i\in\calF(X)$ defines a multilinear functional
\[
  (f,\pi_1,\dots,\pi_m)\longmapsto\langle\alpha,f\rangle\,
  \langle\beta_1,\pi_1\rangle\cdots\langle\beta_m,\pi_m\rangle .
\]
We say that a metric current $T$ is nuclear if there exist elements $\alpha^{(k)}\in\calFb(X)$ and $\beta_i^{(k)}\in\calF(X)$ such that
\[
  \sum_{k=1}^\infty\|\alpha^{(k)}\|_{\calFb(X)}\,\|\beta_{1}^{(k)}\|_{\calF(X)}\cdots
  \|\beta_{m}^{(k)}\|_{\calF(X)}<\infty
\]
and
\[
  T(f,\pi_1,\dots,\pi_m)=\sum_{k=1}^\infty\langle\alpha^{(k)},f\rangle\,
  \langle\beta_1^{(k)},\pi_1\rangle\cdots\langle\beta_m^{(k)},\pi_m\rangle
\]
for all $f\in\rmLipb(X)$ and $\pi_1,\dots,\pi_m\in\rmLip_0(X)$.
Equivalently, $T$ lies in the image of the projective tensor product $\calFb(X)\hat\otimes_\pi\calF(X)^{\hat\otimes_\pi m}$ in the space of $(m+1)$-linear maps $\rmLipb(X)\times\rmLip_0(X)^m\to\R$.
The terminology is borrowed from the theory of nuclear multilinear forms.
Recall that a multilinear form on Banach spaces $E_0,\dots,E_m$ is nuclear if it can be written as $\sum_k \langle\alpha_0^{(k)},\cdot\rangle\cdots\langle\alpha_m^{(k)},\cdot\rangle$ with $\alpha_i^{(k)}\in E_i^*$ and $\sum_k\prod_i\|\alpha_i^{(k)}\|<\infty$.
Here the spaces $\rmLipb(X)$ and $\rmLip_0(X)$ are dual spaces, and we require the functionals to be weak* continuous, that is, to lie in the preduals $\calFb(X)$ and $\calF(X)$ rather than in the full duals.

The projective norm is the largest of the reasonable cross norms on the algebraic tensor product, so nuclearity is the most restrictive of the notions of this type that one can define through a tensor norm; moreover, nuclearity alone implies the joint sequential weak$^*$ continuity required of metric currents (Proposition~\ref{prop:nuclear-implies-continuous}).
Furthermore, nuclear currents form a Banach space $\calDnucl_{m}(X)$, and nuclearity is preserved by the boundary operator and by pushforward under Lipschitz maps.
This yields a chain complex of metric currents in an arbitrary complete separable metric space.

Tensor products have already been used in the study of metric currents.
Pankka and Soultanis \cite{PankkaSoultanis2020} use projective tensor products of spaces of Lipschitz functions to build a predual of the space of metric currents, in a different setting from ours, and tensor products also appear, though implicitly, in Tak\'a\v{c}'s work \cite{Takac2025}.

Another linear-analytic ingredient of our approach, the Lipschitz-free space $\calF(X)$, has also been related to metric currents, essentially in dimension one: the boundary $\partial T$ of a metric $1$-current $T$ of finite mass is an element of $\calF(X)$.
This observation underlies  several recent proofs of the one-dimensional flat chain conjecture, obtained independently and at about the same time.
It is shown in \cite{BCTVW25} that $T\mapsto\partial T$ induces an isomorphism from $\calM_1(X)/\ker\partial$ onto $\calF(X)$ (where $\calM_1(X)$ denotes the space of metric $1$-currents of finite mass) if and only if $X$ is quasiconvex, and Arroyo-Rabasa and Bouchitt\'e \cite{ARB25} also rely on Lipschitz-free spaces, as do the authors in \cite{bouafia2026another}.
Independently, the second author identified the Lipschitz-free space of a cube with a space of flat $0$-cycles \cite{DePauwCompactness}.

Our main result identifies nuclear currents in Euclidean space.
For $T\in\calD_m(\R^d)$ we denote by $C_m(T)$ the associated de Rham current, and by $\bF_m(\R^d)$ the Banach space of flat $m$-chains.

\begin{Theorem*}[A]
Let $1\leq m\leq d$.
A metric current $T\in\calD_m(\R^d)$ is nuclear if and only if $C_m(T)$ is a flat chain.
We denote by \[\Upsilon_m\colon\bF_m(\R^d)\to\calDnucl_{m}(\R^d)\] the resulting Banach space isomorphism; it is the inverse of (the restriction of) $C_m$.
\end{Theorem*}

Theorem~(A) thus characterizes flat chains using only the metric structure of $\R^d$.
Nuclearity is a purely analytic condition, expressed in terms of Lipschitz functions, their preduals and the projective tensor product, with no reference to differential forms, nor to approximation by polyhedral or normal currents.
No finite mass assumption is involved either.
Although the two notions coincide in $\R^d$, they are of a very different nature.
Nuclearity should be contrasted with the following property, shared by all metric currents.

\begin{Theorem*}[B]
Each metric current $T\in\calD_m(\R^d)$ belongs to the injective tensor product $\calFb(\R^d)\hat\otimes_\varepsilon\calF(\R^d)^{\hat\otimes_\varepsilon m}$.
Conversely, every multilinear functional in this injective tensor product that satisfies the locality axiom is a metric current.
\end{Theorem*}

Theorems~(A) and~(B) thus place flat chains and metric currents in $\R^d$ on either side of the gap between the projective and the injective tensor products, which are respectively the smallest and the largest of the reasonable tensor products.
The counterexamples of Tak\'a\v{c} to Lang's flat chain conjecture, and those of Alberti, Bellettini, Marchese and Tak\'a\v{c} to the flat chain conjecture of Ambrosio and Kirchheim, show that the locality axiom does not eliminate this gap, even in the presence of the finite mass axiom in intermediate dimensions.
Our characterization therefore singles out the additional analytical condition that distinguishes flat chains from general metric currents.
More precisely, if one retains the locality and finite mass axioms of Ambrosio and Kirchheim but replaces the joint sequential weak* continuity axiom by the stronger requirement of nuclearity, one recovers precisely the flat chains of finite mass in Euclidean space.
If one further dispenses with the finite mass axiom, one recovers all flat chains.
The resulting notion of current remains meaningful in an arbitrary complete separable metric space, without reference to an ambient linear structure.
In particular, nuclear currents form a chain complex of Banach spaces and are preserved by pushforwards under Lipschitz maps.

One might wonder whether strengthening the continuity axiom in this way results in losing some of the geometric objects for whose study the theory of Ambrosio and Kirchheim was developed.
This is not the case: we show in Section~\ref{sec:rectifiable} that every rectifiable metric current is nuclear, with its nuclear norm bounded by its mass times a dimensional constant.
In particular, the classes of integer rectifiable and integral currents are unchanged.

Thus, the boundary rectifiability theorem and the closure theorem of Ambrosio and Kirchheim~\cite{AmbrosioKirchheim2000}, as well as the existence theorems for the integral Plateau problem of Ambrosio and Kirchheim, Ambrosio and Schmidt~\cite{AmbrosioSchmidt2013}, and Wenger~\cite{Wenger2014}, retain their validity within our theory.
Furthermore, the comparison between the nuclear norm and the integral flat norm allows us to interpret Wenger's compactness theorem~\cite{Wenger2011} for integral currents in varying metric spaces as a compactness theorem in the nuclear norm, after suitable isometric embeddings.

Nuclearity thus appears to be the appropriate replacement for the continuity axiom when the objective is to extend the theory of Federer and Fleming's flat chains to metric spaces.

Several indications point to the projective tensor product as the right choice.
First, already at the level of multivectors, the mass norm on $\bigwedge_m\R^d$ is the quotient norm of the projective norm on $(\R^d)^{\hat\otimes_\pi m}$, see~\S\ref{subsec:mass}, and dually the comass norm on $\bigwedge^m\R^d$ is of injective type.
These are the natural norms of geometric measure theory.
The mass of a current, obtained by relaxing the area of polyhedral chains~\cite{Whitney1957,Federer1969}, is the integral of the mass norm of its orienting $m$-vector field.
The comass norm enters through calibrations, closed forms of comass at most one, which are used to certify that a current is mass-minimizing~\cite{Morgan1988}.

Second, the Riemann sums defining the integral $\int_a^b f\,d\pi$, when viewed as tensors acting on pairs $(f,\pi)$ of Lipschitz functions, converge not merely pointwise, but in the projective tensor norm.
This observation is at the heart of the sewing argument leading to the identification of $\bF_1(\R)$ with the space of nuclear $1$-currents, see the proof of Theorem~\ref{thm:xi-nuclear} and the remark following it.

The main reason, however, lies in the structure of Lipschitz-free spaces over $\R^d$, which behave like $L^1$ spaces.
More precisely, $\calF(\R^d)$ is the quotient of $L^1(\R^d;\R^d)$ by the kernel of the divergence operator, every $\alpha\in\calF(\R^d)$ being of the form $\alpha=\operatorname{div}f$ with $\|\alpha\|_{\calF(\R^d)}=\inf \{ \|f\|_{L^1} : \alpha = \rmdiv f\}$; this is due to C\'uth, Kalenda and Kaplick\'y~\cite{cuth2017isometric} and to Godefroy and Lerner~\cite{godefroy2018some}, see also the second author~\cite{depauw2026divergence}.
Similarly, $\calFb(\R^d)$ is a quotient of $L^1(\R^d)\oplus_1L^1(\R^d;\R^d)$ (Theorem~\ref{thm:repr-Fb(R^d)}).
The projective tensor product is well adapted to both features.
It respects $L^1$ spaces, since $L^1(\mu)\hat\otimes_\pi L^1(\nu) \equiv L^1(\mu\times\nu)$ isometrically for $\sigma$-finite measure spaces (Theorem~\ref{thm:L1tensor}), and it respects quotients, since the projective tensor product of quotient maps is again a quotient map.
Consequently, $\calFb(\R^d)\hat\otimes_\pi\calF(\R^d)^{\hat\otimes_\pi m}$ is itself a quotient of an $L^1$ space over $(\R^d)^{m+1}$, by a subspace defined by divergence constraints acting separately in each variable, and its dual is the space $\bH^{m,d}$ of flat forms subject to the dual constraints.
By contrast, the injective tensor product does not preserve quotients, nor does it respect $L^1$ spaces (it does, however, preserve subspaces, and $C(K)\hat{\otimes}_{\varepsilon} C(L) = C(K \times L)$).
Flat chains admit a description of the same kind: by a classical result of Federer, $\bF_m(\R^d)$ is a quotient of $L^1(\R^d;\bigwedge_m\R^d)\oplus_1L^1(\R^d;\bigwedge_{m+1}\R^d)$ (Theorem~\ref{thm:flat-chains-representation}).
Theorem~(A) may therefore be viewed as an isomorphism between a quotient of an $L^1$ space over $\R^d$ and a closed subspace of a quotient of an $L^1$ space over $(\R^d)^{m+1}$, the closed subspace being determined by the locality axiom.

We proceed by duality, in the spirit of our previous work \cite{bouafia2026another} on the flat chain conjecture and of Tak\'a\v{c}~\cite{Takac2025}, who reformulates Lang's conjecture as a closed range problem; here, the analogous reformulation leads to a positive answer.
The proof of Theorem~(A) proceeds in four steps.

\smallskip
\noindent\textbf{(1) Representation of the dual.}
We identify the dual of the projective tensor product
\[
\calFb(\R^d)\hat\otimes_\pi\calF(\R^d)^{\hat\otimes_\pi m}
\]
with a subspace $\bH^{m,d}$ of the space of flat $m$-forms on $(\R^d)^{m+1}$ (Theorem~\ref{thm:duality}).
The defining constraints on these forms are that they be of type $(0,1,\dots,1)$ and that their exterior derivatives be of type $(1,1,\dots,1)$, where the type records the degree in each of the $m+1$ variables.
This identification also respects the weak* topologies.

\smallskip
\noindent\textbf{(2) Construction of the comparison map.}
Rather than constructing $\Upsilon_m$ directly, we construct its adjoint.
The diagonal map
\[
\Delta_m\colon\R^d\to(\R^d)^{m+1},\qquad x\longmapsto(x,\dots,x),
\]
induces a weak* continuous pullback operator
\[
\Delta_m^\#\colon\bH^{m,d}\to\bF^m(\R^d).
\]
Its preadjoint is a bounded operator
\[
\Upsilon_m\colon\bF_m(\R^d)\to\calFb(\R^d)\hat\otimes_\pi\calF(\R^d)^{\hat\otimes_\pi m}.
\]
We show that its image consists of local tensors and that $C_m\circ\Upsilon_m=\operatorname{id}$ (Theorem~\ref{thm:flat-nuclear}).
This already establishes that flat chains give rise to nuclear metric currents.

\smallskip
\noindent\textbf{(3) Closedness of the image.}
By the closed range theorem and the injectivity of $\Upsilon_m$, the closedness of its image is equivalent to the surjectivity of $\Delta_m^\#$.
This amounts to an extension problem: given a flat $m$-form $\omega$ on $\R^d$, we must find a flat form $\eta\in\bH^{m,d}$ on $(\R^d)^{m+1}$ such that
\[
\Delta_m^\#\eta=\omega.
\]
The difficulty lies in satisfying the constraints defining $\bH^{m,d}$.
We provide a positive answer to this extension problem in Theorem~\ref{thm:DeltaSharpSurjective}.

\smallskip
\noindent\textbf{(4) Identification of the image.}
Finally, we use regularization to show that every nuclear metric current is the limit, in the projective norm, of metric currents associated with normal currents.
Since the latter belong to the image of $\Upsilon_m$, and since this image is closed, every nuclear metric current belongs to it.
This completes the proof of Theorem~(A).

Step (3) is the essential analytical difficulty of the paper.
Its proof proceeds by induction on $m$ and combines Calder\'on--Zygmund theory with an explicit construction of potentials.
More precisely, we establish a stronger statement in which $\|\eta\|_\infty$ and $\|d\eta\|_\infty$ are controlled separately by $\|\omega\|_\infty$ and $\|d\omega\|_\infty$, respectively.
We first decompose $\omega=\alpha+\beta$, where $\alpha$ is closed and the total derivative $D\beta$ has bounded mean oscillation, with appropriate quantitative bounds.
This decomposition relies on de Rham's regularization homotopy formula~\cite[Chapter~III, \S~15, Theorem~12]{deRham1984}, for which we establish quantitative estimates adapted to our extension problem.
The closed part is handled by applying the induction hypothesis to a primitive and then taking the exterior derivative, with a separate argument in top degree.
The BMO estimate for the remaining part substitutes for a generally unavailable Lipschitz estimate.

To extend $\beta$, we construct a scalar potential by pairing the oriented multivector of a simplex with a mollification of $\beta$ at its barycenter, at a scale equal to the distance from the diagonal.
The desired extension is obtained by taking suitable mixed derivatives of this potential after introducing a cutoff.
The crucial cancellation in the highest-order mixed derivatives is revealed by separating an affine approximation of the mollified form from its remainder, the latter being controlled by BMO estimates.
Finally, a weak* approximation argument allows us to pass from smooth compactly supported forms to arbitrary flat forms.
The proof of the extension theorem is the technical core of the paper, and was obtained with the help of AI; see Appendix~\ref{appendix:B} for the AI disclosure statement.

The paper is organized as follows.
Section~\ref{sec:preliminaries} collects preliminaries on tensor products of Banach spaces, flat chains and flat forms, Lipschitz-free spaces, and the Fourier transform.
Section~\ref{sec:nuclear} introduces nuclear metric currents and establishes their basic properties.
Section~\ref{sec:nuclear-flat} describes the dual space of $\calFb(\R^d) \hat\otimes_\pi \calF(\R^d)^{\hat\otimes_\pi m}$, constructs $\Upsilon_m$, and proves Theorems (A) and (B) (Theorems~\ref{thm:main} and~\ref{thm:caracDm} in the body of the paper, respectively).
It concludes with a discussion of the flat chain conjecture, including an alternative proof in top dimension and consequences of the recent counterexamples in intermediate dimensions.
Section~\ref{sec:proofDelta} is devoted to proving the surjectivity of $\Delta_m^\#$.
Finally, Section~\ref{sec:rectifiable} establishes the nuclearity of rectifiable metric currents in arbitrary complete separable metric spaces and discusses its consequences for boundary rectifiability, the integral Plateau problem and compactness in the nuclear norm.

\subsection*{Acknowledgments}
The authors thank Sheldon Dantas and Luis C.~Garc\'{\i}a-Lirola for an illuminating discussion on injective tensor products of Lipschitz-free spaces.

\section{Preliminaries}
\label{sec:preliminaries}

\subsection{Notation}
\label{subsec:notation}
In general, we try to introduce notation as we go along; most of it is standard.
A reader who does not read the article linearly may consult the table of notation in Appendix~\ref{appendix:a}.
The dimension of the ambient Euclidean space is denoted by $d$, and currents have dimension $0 \leq m \leq d$.
When using the duality bracket $\langle \cdot, \cdot \rangle$, the dual space is placed in second position.
The (outer) Lebesgue measure on $\R^d$ is denoted by $\calL^d$, and ``measurable'', unless otherwise stated, means Lebesgue measurable.
The Euclidean norm of $\R^d$ is written $| \cdot |$.
In a metric space, $B(x, r)$ denotes the closed ball with center $x$ and radius $r$.
We denote by $\alpha(d)=\calL^d(B(0,1))$ the Lebesgue measure of the unit ball in $\R^d$.
Also, the  closed unit ball of a Banach space $E$ is denoted by $B_E$.
The dual space of $E$ is denoted by $E^*$; it is equipped with the operator norm $\|x^*\|_{E^*} := \sup \{ \langle x, x^*\rangle : x \in B_E\}$.

For smoothing purposes, we let $\rho \colon \R^d \to \R$ be a nonnegative $C^\infty$ function supported in $B(0, 1)$ and such that $\int_{\R^d} \rho \, d\calL^d = 1$.
We also assume that $\rho$ is radially symmetric; this assumption is used only in the proof of Lemma~\ref{lem:52}.
Elsewhere, only evenness is needed, in particular in Lemma~\ref{lem:estimBMO}.
For every $\varepsilon > 0$, we define the rescaled kernel $\rho_\varepsilon \colon x \mapsto \varepsilon^{-d} \rho(x / \varepsilon)$.

Unless otherwise stated, $C$ denotes a positive constant depending only on $d$ (and, where relevant, on other parameters), whose value may change from one occurrence to the next.
\space

\subsection{Topological tensor products}
\label{subsec:tensor}
Let $E_0, \dots, E_m$ be Banach spaces.
The algebraic tensor product $E_0 \otimes \cdots \otimes E_m$ can be equipped with several natural norms; among these, we will make use of the \emph{injective norm} $\| \cdot \|_\varepsilon$ and the \emph{projective norm} $\| \cdot \|_\pi$.
We refer the reader to~\cite{Ryan2002} for a comprehensive treatment of tensor norms on Banach spaces.
To define the injective tensor product, observe first that there is a canonical map
\begin{equation}
\label{eq:iota}
\iota \colon E_0 \otimes \cdots \otimes E_m \to L(E_0^*, \dots, E_m^* ; \R)
\end{equation}
sending each elementary tensor $x_0 \otimes \cdots \otimes x_m$ to the $(m+1)$-linear form
\[
\iota(x_0 \otimes \cdots \otimes x_m)(x_0^*, \dots, x_m^*) = \langle x_0, x_0^* \rangle \cdots \langle x_m, x_m^* \rangle.
\]
We equip $L(E_0^*, \dots, E_m^*; \R)$ with the norm
\[
\|T\|_{L(E_0^*, \dots, E_m^*; \R)} = \sup \left\{ |T(x_0^*, \dots, x_m^*)| : \|x_k^*\| \leq 1 \text{ for all } k \in \{0, \dots, m\} \right\}.
\]
The injective norm on $E_0 \otimes \cdots \otimes E_m$ is the unique norm making $\iota$ an isometry, \ie $\|u\|_\varepsilon = \| \iota(u)\|_{L(E_0^*, \dots, E_m^*; \R)}$.
We write $E_0 \otimes_\varepsilon \cdots \otimes_\varepsilon E_m$ for the normed space $(E_0 \otimes \cdots \otimes E_m, \| \cdot \|_\varepsilon)$, and $E_0 \hat\otimes_\varepsilon \cdots \hat\otimes_\varepsilon E_m$ for its completion.
The map \eqref{eq:iota} extends by density to a map, still denoted
\begin{equation}
\label{eq:iota2}
\iota \colon E_0 \hat\otimes_\varepsilon \cdots \hat\otimes_\varepsilon E_m \to L(E_0^*, \dots, E_m^*; \R),
\end{equation}
that is an isometry onto its image.

On the other hand, the projective norm on $E_0 \otimes \cdots \otimes E_m$ is defined by
\[
\|u\|_\pi = \inf \sum_{k = 1}^n \|x_0^{(k)}\| \cdots \|x_m^{(k)}\|,
\]
where the infimum is taken over all finite decompositions $u = \sum_{k = 1}^n x_0^{(k)} \otimes \cdots \otimes x_m^{(k)}$.
This is indeed a norm on $E_0 \otimes \cdots \otimes E_m$, see \cite[Proposition~2.1]{Ryan2002}.
We write $E_0 \otimes_\pi \cdots \otimes_\pi E_m$ for the normed linear space $(E_0 \otimes \cdots \otimes E_m, \|\cdot\|_\pi)$, and $E_0 \hat\otimes_\pi \cdots \hat\otimes_\pi E_m$ for its completion.
It is straightforward to check that $\| u \|_\varepsilon \leq \|u \|_\pi$ for all $u \in E_0 \otimes \cdots \otimes E_m$; consequently, the identity on $E_0 \otimes \cdots \otimes E_m$ extends to a canonical continuous map
\begin{equation}
  \label{eq:J}
J \colon E_0 \hat\otimes_\pi \cdots \hat\otimes_\pi E_m \to E_0 \hat\otimes_\varepsilon \cdots \hat\otimes_\varepsilon E_m.
\end{equation}

The main virtue of the projective tensor product is that it linearizes continuous multilinear maps.
Namely, given a continuous $(m+1)$-linear map $T \in L(E_0, \dots, E_m ; Z)$ with values in a Banach space $Z$, there is a unique bounded linear operator $\tilde T \colon E_0 \hat\otimes_\pi \cdots \hat\otimes_\pi E_m \to Z$ making the following diagram commute:
\[
\begin{tikzcd}
E_0 \times \cdots \times E_m \arrow[r, "\otimes"] \arrow[rd, "T"'] & E_0 \hat\otimes_\pi \cdots \hat\otimes_\pi E_m \arrow[d, "\tilde T"] \\
& Z
\end{tikzcd}
\]
where $\otimes \colon E_0 \times \cdots \times E_m \to E_0 \hat\otimes_\pi \cdots \hat\otimes_\pi E_m$ denotes the canonical $(m+1)$-linear map $(x_0, \dots, x_m) \mapsto x_0 \otimes \cdots \otimes x_m$.
Moreover, the operator norm of $\tilde T$ agrees with
\[
\|T\| = \sup \left\{ \|T(x_0, \dots, x_m)\| : \|x_k\| \leq 1 \text{ for all } k \in \{0, \dots, m\}\right\},
\]
see~\cite[Theorem~2.9]{Ryan2002}.
Taking $Z = \R$, this correspondence $T \leftrightarrow \tilde T$ is an isometric isomorphism, so that the dual space of $E_0 \hat\otimes_\pi \cdots \hat\otimes_\pi E_m$ is identified with $L(E_0, \dots, E_m; \R)$.

The projective tensor product construction is functorial.
If $T_i \colon E_i \to Z_i$, $0 \leq i \leq m$, are bounded linear operators, they induce a bounded linear operator
\[
T_0 \otimes_\pi \cdots \otimes_\pi T_m \colon E_0 \hat\otimes_\pi \cdots \hat\otimes_\pi E_m \to Z_0 \hat\otimes_\pi \cdots \hat\otimes_\pi Z_m,
\]
obtained by linearizing the continuous multilinear map $(x_0, \dots, x_m) \mapsto T_0(x_0) \otimes \cdots \otimes T_m(x_m) \in Y_0 \hat\otimes_\pi \cdots \hat\otimes_\pi Y_m$ via the universal property of the projective tensor product.

The following representation result will prove useful at several points.
Its proof can be found in~\cite[Proposition~2.8]{Ryan2002}.
\begin{Proposition}
\label{prop:series-representation}
    Every $u \in E_0 \hat\otimes_\pi \cdots \hat\otimes_\pi E_m$ can be written as an absolutely convergent series
    \begin{equation}
        \label{eq:representation-u}
    u = \sum_{k=1}^\infty x_0^{(k)} \otimes \cdots \otimes x_m^{(k)}, \qquad \sum_{k=1}^\infty \|x_0^{(k)}\| \cdots \|x_m^{(k)}\| < \infty,
    \end{equation}
    and
    \[
    \|u\|_\pi = \inf \sum_{k=1}^\infty \|x_0^{(k)}\| \cdots \|x_m^{(k)}\|,
    \]
    where the infimum is taken over all such representations of $u$.
\end{Proposition}

Because the map $\iota$ in~\eqref{eq:iota2} is an isometry, we adopt the convention, throughout the entire article, that the injective tensor product $E_0 \hat\otimes_\varepsilon \cdots \hat\otimes_\varepsilon E_m$ is a subspace of $L(E_0^*, \dots, E_m^*; \R)$.
In particular, we warn the reader that elementary tensors $x_0 \otimes \cdots \otimes x_m$ will be regarded as multilinear forms.

The canonical map $J$, however, need not be injective in general.
It is nevertheless injective in most cases of interest, by the following well-known proposition.
We include a proof because, in its multilinear version, this result is difficult to locate in the literature.
Recall that a Banach space $E$ has the \emph{approximation property} if, for every compact set $K \subset E$ and every $\varepsilon > 0$, there is a finite-rank operator $P \colon E \to E$ such that $\|P(x) - x\| \leq \varepsilon$ for all $x \in K$.

\begin{Proposition}
\label{prop:J-injective}
    The canonical map $J \colon E_0 \hat\otimes_\pi \cdots \hat\otimes_\pi E_m \to E_0 \hat\otimes_\varepsilon \cdots \hat\otimes_\varepsilon E_m$ is injective if $E_1, \dots, E_m$ have the approximation property.
\end{Proposition}
\begin{proof}
    Let $u \in E_0 \hat\otimes_\pi \cdots \hat\otimes_\pi E_m$ be such that $J(u) = 0$.
    By Proposition~\ref{prop:series-representation}, we may represent $u$ as an absolutely convergent series of the type~\eqref{eq:representation-u}, and there is no loss of generality in assuming that $\sum_{k=1}^\infty \|x_0^{(k)}\| < \infty$ (by rescaling) and that, for all $i \neq 0$, $\|x_i^{(k)}\| \leq 1$ for all $k$ and $x_i^{(k)} \to 0$ as $k \to \infty$.
    Here we use the elementary fact that, given an absolutely convergent series $\sum_k a_k$, one can find a sequence $b_k\geq1$ increasing to infinity such that $\sum_k b_k|a_k|$ is still convergent (applied to the products of the norms, with the rescaling factors distributed among the $m$ remaining factors).

    The equality $J(u) = 0$ means that
    \begin{equation}
    \label{eq:J(u)=0}
    \sum_{k=1}^\infty \langle x_0^{(k)}, x_0^* \rangle \cdots \langle x_m^{(k)}, x_m^* \rangle = 0
    \end{equation}
    for all choices of $x_0^*, \dots, x_m^*$.
    Next, for $1 \leq i \leq m$, we define the compact sets
    \[
    K_i = \rmcl \{ x_i^{(k)} : k \geq 1\}.
    \]
    Let $\varepsilon > 0$.
    Invoking the approximation property of $E_i$, we find finite-rank operators $P_i \colon E_i \to E_i$ such that $\|P_i(x) - x\|\leq \varepsilon$ for all $x \in K_i$.
    In particular, $\|P_i(x_i^{(k)}) - x_i^{(k)}\| \leq \varepsilon$ for all $k \geq 1$ and all $1 \leq i \leq m$.

    We aim to show that $u = 0$ by proving that $\langle u, T \rangle = 0$ for every $T$ in the dual space $L(E_0, \dots, E_m; \R)$ of $E_0 \hat\otimes_\pi \cdots \hat\otimes_\pi E_m$.
    Since each $P_i$ has finite rank, it can be written as $P_i(\cdot) = \sum_j \langle \cdot, y_{i,j}^*\rangle e_{i,j}$ for finitely many $y_{i,j}^* \in E_i^*$ and $e_{i,j} \in E_i$; expanding $T(x_0^{(k)}, P_1(x_1^{(k)}), \dots, P_m(x_m^{(k)}))$ multilinearly in this way and summing over $k$, \eqref{eq:J(u)=0} yields
    \[
    \sum_{k=1}^\infty T\bigl(x_0^{(k)}, P_1(x_1^{(k)}), \dots, P_m(x_m^{(k)})\bigr) = 0.
    \]
    One has
    \begin{align*}
    \langle u, T \rangle & = \sum_{k=1}^\infty T(x_0^{(k)}, x_1^{(k)} , \dots, x_m^{(k)}) \\
    & = \sum_{k=1}^\infty \left( T(x_0^{(k)}, x_1^{(k)} , \dots, x_m^{(k)}) - T(x_0^{(k)}, P_1(x_1^{(k)}) , \dots, P_m(x_m^{(k)}))\right)
    \end{align*}
    so that
    \[
    \left|  \langle u, T \rangle \right| \leq
    \sum_{k=1}^\infty \left|T(x_0^{(k)}, x_1^{(k)} , \dots, x_m^{(k)}) - T(x_0^{(k)}, P_1(x_1^{(k)}) , \dots, P_m(x_m^{(k)}))\right|.
    \]
    Moreover, for all $k \geq 1$, writing $T(x_0^{(k)}, x_1^{(k)}, \dots, x_m^{(k)}) - T(x_0^{(k)}, P_1(x_1^{(k)}), \dots, P_m(x_m^{(k)}))$ as a telescoping sum, we obtain
    \begin{multline*}
    \left|T(x_0^{(k)}, x_1^{(k)}, \dots, x_m^{(k)}) - T(x_0^{(k)}, P_1(x_1^{(k)}), \dots, P_m(x_m^{(k)}))\right| \\
    \begin{aligned}
    & \leq \sum_{i=1}^m \left|T\bigl(x_0^{(k)}, P_1(x_1^{(k)}), \dots, P_{i-1}(x_{i-1}^{(k)}), x_i^{(k)} - P_i(x_i^{(k)}), x_{i+1}^{(k)}, \dots, x_m^{(k)}\bigr)\right| \\
    & \leq m\, \varepsilon (1 + \varepsilon)^{m-1} \|T\| \, \|x_0^{(k)}\|,
    \end{aligned}
    \end{multline*}
    where the last inequality uses $\|x_i^{(k)}\| \leq 1$ for $i \neq 0$, $\|x_i^{(k)} - P_i(x_i^{(k)})\| \leq \varepsilon$ and $\|P_i(x_i^{(k)})\| \leq \|x_i^{(k)}\| + \varepsilon \leq 1 + \varepsilon$.

    Summing over $k \geq 1$, we get
    \[
    |\langle u, T \rangle| \leq m \varepsilon (1 + \varepsilon)^{m-1} \|T\| \sum_{k=1}^\infty \| x_0^{(k)} \|,
    \]
    and letting $\varepsilon \to 0$ we conclude that $\langle u, T \rangle = 0$.
\end{proof}

We also mention the important fact that the projective tensor product construction respects $L^1$ spaces, in the following sense.
We include a proof below for the reader's convenience.

\begin{Theorem}
\label{thm:L1tensor}
Let $(A, \calA, \mu)$ and $(B, \calB, \nu)$ be two $\sigma$-finite measure spaces.
The canonical bilinear map
\begin{equation}
    \label{eq:L1bilinear}
L^1(A, \calA, \mu) \times L^1(B, \calB, \nu) \to L^1(A \times B, \calA \otimes \calB, \mu \times \nu),
\end{equation}
sending $(f, g)$ to the map $(x, y) \mapsto f(x)g(y)$, induces an isometric isomorphism
\begin{equation}
\label{eq:L1tensor}
L^1(A, \calA, \mu) \hat\otimes_\pi L^1(B, \calB, \nu) \to L^1(A \times B, \calA \otimes \calB, \mu \times \nu).
\end{equation}
\end{Theorem}

\begin{proof}
    Let $\Xi$ denote the map in~\eqref{eq:L1tensor}.
    Since $\|\Xi(f\otimes g)\|_{L^1(A\times B)}=\|f\|_1\|g\|_1$ for all $f\in L^1(A)$, $g\in L^1(B)$ (by the Fubini theorem), the bilinear map in~\eqref{eq:L1bilinear} --- and hence $\Xi$ --- has norm one.

    Let $S_A\subset L^1(A)$ and $S_B\subset L^1(B)$ denote the (dense) subspaces of integrable simple functions.
    Every $u\in S_A\otimes S_B$ can be written, after refining to a common partition on each side, as
    \[
    u=\sum_{i\in I}\sum_{j\in J}\lambda_{i,j}\,\ind_{A_i}\otimes\ind_{B_j},
    \]
    where $(A_i)_{i\in I}$ and $(B_j)_{j\in J}$ are finite families of pairwise disjoint measurable sets of finite measure.
    The rectangles $A_i\times B_j$ are then pairwise disjoint, so
    \[
    \|\Xi(u)\|_{L^1(A\times B)}=\sum_{i,j}|\lambda_{i,j}|\,\mu(A_i)\nu(B_j)\geq\|u\|_\pi.
    \]
    Together with $\|\Xi(u)\|_{L^1(A\times B)}\leq\|\Xi\|\,\|u\|_\pi=\|u\|_\pi$, this shows that $\Xi$ is isometric on $S_A\otimes S_B$.
    Since $S_A\otimes S_B$ is dense in $L^1(A)\hat\otimes_\pi L^1(B)$ and $\Xi(S_A\otimes S_B)$ is dense in $L^1(A \times B)$, the map $\Xi$ is an isometric isomorphism.
\end{proof}
Theorem~\ref{thm:L1tensor} follows in fact from a more general result due to Grothendieck: for any Banach space $E$, the projective tensor product $L^1(A, \calA, \mu) \hat\otimes_\pi E$ is isometrically isomorphic to the space $L^1((A, \calA, \mu); E)$ of $E$-valued Bochner-integrable functions; see~\cite[Section~2.3]{Ryan2002}.
\space

\subsection{Mass and comass}
\label{subsec:mass}
For each integer $m \geq 0$, let $\bigwedge_m \R^d$ and $\bigwedge^m \R^d$ denote the spaces of $m$-vectors and $m$-covectors of $\R^d$, respectively (see \cite[1.3.1 and 1.4.1]{Federer1969}); these two spaces are dual to one another.
We equip them with the following pair of dual norms, introduced by Whitney \cite[Chapter~1, \S{}13]{Whitney1957}.
When $m=0$, we identify $\bigwedge_0\R^d$ and $\bigwedge^0\R^d$ with $\R$ and equip both spaces with the absolute value norm.
When $m\geq1$, the \emph{mass} of $\xi \in \bigwedge_m \R^d$ is
\[
\| \xi \| = \inf \left\{ \sum_{k=1}^n | x_1^{(k)} | \cdots | x_m^{(k)} | : \xi = \sum_{k=1}^n x_1^{(k)} \wedge \cdots \wedge x_m^{(k)} \right\},
\]
and the \emph{comass} of $\omega \in \bigwedge^m \R^d$ is
\[
\| \omega \| = \sup \left\{ \left| \langle x_1 \wedge \cdots \wedge x_m, \omega \rangle \right| : x_1, \dots, x_m \in B(0, 1) \right\}.
\]
The choice of the mass and comass norms is not essential: all norms on a finite-dimensional space are equivalent, so replacing them by other norms would only change constants depending on $d$ and $m$.
Some isometric isomorphisms would become mere isomorphisms, which is harmless for our purposes.
This choice is nevertheless the natural one in geometric measure theory, and it also provides a weak signal that the nuclear metric currents defined in \S\ref{subsec:metric} will have better geometric properties.
Indeed, the mass norm is of projective type, except that it is defined on an alternating product rather than a tensor product; dually, the comass norm is of injective type.
This is consistent with the fact that nuclear metric currents are closely related to projective tensor products of Lipschitz-free spaces (see \S\ref{subsec:LFspaces}).

\subsection{Flat chains in Euclidean space}
\label{subsec:flat_chains}
Let $C^\infty_c(\R^d ; \bigwedge^m \R^d)$ be the linear space of smooth, compactly supported differential $m$-forms.
A \emph{de Rham $m$-current} is a continuous linear form $\boldsymbol{T} \colon C^\infty_c(\R^d ; \bigwedge^m \R^d) \to \R$, where $C^\infty_c(\R^d ; \bigwedge^m \R^d)$ is equipped with the locally convex topology of ``test differential $m$-forms'' described in~\cite[4.1.1]{Federer1969}.
The de Rham currents are most often called Federer--Fleming currents in the geometric measure theory literature.
The linear space of de Rham $m$-currents over $\R^d$ will be denoted $\calDDR_m(\R^d)$.
Throughout the article, we adopt the convention of writing de Rham currents in boldface, to distinguish them from metric currents.

The \emph{mass} of a de Rham current $\boldsymbol{T}$ is defined by
\begin{equation}
    \label{eq:mass(T)}
\bM(\boldsymbol{T}) = \sup \left\{ \boldsymbol{T}(\omega) : \omega \in C^\infty_c(\R^d; {\textstyle \bigwedge}^m \R^d) \text{ and } \| \omega(x) \| \leq 1 \text{ for all } x \in \R^d \right\}.
\end{equation}
We also note that any linear form $\boldsymbol{T} \colon C^\infty_c(\R^d; \bigwedge^m \R^d) \to \R$ for which the quantity~\eqref{eq:mass(T)} is finite is automatically a de Rham current, \ie continuous on $C^\infty_c(\R^d; \bigwedge^m \R^d)$.

The condition $\bM(\boldsymbol{T}) < \infty$ implies, moreover, that there exist a unique finite Borel measure $\| \boldsymbol{T} \|$ on $\R^d$ and a Borel measurable $m$-vector field $\vec{\boldsymbol{T}} \colon \R^d \to \bigwedge_m \R^d$, unique up to $\|\boldsymbol{T}\|$-a.e.\ equality, such that
\[
\boldsymbol{T}(\omega) = \int_{\R^d} \langle \vec{\boldsymbol{T}}, \omega \rangle \, d\| \boldsymbol{T} \|
\]
for all $\omega \in C^\infty_c(\R^d; \bigwedge^m \R^d)$, and
\[
\|\vec{\boldsymbol{T}}(x)\|=1\qquad\text{for $\|\boldsymbol{T}\|$-a.e.\ $x$}.
\]
Moreover, $\bM(\boldsymbol{T})=\|\boldsymbol{T}\|(\R^d)$.
These assertions follow from a vector-valued version of the Riesz representation theorem and polar decomposition.

Conversely, an integrable $m$-vector field $\xi \in L^1(\R^d; \bigwedge_m \R^d)$ defines an $m$-current of finite mass, denoted $\calL^d \wedge \xi$, by
\begin{equation}
\label{eq:Ldwedgexi}
(\calL^d \wedge \xi)(\omega) = \int_{\R^d} \langle \xi, \omega \rangle \, d\calL^d
\end{equation}
for all $\omega \in C^\infty_c(\R^d; \bigwedge^m \R^d)$.
Its mass is
\[
\bM(\calL^d \wedge \xi) = \int_{\R^d} \| \xi \| \, d\calL^d.
\]
When $m \geq 1$, we define the \emph{boundary} of $\boldsymbol{T}$ to be the de Rham $(m-1)$-current $\boldsymbol{\partial T}$ given by $\boldsymbol{\partial T}(\omega) = \boldsymbol{T}(d\omega)$.

We define the \emph{normal mass} of a de Rham $m$-current $\boldsymbol{T}$ by
\[
\bN(\boldsymbol{T}) = \begin{cases}
    \bM(\boldsymbol{T}) & \text{if } m = 0, \\
    \bM(\boldsymbol{T}) + \bM(\boldsymbol{\partial T}) & \text{if } m \geq 1.
\end{cases}
\]
A de Rham current $\boldsymbol{T}$ is called \emph{normal} whenever $\bN(\boldsymbol{T}) < \infty$.
The space of normal $m$-currents is denoted $\bN_m(\R^d)$.
It is a Banach space under the norm $\bN$.

The flat norm of a differential form $\omega \in C^\infty_c(\R^d; \bigwedge^m \R^d)$ is defined by
\[
\|\omega\|_{\mathrm{flat}} = \max \left\{ \| \omega\|_\infty, \| d \omega \|_\infty \right\}.
\]
The flat norm of a de Rham $m$-current $\boldsymbol{T}$ is
\[
\bF(\boldsymbol{T}) = \sup \{\boldsymbol{T}(\omega) : \omega \in {\textstyle C^\infty_c(\R^d; \bigwedge^m \R^d)} \text{ and } \| \omega \|_{\mathrm{flat}} \leq 1 \}.
\]
Reasoning as in~\cite[4.1.12]{Federer1969}, one shows that
\[
\bF(\boldsymbol{T}) = \inf \left\{ \bM(\boldsymbol{R}) + \bM(\boldsymbol{S}) : \boldsymbol{T} = \boldsymbol{R} + \boldsymbol{\partial S} \right\}.
\]
Finally, we say that a de Rham $m$-current $\boldsymbol{T}$ is a \emph{flat $m$-chain} if there is a sequence $(\boldsymbol{T}_n)$ in $\bN_m(\R^d)$ such that $\bF(\boldsymbol{T}_n - \boldsymbol{T}) \to 0$.
We write $\bF_m(\R^d)$ for the linear space of flat $m$-chains; this space is complete under the $\bF$ norm.
Note that the mere finiteness of $\bF(\boldsymbol{T})$ is not sufficient to guarantee that $\boldsymbol{T}$ is a flat chain.

The current $\calL^d \wedge \xi$ defined in~\eqref{eq:Ldwedgexi} is an example of a flat $m$-chain.
Indeed, if $\xi_\varepsilon = \xi * \rho_\varepsilon$ denotes the mollification of $\xi$, then $\calL^d \wedge \xi_\varepsilon$ is a normal current, and
\[
\bF(\calL^d \wedge \xi_\varepsilon - \calL^d \wedge \xi) \leq \bM(\calL^d \wedge \xi_\varepsilon - \calL^d \wedge \xi) = \| \xi_\varepsilon - \xi \|_{L^1} \xrightarrow[\varepsilon \to 0]{} 0.
\]

For a de Rham $m$-current $\boldsymbol{T}$ and $\varepsilon > 0$, the \emph{regularization} of $\boldsymbol{T}$ is the de Rham $m$-current $\boldsymbol{T} * \rho_\varepsilon$ defined by
\[
(\boldsymbol{T} * \rho_\varepsilon)(\omega) := \boldsymbol{T}(\omega * \rho_\varepsilon),
\qquad \omega \in C^\infty_c(\R^d; {\textstyle \bigwedge^m \R^d}),
\]
where $\omega * \rho_\varepsilon$ is computed coefficientwise; it is indeed a de Rham current, since $\omega \mapsto \omega * \rho_\varepsilon$ is continuous on $C^\infty_c(\R^d; \bigwedge^m \R^d)$.
Since $\rho$ is even, this definition is consistent with the convolution of functions: $(\calL^d \wedge \xi) * \rho_\varepsilon = \calL^d \wedge (\xi * \rho_\varepsilon)$ for $\xi \in L^1(\R^d; \bigwedge_m \R^d)$.
Since the exterior derivative commutes with convolution, $\boldsymbol{\partial}(\boldsymbol{T} * \rho_\varepsilon) = (\boldsymbol{\partial T}) * \rho_\varepsilon$ when $m \geq 1$.

If $\boldsymbol{T}$ has finite mass, then $\boldsymbol{T} * \rho_\varepsilon$ is a normal current, even when $\boldsymbol{T}$ is not a flat chain.
Indeed, since the comass is a norm and $\rho_\varepsilon$ is a probability density, $\|(\omega * \rho_\varepsilon)\|_\infty \leq\|\omega\|_\infty$, whence $\bM(\boldsymbol{T} * \rho_\varepsilon) \leq \bM(\boldsymbol{T})$.
Moreover, for $\omega \in C^\infty_c(\R^d; \bigwedge^{m-1} \R^d)$, one has
\[
(d\omega) * \rho_\varepsilon = d(\omega * \rho_\varepsilon)
= \sum_{k=1}^d dx_k \wedge (\omega * \partial_k \rho_\varepsilon),
\qquad
\|\omega * \partial_k \rho_\varepsilon\|_\infty \leq
\frac{\|\partial_k \rho\|_{L^1}}{\varepsilon} \|\omega\|_\infty,
\]
so that $\bM(\boldsymbol{\partial}(\boldsymbol{T} * \rho_\varepsilon)) \leq C \varepsilon^{-1} \bM(\boldsymbol{T})$, where $C$ depends only on $d$, $m$ and $\rho$.

Let us stress that our definition of flat chains and normal currents deviates from that of Federer and Fleming, who require flat chains and normal currents to have compact support, a restriction we do not impose.
This is important for us, since we want $\bF_m(\R^d)$ to be a Banach space.
Note that the class of flat chains we define coincides with the original flat chains introduced by Whitney, see~\cite{Whitney1957}.

We now proceed to define the pushforward of flat chains under a Lipschitz map $F \colon \R^d \to \R^{d'}$.
Let us first consider the case where $F$ is additionally of class $C^1$ and $\boldsymbol{T}$ is a de Rham $m$-current of finite mass.
We define
\[
F_\# \boldsymbol{T}(\omega) 
= \int_{\R^d} \left\langle \left({\textstyle\bigwedge_m DF(x)} \right) (\vec{\boldsymbol{T}}(x)), \omega(F(x)) \right\rangle \, d \| \boldsymbol{T}\|(x)
\]
for every $\omega \in C^\infty_c(\R^{d'} ; \bigwedge^m \R^{d'})$.
Clearly, $F_\# \boldsymbol{T}$ is a de Rham $m$-current of finite mass, with $\bM(F_\#\boldsymbol{T}) \leq (\rmLip F)^{m} \bM(\boldsymbol{T})$.

In the case where $m \geq 1$ and $\boldsymbol{T} \in \bN_m(\R^d)$, it is possible to prove that $F_\# \boldsymbol{\partial T} = \boldsymbol{\partial} F_\# \boldsymbol{T}$.
Thus $F_\#\boldsymbol{T}$ is again a normal current, and
\begin{equation}
    \label{eq:normalMassBound}
\bN( F_\# \boldsymbol{T} ) \leq \max \left\{ (\rmLip F)^m, (\rmLip F)^{m-1} \right\} \bN(\boldsymbol{T}).
\end{equation}
If $G \colon \R^d \to \R^{d'}$ is another Lipschitz mapping of class $C^1$, the homotopy formula, see \cite[4.1.9]{Federer1969}, gives the following estimate
\[
\bF( F_\# \boldsymbol{T} - G_\# \boldsymbol{T}) \leq \max \left\{ (\rmLip F)^m, (\rmLip F)^{m-1}, (\rmLip G)^m, (\rmLip G)^{m-1}\right\} \|F - G \|_\infty\bN(\boldsymbol{T}).
\]

We now turn to the case where $F \colon \R^d \to \R^{d'}$ is an arbitrary Lipschitz map and $\boldsymbol{T}$ is normal.
Let $(F_n)$ be a sequence of $C^1$ Lipschitz maps converging uniformly to $F$, with $L := \sup_n \rmLip(F_n) < \infty$; such a sequence exists: it can be obtained, for instance, by mollifying $F$, and one can even take $L = \rmLip(F)$.
By the homotopy formula, the sequence $(F_{n\#}\boldsymbol{T})$ of normal currents converges in flat norm; the limit is independent of the choice of the approximating sequence $(F_n)$, and is by definition the pushforward $F_\#\boldsymbol{T}$.
By lower semicontinuity of the normal mass with respect to flat convergence, the bound~\eqref{eq:normalMassBound} still holds in this case.
In particular, this defines a bounded linear pushforward operator
\[
F_\# \colon \bN_m(\R^d) \to \bN_m(\R^{d'}).
\]
One can prove that $F_\#$ commutes with the boundary operator $\boldsymbol{\partial}$.
Finally, $F_\#$ is $\bF$-continuous.
Indeed, if we decompose a normal current $\boldsymbol{T}$ as a sum $\boldsymbol{T} = \boldsymbol{R} + \boldsymbol{\partial S}$, with $\bM(\boldsymbol{R}) + \bM(\boldsymbol{S}) < \infty$, then necessarily $\boldsymbol{R}$ and $\boldsymbol{S}$ are normal currents and
\begin{align*}
\bF(F_\# \boldsymbol{T} ) & = \bF( F_\#\boldsymbol{R} + \boldsymbol{\partial} F_\# \boldsymbol{S}) \\ & \leq
\bM(F_\# \boldsymbol{R}) + \bM(F_\# \boldsymbol{S}) \\ & \leq \max \left\{(\rmLip F)^m , (\rmLip F)^{m+1} \right\} (\bM(\boldsymbol{R}) + \bM(\boldsymbol{S})).
\end{align*}
Passing to the infimum over all possible decompositions of $\boldsymbol{T}$ yields
\[
\bF(F_\# \boldsymbol{T} ) \leq \max \left\{(\rmLip F)^m , (\rmLip F)^{m+1} \right\} \bF(\boldsymbol{T}).
\]
Hence the pushforward operator extends by density to
\[
F_\# \colon \bF_m(\R^d) \to \bF_m(\R^{d'}).
\]

The following representation theorem for flat chains follows from a straightforward adaptation of~\cite[4.1.18]{Federer1969}.
\begin{Theorem}
\label{thm:flat-chains-representation}
    The map
    \[
    L^1(\R^d; {\textstyle\bigwedge_m \R^d}) \oplus_1 L^1(\R^d; {\textstyle\bigwedge_{m+1} \R^d}) \to \bF_m(\R^d)
    \]
    sending $(\xi, \eta)$ to $\calL^d \wedge \xi + \boldsymbol{\partial}(\calL^d \wedge \eta)$ is a quotient map, \ie it is surjective, and for all $\boldsymbol{T} \in \bF_m(\R^d)$,
    \[
    \bF(\boldsymbol{T}) = \inf \left\{ \| \xi \|_{L^1} + \| \eta \|_{L^1} : \boldsymbol{T} = \calL^d \wedge \xi + \boldsymbol{\partial}(\calL^d \wedge \eta)\right\}.
    \]
\end{Theorem}

\subsection{Flat forms}
\label{subsec:flatforms}

Let $U$ be an open subset of $\R^d$, and let $\omega$ be a differential $m$-form on $U$,
\[
\omega = \sum_{1 \leq i_1 < \cdots < i_m \leq d} \omega_{i_1, \dots, i_m} \, dx_{i_1} \wedge \cdots \wedge dx_{i_m},
\]
whose coefficients $\omega_{i_1, \dots, i_m}$ belong to $\calD'(U)$, \ie are Schwartz distributions on $U$.
Following the usual antisymmetry convention, we extend the definition of the coefficients to arbitrary indices $1 \leq i_1, \dots, i_m \leq d$.
If two of the indices coincide, we set $\omega_{i_1, \dots, i_m} = 0$.
Otherwise, let $j_1 < \cdots < j_m$ be the increasing rearrangement of $i_1, \dots, i_m$, and let $\sigma$ be the permutation of $\{1, \dots, m\}$ such that $j_k = i_{\sigma(k)}$ for every $k$; we then set $\omega_{i_1, \dots, i_m} = (\rmsign \sigma)\, \omega_{j_1, \dots, j_m}$.
With this convention,
\[
\omega = \frac{1}{m!} \sum_{1 \leq i_1, \dots, i_m \leq d} \omega_{i_1, \dots, i_m} \, dx_{i_1} \wedge \cdots \wedge dx_{i_m}.
\]
The \emph{distributional exterior derivative} of $\omega$ is the (distributional) $(m+1)$-form
\begin{align*}
d\omega & = \sum_{1 \leq i_1 < \cdots < i_m \leq d} \left(\sum_{i_0=1}^d \frac{\partial \omega_{i_1, \dots, i_m}}{\partial x_{i_0}} dx_{i_0} \wedge dx_{i_1} \wedge \cdots \wedge dx_{i_m}\right) \\
& = \frac{1}{m!} \sum_{1 \leq i_0, \dots, i_m \leq d}
\frac{\partial \omega_{i_1, \dots, i_m}}{\partial x_{i_0}} dx_{i_0} \wedge dx_{i_1} \wedge \cdots \wedge dx_{i_m}.
\end{align*}
A straightforward computation shows that
\[
(d\omega)_{i_0, \dots, i_m} = \sum_{k=0}^{m} (-1)^k \, \frac{\partial \omega_{i_0, \dots, i_{k-1}, i_{k+1}, \dots, i_m}}{\partial x_{i_k}}
\]
for all $1 \leq i_0, \dots, i_m \leq d$.
Since partial derivatives of distributions commute, it follows directly from this formula that $d(d\omega) = 0$.

A \emph{flat $m$-form} on $U$ is a differential $m$-form $\omega \in L^\infty(U; \bigwedge^m \R^d)$ with distributional exterior derivative $d\omega \in L^\infty(U; \bigwedge^{m+1} \R^d)$.
The space of flat $m$-forms is written $\bF^m(U)$, and one easily proves that it is a Banach space under the norm
\[
\| \omega \|_{\mathrm{flat}} = \max \left\{ \| \omega \|_\infty, \| d\omega\|_\infty \right\}.
\]
We will be mostly interested in the case where $U = \R^d$.

It follows from the definition that flat $0$-forms on $\R^d$ correspond to bounded Lipschitz functions, and flat $d$-forms to $L^\infty$ functions.
Also, if $\varphi \colon \R^d \to \R$ is a (not necessarily bounded) Lipschitz function, then $d\varphi = \sum_{i=1}^d \partial_i \varphi\, dx_i$ with $\partial_i \varphi \in L^\infty(\R^d)$.
Since $dd\varphi = 0$, it follows that $d\varphi \in \bF^1(\R^d)$, with $\|d\varphi\|_{\mathrm{flat}} = \rmLip \varphi$.

We say that a sequence $(\omega_n)$ in $\bF^m(\R^d)$ converges weak* to $\omega \in \bF^m(\R^d)$ whenever
\[
\omega_n \wstarto \omega \text{ in } L^\infty(\R^d; \textstyle{\bigwedge^m \R^d}), \qquad
d \omega_n \wstarto d \omega \text{ in } L^\infty(\R^d; \textstyle{\bigwedge^{m+1} \R^d}).
\]
For instance, for any $\omega \in \bF^m(\R^d)$ and any sequence $(\varepsilon_n)$ that tends to $0$, we have $\omega * \rho_{\varepsilon_n} \wstarto \omega$ in $\bF^m (\R^d)$.
This terminology will be justified by Theorem~\ref{thm:flat-cochains-representation}.

\begin{Lemma}
\label{lem:approxFlat}
   Let $\omega \in \bF^m(\R^d)$.
       There is a sequence $(\omega_n)$ in $C^\infty_c(\R^d; \bigwedge^m \R^d)$ such that $\omega_n \wstarto \omega$ in $\bF^m(\R^d)$ and
       \begin{equation}
           \label{eq:limitnorm}
       \| \omega \|_\infty = \lim_{n \to \infty} \| \omega_n \|_\infty, \qquad \| d\omega \|_\infty = \lim_{n \to \infty} \| d \omega_n \|_\infty.
       \end{equation}
\end{Lemma}

\begin{proof}
    Fix a cut-off function $\chi \in C^\infty_c(\R^d)$ with values in $[0, 1]$ and such that $\chi(x) = 1$ for $|x| \leq 1$ and $\chi(x) = 0$ for $|x| \geq 2$.
    For any $R > 0$, we set $\chi_R \colon x \mapsto \chi(x / R)$.
    For any integer $n \geq 1$, we define $\omega_n = \chi_n (\omega * \rho_{1/n})$.
    Convolution commutes with the distributional exterior derivative, so
    \begin{align*}
        d\omega_n & = \chi_n d(\omega * \rho_{1/n}) + d \chi_n \wedge (\omega * \rho_{1/n} ) \\
        & = \chi_n (d\omega) * \rho_{1/n} + d \chi_n \wedge (\omega * \rho_{1/n}).
    \end{align*}
    The following estimates follow:
    \begin{equation}
    \label{eq:boundsflat}
    \| \omega_n \|_\infty \leq \| \omega \|_\infty, \qquad \| d \omega_n \|_\infty \leq \| d\omega \|_\infty + \frac{\| d\chi\|_\infty \| \omega\|_{\infty}}{n},
    \end{equation}
    so that $(\omega_n)$ and $(d\omega_n)$ are bounded in $L^\infty$.
    Hence, to prove that these sequences weak* converge in $L^\infty$, it suffices to test them against a dense subspace of $L^1$.
    For any $\xi \in C_c(\R^d; {\textstyle \bigwedge_m \R^d})$, one has
    \[
    \int_{\R^d} \langle \xi, \omega_n \rangle = \int_{\R^d} \langle \xi, \omega * \rho_{1/n} \rangle
    \]
    as soon as $n$ is large enough that $\rmspt \xi \subset B(0, n)$.
    Because $\omega * \rho_{1/n} \wstarto \omega$ in $L^\infty$, one concludes that $\int_{\R^d} \langle \xi, \omega_n \rangle \to \int_{\R^d} \langle \xi, \omega \rangle$, and thus that $\omega_n \wstarto \omega$ in $L^\infty$.
    One shows similarly that $d\omega_n \wstarto d\omega$ in $L^\infty$.
    By the weak$^*$ lower semicontinuity of the $L^\infty$ norm, \eqref{eq:boundsflat} yields \eqref{eq:limitnorm}.
\end{proof}

Recall that a \emph{flat $m$-cochain} is an element of the dual space $\bF_m(\R^d)^*$.
The next theorem is Federer's version \cite[4.1.19]{Federer1969} of Wolfe's theorem (see \cite[Chapter~IX, Theorem~7C]{Whitney1957}), which states that flat $m$-cochains are exactly the flat $m$-forms acting on flat $m$-chains by integration, and that this identification is isometric.
Since our definition of flat chains differs slightly from Federer's (ours need not have compact support), we include a proof here.

\begin{Theorem}
\label{thm:flat-cochains-representation}
    The space $\bF^m(\R^d)$ is isometrically dual to the space of flat $m$-chains, for a duality bracket satisfying
    \[
    \left\langle \calL^d \wedge \xi + \boldsymbol{\partial}(\calL^d \wedge \eta), \omega \right\rangle = \int_{\R^d} \left(\langle \xi, \omega \rangle + \langle \eta, d\omega \rangle \right) d \calL^d
    \]
    for all $\xi \in L^1(\R^d; \bigwedge_m\R^d)$, $\eta \in L^1(\R^d; \bigwedge_{m+1} \R^d)$ and $\omega \in \bF^m(\R^d)$.
\end{Theorem}

\begin{proof}
\emph{Claim: the bracket is well defined.}
Let $\xi \in L^1(\R^d; \bigwedge_m \R^d)$, $\eta \in L^1(\R^d; \bigwedge_{m+1}\R^d)$ be such that $\calL^d \wedge \xi + \boldsymbol{\partial}(\calL^d \wedge \eta) = 0$, \ie
\begin{equation}
\label{eq:inN}
\int_{\R^d} \langle \xi, \phi \rangle \, d\calL^d + \int_{\R^d} \langle \eta, d\phi \rangle \, d\calL^d = 0
\qquad \text{for all } \phi \in C^\infty_c(\R^d; {\textstyle \bigwedge^m \R^d}).
\end{equation}
By Lemma~\ref{lem:approxFlat}, this formula holds for any $\omega \in \bF^m(\R^d)$.
Consequently, given $\boldsymbol{T} \in \bF_m(\R^d)$, the quantity
\[
\langle \boldsymbol{T}, \omega \rangle := \int_{\R^d} \bigl( \langle \xi, \omega \rangle + \langle \eta, d\omega \rangle \bigr) \, d\calL^d
\]
does not depend on the choice of the pair $(\xi,\eta)$ with $\boldsymbol{T} = \calL^d \wedge \xi + \boldsymbol{\partial}(\calL^d \wedge \eta)$; at least one such pair exists by Theorem~\ref{thm:flat-chains-representation}, so $\langle \boldsymbol{T}, \omega \rangle$ is well defined, and it is clearly linear in $\boldsymbol{T}$ and in $\omega$.
It is moreover a bounded functional of $\boldsymbol{T}$: for any such pair,
\[
|\langle \boldsymbol{T}, \omega \rangle| \le \|\omega\|_\infty \|\xi\|_{L^1} + \|d\omega\|_\infty \|\eta\|_{L^1}
\le \|\omega\|_{\mathrm{flat}} \bigl( \|\xi\|_{L^1} + \|\eta\|_{L^1} \bigr),
\]
and taking the infimum over all such pairs gives $|\langle \boldsymbol{T}, \omega\rangle| \leq \|\omega\|_{\mathrm{flat}} \, \bF(\boldsymbol{T})$.
Hence $\langle \cdot, \omega \rangle$ is a flat $m$-cochain for every $\omega \in \bF^m(\R^d)$.

\medskip
\emph{Claim: for every cochain $\alpha \in \bF_m(\R^d)^*$, there is a unique flat form $\omega\in \bF^m(\R^d)$ such that $\alpha = \langle \cdot, \omega\rangle$.}
The map $\xi \mapsto \alpha(\calL^d \wedge \xi)$ is in the dual of $L^1(\R^d; \bigwedge_m \R^d)$, so there is a unique $\omega \in L^\infty(\R^d; \bigwedge^m \R^d)$ such that
\[
\alpha(\calL^d \wedge \xi) = \int_{\R^d} \langle \xi, \omega\rangle, \qquad \xi \in L^1(\R^d;{\textstyle \bigwedge_m }\R^d).
\]
Similarly, there is an $(m+1)$-form $\theta \in L^\infty(\R^d; \bigwedge^{m+1} \R^d)$ such that
\[
\alpha\left( \boldsymbol{\partial}(\calL^d \wedge \eta) \right) = \int_{\R^d} \langle \eta, \theta \rangle, \qquad \eta \in L^1(\R^d ; {\textstyle \bigwedge_{m+1} \R^d}).
\]
It remains to prove that $\theta = d\omega$, so that $\omega \in \bF^m(\R^d)$.
Choose $\eta$ of the form $\eta = \varphi \, e_{i_0} \wedge \cdots \wedge e_{i_{m}}$, where $\varphi \in C^\infty_c(\R^d)$ and $i_0 < \cdots < i_{m}$.
For every $\phi \in C^\infty_c(\R^d; \bigwedge^m \R^d)$, one has
\[
\langle e_{i_0, \dots, i_m}, d\phi \rangle = \sum_{k=0}^{m} (-1)^{k} \frac{\partial \phi_{i_0, \dots, i_{k-1}, i_{k+1}, \dots, i_m}}{\partial x_{i_k}},
\]
so that, integrating by parts,
\[
\boldsymbol{\partial}(\calL^d \wedge \eta)(\phi)
= \int_{\R^d} \langle \eta, d\phi \rangle
= \int_{\R^d} \varphi \sum_{k=0}^{m} (-1)^{k} \frac{\partial  \phi_{i_0, \dots, i_{k-1}, i_{k+1}, \dots, i_m}}{\partial x_{i_k}}
= \int_{\R^d} \langle \zeta, \phi \rangle,
\]
where
\[
\zeta := - \sum_{k=0}^{m} (-1)^{k} \frac{\partial \varphi}{\partial x_{i_k}} \, e_{i_0} \wedge \cdots \wedge e_{i_{k-1}} \wedge e_{i_{k+1}} \wedge \cdots \wedge e_{i_m}
 \in  L^1(\R^d; {\textstyle \bigwedge_m \R^d}).
\]
In other words, $\boldsymbol{\partial}(\calL^d \wedge \eta) = \calL^d \wedge \zeta$.
Evaluating $\alpha$ on this chain in two ways, we obtain
\[
\int_{\R^d} \varphi \, \theta_{i_0, \dots, i_{m}}
= \alpha\left( \boldsymbol{\partial}(\calL^d \wedge \eta) \right)
= \alpha \left( \calL^d \wedge \zeta \right)
= - \sum_{k=0}^{m} (-1)^{k} \int_{\R^d} \frac{\partial \varphi}{\partial x_{i_k}} \, \omega_{i_0, \dots, i_{k-1},i_{k+1}, \dots, i_m}.
\]
Since $\varphi \in C^\infty_c(\R^d)$ is arbitrary, this says exactly that
\[
\theta_{i_0, \dots, i_{m}} = \sum_{k=0}^{m} (-1)^{k} \frac{\partial \omega_{i_0, \dots, i_{k-1},i_{k+1}, \dots, i_m}}{\partial x_{i_k}}
\]
in the sense of distributions, and the right-hand side is precisely the coefficient of $dx_{i_0} \wedge \cdots \wedge dx_{i_{m}}$ in the distributional exterior derivative $d\omega$.
As $i_0 < \cdots < i_{m}$ were arbitrary, $d\omega = \theta$.
In particular $d\omega \in L^\infty(\R^d; \bigwedge^{m+1}\R^d)$, so that $\omega$ is a flat $m$-form.
Finally, the adjoint of the quotient map in Theorem~\ref{thm:flat-chains-representation} is an isometry.
Since it maps $\alpha$ to $(\omega,d\omega)$, we infer that
\[
\|\alpha\|_{\bF_m(\R^d)^*}=\max\{\|\omega\|_\infty,\|d\omega\|_\infty\}=\|\omega\|_{\mathrm{flat}}.
\]
\end{proof}

For any flat forms $\omega \in \bF^{m}(\R^d)$ and $\theta \in \bF^{\ell}(\R^d)$, we define the product $(m + \ell)$-form $\omega \wedge \theta$ pointwise almost everywhere.
If $F \colon \R^{d'} \to \R^d$ is a Lipschitz mapping, we define the pullback operator $F^\# \colon \bF^m(\R^d) \to \bF^m(\R^{d'})$ dual to the pushforward operator $F_\# \colon \bF_m(\R^{d'}) \to \bF_m(\R^d)$ defined in~\S\ref{subsec:flat_chains}, \ie $F^\# \omega$ is the flat form satisfying $\langle \boldsymbol{T}, F^\# \omega \rangle = \langle F_\# \boldsymbol{T}, \omega \rangle$ for all $\boldsymbol{T} \in \bF_m(\R^{d'})$.
The following proposition gathers some useful properties of these operations.
The proof uses mollification and the weak* continuity of the pullback operator.

\begin{Proposition}
Let $\omega \in \bF^m(\R^d)$, $\theta \in \bF^\ell(\R^d)$ and $F \colon \R^{d'} \to \R^d$ be a Lipschitz map.
\begin{itemize}
    \item[\upshape{(A)}] $\omega \wedge \theta \in \bF^{m + \ell}(\R^d)$ and $d(\omega \wedge \theta) = d\omega \wedge \theta + (-1)^m \omega \wedge d\theta$.
    \item[\upshape{(B)}] If $F$ is of class $C^1$ and $\omega$ is continuous, then $F^\# \omega$ agrees with the classical pullback.
    \item[\upshape{(C)}] $dF^\# \omega = F^\# d \omega$.
    \item[\upshape{(D)}] If $\varphi \in \bF^0(\R^d)$, then $F^\# \varphi = \varphi \circ F$.
    \item[\upshape{(E)}] If $\varphi \colon \R^d \to \R$ is a Lipschitz function, then $F^\# d \varphi = d (\varphi \circ F)$.
    \item[\upshape{(F)}] $F^\#(\omega \wedge \theta) = F^\# \omega \wedge F^\# \theta$.
\end{itemize}
\end{Proposition}
\begin{proof}
The Leibniz formula holds for smooth forms; mollifying first one factor and then the other, we obtain~(A) in the sense of distributions, using the weak* convergence of the coefficients and of their exterior derivatives in the respective $L^\infty$ spaces.
In particular, by~(A) and the representation of flat cochains, the exterior product is separately weak* continuous.
For smooth $\omega$ and arbitrary Lipschitz $F$, the adjoint definition of $F^\#\omega$ agrees almost everywhere with the classical pullback using the almost everywhere defined differential of $F$: indeed, approximate $F$ by its mollifications with uniformly bounded Lipschitz constants and use dominated convergence in the pairing with smooth compactly supported multivector fields, since the mollified maps converge uniformly and their differentials converge almost everywhere.
When $F$ is of class $C^1$ and $\omega$ is continuous, mollifying $\omega$ and using local uniform convergence of the coefficients gives~(B).
Assertion~(C) follows by duality from the commutation of pushforward with boundary, and~(D) follows by pairing with Dirac currents.
Assertion~(E) follows from~(C) and~(D), first for bounded $\varphi$ and then by truncation, using weak* convergence of the differentials of the truncated functions and of their compositions with $F$.
Finally,~(F) holds for smooth flat forms by the classical pullback formula just established for Lipschitz $F$.
The weak* continuity of $F^\#$ and the separate weak* continuity of the exterior product allow us to pass to arbitrary flat forms by mollifying one factor at a time.
\end{proof}

\subsection{Lipschitz-free spaces}
\label{subsec:LFspaces}

A pointed complete metric space $(X, d, 0_X)$ consists of a complete metric space $(X, d)$ together with a base point $0_X \in X$.
We define the Lipschitz spaces
\begin{gather*}
    \rmLip_0(X) = \left\{ \varphi \colon X \to \R : \varphi \text{ is Lipschitz continuous and } \varphi (0_X) = 0 \right\}, \\
    \rmLipb(X) = \left\{ \varphi \colon X \to \R : \varphi \text{ is Lipschitz continuous and bounded} \right\}.
\end{gather*}
The space $\rmLip_0(X)$ is equipped with the Lipschitz constant as a norm, and the space $\rmLipb(X)$ is equipped with the norm $\|\varphi\|_{\rmLipb(X)} = \max \{ \|\varphi\|_\infty, \rmLip \varphi\}$.
Both spaces are Banach spaces.

For any $x \in X$, we denote by $\delta_x \in \rmLip_0(X)^*$ the evaluation functional $f \mapsto f(x)$.
The \emph{Lipschitz-free space} of $(X, d, 0_X)$ is the closed subspace of $\rmLip_0(X)^*$ defined by
\[
\calF(X) = \rmcl \rmspan \left\{ \delta_x \in \rmLip_0(X)^* : x \in X \right\},
\]
and we equip it with the norm inherited from the dual space $\rmLip_0(X)^*$:
\[
\| \alpha \|_{\calF(X)} = \sup \left\{ \langle \alpha, \varphi \rangle : \varphi \in B_{\rmLip_0(X)} \right\}.
\]
It is well known that $\rmLip_0(X)$ is the (isometric) dual space of $\calF(X)$, for the duality bracket $\langle \alpha, \varphi\rangle = \alpha(\varphi)$, where $\alpha \in \calF(X) \subset \rmLip_0(X)^*$ and $\varphi \in \rmLip_0(X)$.
A proof  can be found in~\cite[Section~2]{Godefroy2015survey}.
The weak* topology on bounded subsets of $\rmLip_0(X)$ is the topology of pointwise convergence, or, equivalently, the topology of uniform convergence on compact subsets of $X$.

Let $F \colon X \to Y$ be a Lipschitz mapping between two pointed complete metric spaces $X$ and $Y$.
The map $F$ is not assumed to preserve base points.
It induces a continuous operator $\rmLip_0(Y) \to \rmLip_0(X)$ that sends $\varphi$ to $\varphi \circ F - \varphi \circ F(0_X)$.
Since it is weak* continuous, it is the adjoint of a map, denoted $\calF(F) \colon \calF(X) \to \calF(Y)$.
This map is characterized by
\[
\calF(F)(\delta_x) = \delta_{F(x)} - \delta_{F(0_X)} \qquad \text{ for all } x \in X.
\]
One easily shows that $\| \calF(F) \| = \rmLip F$.

To each $L^1$ vector field $f \in L^1(\R^d; \R^d)$, one associates the map $\rmdiv f \in \rmLip_0(\R^d)^*$ defined by
\[
(\rmdiv f)(\varphi) = - \int_{\R^d} \langle f , d\varphi \rangle, \qquad \varphi \in \rmLip_0(\R^d).
\]
If $f \in C^\infty_c(\R^d; \R^d)$, an integration by parts gives
\[
(\rmdiv f)(\varphi) = \int_{\R^d} (\rmdiv f) \varphi
\]
(where, on the right-hand side, $\rmdiv f$ denotes the scalar function $\sum_{i=1}^d \partial_i f_i$).
In this case, the linear form $\rmdiv f$ is sequentially weak* continuous, for if $\varphi_n \wstarto \varphi$ in $\rmLip_0(\R^d)$, then $\varphi_n \to \varphi$ uniformly on the compact set $\rmspt f$.
By the Banach--Dieudonné theorem (and the weak* metrizability of the closed unit ball of $\rmLip_0(\R^d)$), it follows that $\rmdiv f \in \calF(\R^d)$.

If $f$ is merely in $L^1(\R^d; \R^d)$, it is nevertheless the $L^1$ limit of a sequence $(f_n)$ of $C^\infty_c$ vector fields.
It is clear that $\| \rmdiv (f - f_n) \|_{\rmLip_0(\R^d)^*} \leq \|f - f_n\|_{L^1} \to 0$, and since $\calF(\R^d)$ is a closed subspace of $\rmLip_0(\R^d)^*$, we conclude that $\rmdiv f \in \calF(\R^d)$.

In the language of flat forms, we just proved that differentiation $d \colon \rmLip_0(\R^d) \to \bF^1(\R^d)$ is weak* continuous.

The following representation theorem was proven independently by C\'uth, Kalenda and Kaplick\'y in~\cite{cuth2017isometric}, and by Godefroy and Lerner in~\cite{godefroy2018some}.
A simpler proof, based on the closed range theorem, was later given by the second author in~\cite[Theorem~3.1.4]{depauw2026divergence}.

\begin{Theorem}
\label{thm:repr-F(R^d)}
    The map $\rmdiv \colon L^1(\R^d; \R^d) \to \calF(\R^d)$ is a quotient map, \ie it is onto and, for all $\alpha \in \calF(\R^d)$, one has
    \[
    \| \alpha \|_{\calF(\R^d)} = \inf \{ \|f\|_{L^1} : f \in L^1(\R^d ; \R^d) \text{ and } \alpha = \rmdiv f \}.
    \]
\end{Theorem}

\subsection{\texorpdfstring{Results for $\rmLipb$ spaces}{Results for Lipb spaces}}
\label{subsec:Lipb}
Let $X$ be a complete separable metric space.
In this subsection, we prove several analogous results for the space $\rmLipb(X)$, which also happens to be a dual space.
This is not a mere coincidence: by \cite[Corollary 2.14]{weaver2018lipschitz}, the space $\rmLipb(X)$ may be identified with a $\rmLip_0(Y)$ space over some metric space $Y$ (we will not use this fact).

For $x \in X$, let $\delta_x \in \rmLipb(X)^*$ denote the evaluation functional at $x$ (we warn the reader that the notation $\delta_x$ is used to denote both an element of $\rmLip_0(X)^*$ and of $\rmLipb(X)^*$; the intended meaning should always be clear from context).
We define the closed subspace
\[
\calFb(X) = \rmcl \rmspan \left\{ \delta_x \in \rmLipb(X)^* : x \in X \right\}
\]
of $\rmLipb(X)^*$.
The space $\calFb(X)$ is then a predual of $\rmLipb(X)$, for a duality bracket that satisfies $\langle \delta_x, \varphi\rangle = \varphi(x)$ for all $x \in X$ and $\varphi \in \rmLipb(X)$.
Again, the weak* topology on bounded subsets of $\rmLipb(X)$ is the topology of pointwise convergence.

In the case where $X$ has a base point $0_X$, the spaces $\rmLip_0(X)$ and $\rmLipb(X)$ are related via the map $\gamma^* \colon \rmLipb(X) \to \rmLip_0(X)$ defined by
\begin{equation}
    \label{eq:gamma*}
\gamma^*(\varphi) = \varphi - \varphi(0_X), \qquad \varphi \in \rmLipb(X).
\end{equation}
One easily checks that it is weak* continuous, hence it is the adjoint of a map $\gamma \colon \calF(X) \to \calFb(X)$ that satisfies $\gamma(\delta_x) = \delta_x - \delta_{0_X}$ for all $x \in X$.

Let $F \colon X \to Y$ be a Lipschitz map between complete metric spaces.
It induces a linear operator $\rmLipb(Y) \to \rmLipb(X)$ that sends $\varphi$ to $\varphi \circ F$.
Since this map is weak* continuous, it is the adjoint of an operator, which we denote $\calFb(F) \colon \calFb(X) \to \calFb(Y)$, characterized by the property
\[
\calFb(F)(\delta_x) = \delta_{F(x)} \qquad\text{for all } x \in X.
\]
It is easy to prove that
\begin{equation}
    \label{eq:normcalFb}
    \| \calFb(F) \| \leq \max \left\{ 1, \rmLip F\right\}.
\end{equation}

If $h \in L^1(\R^d)$, we can associate an element $T_h \in \calFb(\R^d)$, which can be thought of as the distribution associated to $h$ with test functions in $\rmLipb(\R^d)$:
\[
T_h(\varphi) = \int_{\R^d} h \varphi, \qquad \varphi \in \rmLipb(\R^d).
\]
If $\varphi_n \wstarto \varphi$ in $\rmLipb(\R^d)$, then $\varphi_n \to \varphi$ pointwise with $\sup \|\varphi_n\|_\infty < \infty$.
Dominated convergence then implies that $T_h$ is sequentially weak* continuous, hence an element of $\calFb(\R^d)$, by the Banach--Dieudonné theorem.

Also, the map $T_\bullet \colon L^1(\R^d) \to \calFb(\R^d)$ is continuous with operator norm $\|T_\bullet\| \leq 1$, since
\[
|\langle T_h , \varphi \rangle| \leq \|h\|_{L^1} \|\varphi\|_\infty \leq \|h\|_{L^1} \|\varphi\|_{\rmLipb(\R^d)}
\]
for all $h \in L^1(\R^d)$ and $\varphi \in \rmLipb(\R^d)$.

Another class of elements of $\calFb(\R^d)$ consists of divergences of $L^1$ vector fields: for $f\in L^1(\R^d;\R^d)$, the linear form $(\rmdiv f)\circ\gamma^*$ on $\rmLipb(\R^d)$ is weak* continuous.
By abuse of notation, we write $\rmdiv f$ for $(\rmdiv f)\circ\gamma^*$, so that $\rmdiv f$ denotes an element of either $\calF(\R^d)$ or $\calFb(\R^d)$, depending on the context.

There is a representation theorem for elements of $\calFb(\R^d)$, analogous to Theorem~\ref{thm:repr-F(R^d)}, which states that every element of $\calFb(\R^d)$ is the sum of elements of these two types.
\begin{Theorem}
    \label{thm:repr-Fb(R^d)}
    The map $L^1(\R^d) \oplus_1 L^1(\R^d; \R^d) \to \calFb(\R^d)$ defined by
    \[
    (h, f) \mapsto T_h + \rmdiv f
    \]
    is a quotient map.
\end{Theorem}

\begin{proof}
    Denote this map by $\Upsilon$.
    Under the identification $\calFb(\R^d)^* = \rmLipb(\R^d)$, its adjoint
    \[
        \Upsilon^* \colon \rmLipb(\R^d) \to L^\infty(\R^d) \oplus_\infty L^\infty(\R^d; \R^d)
    \]
    is given by $\varphi \mapsto (\varphi, -\nabla \varphi)$.
    It is an isometry, since $\|\varphi\|_{\rmLipb} = \max\{\|\varphi\|_\infty, \|\nabla\varphi\|_\infty\}$ by Rademacher's theorem.
    By the closed range theorem \cite[Theorem~3.1.22(a)]{megginson1998introduction}, $\Upsilon$ is onto.

    It remains to show that $\Upsilon$ is a quotient map, which follows from general principles.
    Write $X = L^1(\R^d) \oplus_1 L^1(\R^d; \R^d)$ and factor $\Upsilon = q \circ p$, where $p \colon X \to X / \ker\Upsilon$ is the canonical quotient map and $q \colon X / \ker\Upsilon \to \calFb(\R^d)$ is a bijection, hence an isomorphism by the open mapping theorem.
    Taking adjoints gives $\Upsilon^* = p^* \circ q^*$.
    Here $p^*$ is an isometry, being the adjoint of a quotient map, and $\Upsilon^*$ is an isometry, so $q^*$ is an isometry as well.
    Since $q$ is an isomorphism, $q^*$ is onto.
    Hence $q^*$ maps the unit ball onto the unit ball, and therefore, for every $x \in X / \ker\Upsilon$,
    \[
        \|qx\| = \sup_{\|\varphi\| \le 1} |\langle x, q^*\varphi \rangle| = \|x\|.
    \]
    Thus $q$ is an isometry, and $\Upsilon = q \circ p$ is a quotient map.
\end{proof}

Comparing Theorems~\ref{thm:repr-Fb(R^d)} and~\ref{thm:flat-chains-representation} (with $m=0$), one sees that the space $\calFb(\R^d)$ is isometrically isomorphic to $\bF_0(\R^d)$.
Metric currents will be introduced in Section~\ref{sec:nuclear}, where the space of metric $0$-currents is defined as $\calD_0(\R^d) = \calFb(\R^d)$.
Consequently, Theorem~\ref{thm:repr-Fb(R^d)} establishes the flat chain conjecture in dimension $0$.
\medskip

Later on, we will be interested in the cases where the canonical map between the projective and injective tensor products
\begin{equation}
    \label{eq:J2}
J \colon \calFb(X) \hat\otimes_\pi \calF(X)^{\hat\otimes_\pi m} \to \calFb(X) \hat\otimes_\varepsilon \calF(X)^{\hat\otimes_\varepsilon m}
\end{equation}
is injective.
By Proposition~\ref{prop:J-injective}, this holds whenever $\calF(X)$ has the approximation property.
The question whether $\calF(X)$ has the approximation property has attracted considerable attention in the literature.
Let us mention that $\calF(\R^d)$ has the approximation property; more generally, $\calF(X)$ has the metric approximation property for every finite-dimensional normed space $X$, see~\cite[Theorem~5.1]{GodefroyKalton2003}.
On the other hand, there exist compact metric spaces $X$ for which $\calF(X)$ fails the approximation property, see the counterexample of Godefroy and Ozawa~\cite[Section~3]{GodefroyOzawa2014}.

\subsection{Fourier transform}
\label{subsec:fourier}
We adopt the convention
\[
\widehat f(\xi) = \int_{\R^d} f(x) e^{-2\mathrm{i}\pi \langle x,\xi\rangle} \, dx,
\]
for $f\in L^1(\R^d)$.
We shall use the extension of the Fourier transform to tempered distributions and its isometric extension to $L^2(\R^d)$ given by Plancherel's theorem.
Recall in particular that
\[
\widehat{\partial_j u}=2\mathrm{i}\pi\xi_j\widehat u,\qquad
\widehat{\Delta u}=-4\pi^2|\xi|^2\widehat u
\]
in the sense of tempered distributions, and that
\[
\partial_j\widehat f=-2\mathrm{i}\pi\widehat{x_j f}
\]
for Schwartz functions $f$.
The Fourier transform of a finite signed Borel measure $\mu$ is the bounded continuous function
\[
\widehat\mu(\xi)=\int_{\R^d} e^{-2\mathrm{i}\pi\langle x,\xi\rangle}\,d\mu(x).
\]
For $u\in L^2(\R^d)$ and $\mu$ a finite signed Borel measure, the convolution identity
\[
\widehat{u*\mu}=\widehat u\,\widehat\mu
\]
holds in $L^2(\R^d)$, as follows by approximation from the corresponding identity for $u\in L^1(\R^d)\cap L^2(\R^d)$.
We refer to~\cite[\S\S~2.2--2.4]{Grafakos2014Classical} for these matters.

\section{Nuclear metric currents}
\label{sec:nuclear}

\subsection{Metric currents}
\label{subsec:metric}
Let $(X, d, 0_X)$ be a pointed metric space that is complete and separable.
For each integer $m \geq 0$, we introduce the space $\calD_m(X)$ of \emph{metric $m$-currents} on $X$.
These are the $(m+1)$-linear maps
\[
T \colon \rmLipb(X) \times \rmLip_0(X) \times \cdots \times \rmLip_0(X) \to \R
\]
satisfying the following two axioms:
\begin{itemize}
    \item \emph{Locality}: $T(f, \pi_1, \dots, \pi_m) = 0$ as soon as one of the $\pi_i$ is constant on the support $\rmspt f := \rmcl \{x \in X : f(x) \neq 0\}$.
    \item \emph{Continuity}: $T$ is jointly sequentially weak* continuous, \ie if $f_n \wstarto f$ in $\rmLipb(X)$ and $\pi_{i,n} \wstarto \pi_i$ in $\rmLip_0(X)$ for $1 \leq i \leq m$, then
    \[
    T(f, \pi_1, \dots, \pi_m) = \lim_{n \to \infty} T(f_n, \pi_{1, n}, \dots, \pi_{m,n}).
    \]
\end{itemize}
We do not impose a finite mass condition on the currents in $\calD_m(X)$; as such, this class of currents is a variant of the local currents of Lang, introduced in~\cite{Lang2011}.
Since we rely on functional-analytic arguments throughout the article, it will be important that each of our various classes of metric currents forms a Banach space.

Every $m$-current $T$ is automatically continuous for the strong topology.
Indeed, by the Banach--Alaoglu theorem and the separability of both $\calFb(X)$ and $\calF(X)$, the product of unit balls
\begin{equation}
\label{eq:KX}
K_X := B_{\rmLipb(X)} \times B_{\rmLip_0(X)} \times \cdots \times B_{\rmLip_0(X)},
\end{equation}
each factor equipped with the weak* topology, is compact and metrizable.
Since $T$ is sequentially continuous on the compact metrizable space $K_X$ by hypothesis, it is continuous, hence bounded there.
This proves the inclusion
\[
\calD_m(X) \subset L(\rmLipb(X), \rmLip_0(X), \dots, \rmLip_0(X); \R).
\]
It is then a routine matter to check that $\calD_m(X)$ is closed in this space of continuous multilinear forms; hence $\calD_m(X)$ is itself a Banach space, for the norm
\[
\|T\|_{\calD_m(X)} = \sup \left\{ |T(f, \pi_1, \dots, \pi_m)| : f \in B_{\rmLipb(X)}, \ \pi_i \in B_{\rmLip_0(X)} \text{ for } 1 \leq i \leq m \right\}.
\]

An $m$-current $T$ is said to have \emph{finite mass} if it satisfies the following axiom:
\begin{itemize}
    \item \emph{Finite mass condition}: there is a finite Borel measure $\mu$ on $X$ such that
\[
| T(f, \pi_1, \dots , \pi_m) | \leq \left( \int_X |f| \, d\mu \right) \prod_{i=1}^m \rmLip(\pi_i)
\]
for all $f \in \rmLipb(X)$ and all $\pi_1, \dots, \pi_m \in \rmLip_0(X)$.
\end{itemize}
Among all such measures $\mu$, there is a smallest one, which we denote by $\|T\|$.
The \emph{mass} of $T$ is then defined by $\calM(T) = \|T\|(X)$.
By density of $\rmLipb(X)$ in $L^1(X; \|T\|)$, the current $T$ extends uniquely to a map, still denoted $T$, on $L^1(X; \|T\|) \times \rmLip_0(X)^m$.
We let $\calM_m(X) \subset \calD_m(X)$ denote the linear subspace of metric $m$-currents of finite mass.
This class coincides with the currents originally introduced by Ambrosio and Kirchheim in~\cite{AmbrosioKirchheim2000}.

\medskip
Finally, we introduce a new notion for metric currents.
A metric $m$-current $T \in \calD_m(X)$ is \emph{nuclear} whenever the following axiom is satisfied:
\begin{itemize}
    \item \emph{Nuclearity}: $T \in J(\calFb(X) \hat\otimes_\pi \calF(X)^{\hat\otimes_\pi m})$.
\end{itemize}
The map $J$ was defined in~\eqref{eq:J} and~\eqref{eq:J2}.
This means there exist $\alpha^{(k)} \in \calFb(X)$ and $\beta^{(k)}_i \in \calF(X)$ such that
\[
\sum_{k=1}^\infty \|\alpha^{(k)}\|_{\calFb(X)} \| \beta_1^{(k)}\|_{\calF(X)} \cdots \|  \beta_m^{(k)} \|_{\calF(X)} < \infty
\]
and
\[
T(f, \pi_1, \dots, \pi_m) = \sum_{k=1}^\infty \langle \alpha^{(k)}, f \rangle \, \langle \beta^{(k)}_1, \pi_1 \rangle \cdots \langle \beta_m^{(k)}, \pi_m \rangle
\]
for all $f \in \rmLipb(X)$ and $\pi_i \in \rmLip_0(X)$.

We let $\calDnucl_{m}(X)$ be the space of nuclear $m$-currents, equipped with the norm
\[
\calFnucl(T) = \inf \left\{ \|u\|_\pi : u \in \calFb(X) \hat\otimes_\pi \calF(X)^{\hat\otimes_\pi m} \text{ and } J(u) = T \right\}.
\]
Since the injective norm is dominated by the projective norm, we have, for every nuclear current $T$,
\begin{equation}
\label{eq:injective-nuclear-norm}
\|T\|_{\calD_m(X)} = \|T\|_\varepsilon \leq \calFnucl(T).
\end{equation}
In particular, convergence in the nuclear norm implies pointwise convergence on $\rmLipb(X) \times \rmLip_0(X)^m$.
Since the locality axiom is preserved under such convergence, and since every member of the image of $J$ satisfies the continuity axiom by Proposition~\ref{prop:nuclear-implies-continuous} below, the preimage $J^{-1}(\calD_m(X))$ is closed in the completed projective tensor product.
Indeed, convergence in the projective norm implies convergence of the images under $J$ in the injective norm, and hence pointwise convergence.
Consequently, $(\calDnucl_m(X),\calFnucl)$ is a Banach space, being isometrically isomorphic to the quotient of this closed subspace by $\ker J$.
Whenever $\calF(X)$ has the approximation property, Proposition~\ref{prop:J-injective} implies that $J$ is injective.
In this non-pathological case, we simply consider $\calDnucl_{m}(X)$ as a closed linear subspace of $\calFb(X) \hat\otimes_\pi \calF(X)^{\hat\otimes_\pi m}$, and we note that the $\calFnucl$ norm is just the restriction of the projective norm $\| \cdot \|_\pi$ to $\calDnucl_{m}(X)$.

Nuclearity is in fact a much stronger property than mere continuity for metric currents.
This follows from the inclusion
\[
J(\calFb(X) \hat\otimes_\pi \calF(X)^{\hat\otimes_\pi m})
\subset
\calFb(X) \hat\otimes_\varepsilon \calF(X)^{\hat\otimes_\varepsilon m}
\]
and the following proposition.

\begin{Proposition}
\label{prop:nuclear-implies-continuous}
    Every $(m+1)$-linear form $T \in \calFb(X) \hat\otimes_\varepsilon \calF(X)^{\hat\otimes_\varepsilon m}$ is jointly sequentially weak* continuous on $\rmLipb(X) \times \rmLip_0(X)^m$.
\end{Proposition}

\begin{proof}
    Equivalently, we must show that the restriction of $T$ to the compact metrizable space $K_X$ defined in~\eqref{eq:KX} is continuous.
    This is clear when $T$ is an elementary tensor $T = \alpha \otimes \beta_1 \otimes \cdots \otimes \beta_m$: recalling that we identify elementary tensors with multilinear forms, $T$ is here the map
    \[
    (f, \pi_1, \dots, \pi_m) \mapsto \langle \alpha, f\rangle \, \langle \beta_1, \pi_1 \rangle \cdots \langle \beta_m, \pi_m \rangle,
    \]
    which is manifestly continuous on $K_X$.
    By linearity, the same conclusion holds whenever $T$ belongs to the algebraic tensor product $\calFb(X) \otimes \calF(X)^{\otimes m}$.

    For the general case, choose a sequence $(T_n)$ in $\calFb(X) \otimes \calF(X)^{\otimes m}$ converging to $T$ in $\calFb(X) \hat\otimes_\varepsilon \calF(X)^{\hat\otimes_\varepsilon m}$.
    By definition of the injective norm, $T_n \to T$ uniformly on $K_X$, and the continuity of $T$ on $K_X$ follows as a uniform limit of continuous functions.
\end{proof}

We will show that all flat chains induce nuclear metric currents.
To build some intuition for why this is true, we first give an elementary proof of this result for flat $1$-chains on the real line, where flat chains are represented by $L^1$ functions, \ie $\bF_1(\R) \equiv L^1(\R)$.
Strictly speaking, this special case can be skipped, since the general result will be proven by a duality argument, in full generality, in Section~\ref{sec:nuclear-flat}.

\begin{Theorem}
\label{thm:xi-nuclear}
    For any $\xi \in L^1(\R)$, the bilinear map
    \begin{equation}
        \label{eq:[[xi]]}
    \llbracket \xi \rrbracket \colon (f, \pi) \in \rmLipb(\R) \times \rmLip_0(\R) \mapsto \int_\R f \xi \,d\pi = \int_\R f \xi \pi'
    \end{equation}
    is a nuclear $1$-current.
    Moreover,
    \[
    \llbracket \cdot \rrbracket \colon L^1(\R) \to \calDnucl_{1}(\R)
    \]
    is an isometric isomorphism.
\end{Theorem}

\begin{proof}
    Let us first consider the case of an indicator function $\xi = \ind_{[a, b]}$.
    For any couple $(f, \pi)$, the number $\llbracket \ind_{[a, b]} \rrbracket(f, \pi)$ is the following limit of Riemann sums:
    \begin{equation}
      \label{eq:riemannsums}
    \llbracket \ind_{[a, b]} \rrbracket (f, \pi) = \lim_{n \to \infty} \sum_{k=0}^{2^{n}-1} f(x_k^{(n)}) (\pi(x_{k+1}^{(n)}) - \pi(x_k^{(n)})).
    \end{equation}
    Here, $(x_0^{(n)}, \dots, x_{2^n}^{(n)})$ denotes the uniform partition of $[a,b]$ into $2^n$ subintervals, of mesh size $(b-a)/2^n$, that is, $x_k^{(n)} = a + k(b-a)/2^n$ for $0 \leq k \leq 2^n$.
    Thus, we are led to define the tensors
    \[
    u_n = \sum_{k=0}^{2^n - 1} \delta_{x_k^{(n)}} \otimes (\delta_{x_{k+1}^{(n)}} - \delta_{x_k^{(n)}}) \in \calFb(\R) \otimes \calF(\R).
    \]
    Let us show that $(u_n)$ is a Cauchy sequence in $\calFb(\R) \hat\otimes_\pi \calF(\R)$.
    Denoting by $c$ the midpoint between two consecutive $x_k^{(n)}$ and $x_{k+1}^{(n)}$, an elementary computation yields
    \[
    \delta_{x_k^{(n)}} \otimes (\delta_{c} - \delta_{x_k^{(n)}}) + \delta_c \otimes (\delta_{x_{k+1}^{(n)}} - \delta_c) - \delta_{x_k^{(n)}} \otimes (\delta_{x_{k+1}^{(n)}} - \delta_{x_k^{(n)}}) = (\delta_{c} - \delta_{x_k^{(n)}}) \otimes (\delta_{x_{k+1}^{(n)}} - \delta_c).
    \]
    Consequently,
    \[
    u_{n+1} - u_n = \sum_{k=0}^{2^n-1}
    (\delta_{x_{2k+1}^{(n+1)}} - \delta_{x_{2k}^{(n+1)}}) \otimes (\delta_{x_{2k+2}^{(n+1)}} - \delta_{x_{2k+1}^{(n+1)}}).
    \]
    We can therefore estimate the projective norm by
    \begin{align*}
    \|u_{n+1} - u_n\|_\pi & \leq \sum_{k=0}^{2^n-1} \|  \delta_{x_{2k+1}^{(n+1)}} - \delta_{x_{2k}^{(n+1)}} \|_{\calFb(\R)} \| \delta_{x_{2k+2}^{(n+1)}} - \delta_{x_{2k+1}^{(n+1)}} \|_{\calF(\R)} \\
    & \leq 2^n \min \left\{ 2, \frac{b-a}{2^{n+1}} \right\} \frac{b-a}{2^{n+1}}.
    \end{align*}
    Hence $(u_n)$ is Cauchy in $\calFb(\R) \hat\otimes_\pi \calF(\R)$ and therefore converges to some $u$.

    Let $n_0$ be large enough that $(b-a) / 2^{n_0 + 1} \leq 2$.
    We have
    \begin{align*}
    \|u\|_\pi & \leq \|u_{n_0}\|_\pi + \sum_{n=n_0}^\infty \|u_{n+1} - u_n\|_\pi \\
    & \leq \sum_{k=0}^{2^{n_0} - 1} \|\delta_{x_k^{(n_0)}}\|_{\calFb(\R)}
    \| \delta_{x_{k+1}^{(n_0)}} - \delta_{x_{k}^{(n_0)}}\|_{\calF(\R)} + \sum_{n=n_0}^\infty \frac{(b-a)^2}{2^{n+2}} \\
    & \leq b-a + \frac{(b-a)^2}{2^{n_0+1}}.
    \end{align*}
    By letting $n_0 \to \infty$, we obtain $\|u\|_\pi \leq b-a = \| \ind_{[a, b]} \|_{L^1(\R)}$.

    We claim that $\llbracket \ind_{[a, b]}  \rrbracket=u$.
    Indeed, by~\eqref{eq:riemannsums}, we have
    \[
    \llbracket \ind_{[a, b]} \rrbracket (f, \pi) = \lim_{n \to \infty} u_n(f, \pi).
    \]
    Since $\|u_n - u\|_\pi \to 0$, the convergence $u_n \to u$ also holds in $L(\rmLipb(\R), \rmLip_0(\R); \R)$.
    Therefore $\llbracket \ind_{[a, b]} \rrbracket (f, \pi) = u(f, \pi)$ for all $f, \pi$.
    Hence $\llbracket \ind_{[a, b]}  \rrbracket=u \in \calFb(\R) \hat\otimes_\pi \calF(\R)$.

    We next consider the case of a function of the form $\xi = \sum_{j=1}^n \lambda_j \ind_{[a_j, b_j]}$, where the compact intervals $[a_j, b_j]$ are pairwise non-overlapping.
    By linearity, $\llbracket \xi \rrbracket$ is nuclear, with the norm estimate
    \[
    \calFnucl(\llbracket \xi \rrbracket) \leq
    \sum_{j=1}^n |\lambda_j| \, |b_j - a_j| = \| \xi \|_{L^1(\R)}.
    \]
    We are therefore allowed to extend the map $\llbracket \cdot \rrbracket$ by density to $L^1(\R)$.
    We leave it to the reader to check that, for a general $\xi \in L^1(\R)$, the bilinear form $\llbracket \xi \rrbracket$ acts on Lipschitz functions according to formula~\eqref{eq:[[xi]]}.

    We claim that $\| \xi \|_{L^1(\R)} \leq \calFnucl(\llbracket \xi \rrbracket)$.
    Let $f \in \rmLipb(\R)$ and $\pi \in \rmLip_0(\R)$.
    Define the following bilinear form on $\calFb(\R) \times \calF(\R)$:
    \[
    B(\alpha, \beta) = \langle \alpha, f \rangle \, \langle \beta, \pi \rangle \qquad \text{for } \alpha \in \calFb(\R) \text{ and } \beta \in \calF(\R).
    \]
    This form has norm $\|B\| = \|f\|_{\rmLipb(\R)} \| \pi \|_{\rmLip_0(\R)}$.
    For any $u \in \calFb(\R) \otimes \calF(\R)$, one has $\langle u, B \rangle = u(f, \pi)$.
    This formula extends to all $u \in \calFb(\R) \hat\otimes_\pi \calF(\R)$ by density.
    Consequently,
    \[
    \int_\R f \xi \pi' =
    \llbracket \xi \rrbracket(f, \pi)=\langle \llbracket \xi \rrbracket, B \rangle\leq \calFnucl(\llbracket \xi \rrbracket) \|f\|_{\rmLipb(\R)} \| \pi\|_{\rmLip_0(\R)}.
    \]
    To conclude, it suffices to take $f = 1$ and to let $\pi$ be the Lipschitz function determined by $\pi(0) = 0$ and $\pi' = \rmsign(\xi)$.

    Finally, we claim that $\llbracket \cdot \rrbracket$ is onto.
    The surjectivity of $\llbracket \cdot \rrbracket$ follows from a result of Tak\'a\v{c}~\cite[Theorem~6.5]{Takac2025}, stated there for metric currents on $[0,1]$.
    For the reader's convenience, we reproduce the argument here, adapting it to our setting and using Theorem~\ref{thm:repr-F(R^d)}.
    We shall use the chain rule (Proposition~\ref{prop:chainrule} below), whose proof is independent of the present theorem.
    Let $T \in \calD_1(\R)$.
    By the continuity axiom, the linear form $\pi \mapsto T(1,\pi)$ on $\rmLip_0(\R)$ is sequentially weak* continuous, and hence belongs to $\calF(\R)$ by the Banach--Dieudonn\'e theorem and the weak* metrizability of the closed unit ball.
    By Theorem~\ref{thm:repr-F(R^d)}, this linear form is of the form $\rmdiv(-\xi)$ for some $\xi \in L^1(\R)$, that is,
    \[
    T(1,\pi) = \int_\R \xi\,\pi' \qquad \text{for all }\pi \in \rmLip_0(\R).
    \]
    Given $f \in \rmLipb(\R)$ and a smooth $\pi \in \rmLip_0(\R)$ with Lipschitz derivative, set
    \[
    \varphi(x) = \int_0^x f(t)\pi'(t)\,dt.
    \]
    The function $\varphi$ vanishes at $0$ and has bounded and Lipschitz derivative.
    Applying the chain rule twice yields
    \[
    T(f,\pi) = T(f\pi',\rmid) = T(1,\varphi) = \int_\R \xi f\pi'.
    \]
    For arbitrary $\pi \in \rmLip_0(\R)$, approximate it by smooth convolutions normalized to vanish at $0$, whose Lipschitz constants are uniformly bounded and whose derivatives are Lipschitz and converge almost everywhere to $\pi'$.
    By the continuity axiom and dominated convergence, the identity extends to every such $\pi$.
    Consequently, $T = \llbracket \xi \rrbracket$, and $\calD_1(\R) = \calDnucl_1(\R) = \operatorname{im}\,\llbracket \cdot \rrbracket$.
\end{proof}

Lurking behind the above proof is the sewing lemma, a central tool in rough path theory (see \cite[Lemma~4.2]{FrizHairer2014}); our dyadic argument simply reproduces its proof by hand.
Consider the map
\[
\Xi \colon \{(s, t) : a \leq s \leq t \leq b\} \to \calFb(\R) \hat\otimes_\pi \calF(\R),
\]
which maps $(s, t)$ to $\Xi_{s, t} := \delta_s \otimes (\delta_t - \delta_s)$.
Its defect of additivity
\[
\Xi_{s,t} - \Xi_{s,u} - \Xi_{u,t} = -(\delta_u - \delta_s) \otimes (\delta_t - \delta_u)
\]
has projective norm at most $|t-s|^2$, so the sewing lemma applies to $\Xi$.
The current $\llbracket \ind_{[a, b]} \rrbracket$ constructed in the proof is precisely the result of sewing $\Xi$, that is, the limit of its Riemann sums.
This suggests a link between rough paths and nuclear $1$-currents, complementing the connection between currents and Young integration studied in several works \cite{Bouafia-NonAbsolute, Bouafia-FractionalCurrents, Zust2011}.
%


\subsection{Boundary of metric currents}
\label{subsec:boundary}

Let $m \geq 1$.
The \emph{boundary} of a metric $m$-current $T \in \calD_m(X)$ is the metric $(m-1)$-current $\partial T \in \calD_{m-1}(X)$ defined by
\begin{align*}
\partial T(f, \pi_1, \dots, \pi_{m-1}) & = 
T(1, \gamma^*(f), \pi_1, \dots, \pi_{m-1})\\
& = T(1, f - f(0_X), \pi_1, \dots, \pi_{m-1})
\end{align*}
for $f \in \rmLipb(X)$ and $ \pi_1, \dots, \pi_{m-1} \in \rmLip_0(X)$.
Recall that $\gamma^*$ was defined in~\eqref{eq:gamma*}.

The continuity axiom for $\partial T$ is clear, but the locality of $\partial T$ needs to be checked.
In the finite mass setting, this follows from the strengthened locality property of Ambrosio and Kirchheim~\cite[Theorem~3.5(iii)]{AmbrosioKirchheim2000}.
We adapt here the arguments of Ambrosio and Kirchheim and of Lang~\cite[see (2.5) and the discussion following Definition~3.4]{Lang2011} to our setting.
When $m=1$ there is nothing to check, and by freezing the remaining differential arguments when $m>2$, we may assume $m=2$.
We may also assume that $f\neq0$ and $\rmLip\pi_1>0$, since the other cases are immediate.
Suppose that $\pi_1$ is constant equal to $c$ on $\rmspt f$.
For all $\varepsilon > 0$, we let $\chi_{c,\varepsilon}$ be the function
\[
\chi_{c,\varepsilon} \colon t \in \R \mapsto \begin{cases}
    t - \varepsilon & \text{if } t - c \geq \varepsilon \\
    c & \text{if } |t - c| \leq \varepsilon \\
    t + \varepsilon & \text{if } t - c\leq -\varepsilon
\end{cases}
\]
and observe that
\begin{equation}
\label{eq:supp(g)}
\left\{ x \in X : \operatorname{dist}(x, \rmspt f) \leq \frac{\varepsilon}{\rmLip \pi_1} \right\} \subset \{ \chi_{c, \varepsilon} \circ \pi_1 = c\}.
\end{equation}
Define the function
\[
g \colon x \in X \mapsto \min \left\{1,\max \left\{ 2 \left(1 - \frac{\rmLip(\pi_1)\operatorname{dist}(x, \rmspt f)}{\varepsilon}\right), 0\right\}\right\}.
\]
From
\[
\{ g  \neq 1 \} = \left\{ x \in X : \operatorname{dist}(x, \rmspt f) > \frac{\varepsilon}{2 \rmLip \pi_1}\right\}
\]
we infer that $\rmspt (1 - g)$ and $\rmspt f$ are disjoint.

One has
\begin{align*}
\partial T(f, \chi_{c, \varepsilon} \circ \pi_1 - \chi_{c,\varepsilon}(0)) & = T(1, f - f(0_X), \chi_{c, \varepsilon} \circ \pi_1 - \chi_{c,\varepsilon}(0)) \\
& = T(g, f - f(0_X), \chi_{c, \varepsilon} \circ \pi_1 - \chi_{c,\varepsilon}(0)) \\
& = 0.
\end{align*}
The second equality follows from the linearity of $T$ in the first variable, its locality and the fact that $f - f(0_X)$ is constant equal to $-f(0_X)$ on $\rmspt (1 - g)$.
On the other hand, the last equality follows from the fact that $\chi_{c, \varepsilon} \circ \pi_1$ is constant on $\rmspt(g)$ by~\eqref{eq:supp(g)}.
We then let $\varepsilon$ tend to 0 and use the continuity property of metric currents to get that $\partial T(f, \pi_1) = 0$.
This shows that $\partial T$ is local.
For $m\geq2$, the definition also gives $\partial(\partial T)=0$, since $\gamma^*(1)=0$.

We claim that $\partial$ respects nuclearity, \ie $\partial$ restricts to a linear map $\calDnucl_{m}(X) \to \calDnucl_{m-1}(X)$.
Indeed, recall the canonical map $\gamma \colon \calF(X) \to \calFb(X)$ whose adjoint is $\gamma^*$.
Let \[D := \langle \cdot, 1 \rangle \otimes_\pi \gamma \otimes_\pi \rmid \otimes_\pi \cdots \otimes_\pi \rmid \] be the map with domain $\calFb(X) \hat\otimes_\pi \calF(X)^{\hat\otimes_\pi m}$ and codomain
\[
\R \hat\otimes_\pi \calFb(X) \hat\otimes_\pi \calF(X)^{\hat\otimes_\pi (m-1)} \equiv \calFb(X) \hat\otimes_\pi \calF(X)^{\hat\otimes_\pi (m-1)}.
\]
More explicitly, given $\alpha \in \calFb(X)$ and $\beta_1,\dots,\beta_m \in \calF(X)$, we have, under the above identification,
\[
D(\alpha\otimes\beta_1\otimes\cdots\otimes\beta_m)
=\langle\alpha,1\rangle\,\gamma(\beta_1)\otimes\beta_2\otimes\cdots\otimes\beta_m.
\]
The map $D$ is thus determined by this formula on elementary tensors, by linearity and continuity.
For any $u \in \calFb(X) \hat\otimes_\pi \calF(X)^{\hat\otimes_\pi m}$, one has
\begin{equation}
    \label{eq:J(delta(u))}
J(D(u))(f, \pi_1, \dots, \pi_{m-1}) = J(u)(1, f - f(0_X), \pi_1, \dots, \pi_{m-1})
\end{equation}
for $f \in \rmLipb(X)$ and $\pi_1, \dots, \pi_{m-1} \in \rmLip_0(X)$.
This identity is easily seen on elementary tensors, and then we extend it as usual by linearity and density to arbitrary $u \in \calFb(X) \hat\otimes_\pi \calF(X)^{\hat\otimes_\pi m}$.
Thus, for any nuclear current $T \in \calDnucl_{m}(X)$, there exists by definition $u \in \calFb(X) \hat\otimes_\pi \calF(X)^{\hat\otimes_\pi m}$ such that $T = J(u)$; and~\eqref{eq:J(delta(u))} shows that $\partial T = J(D u)$.
This establishes that $\partial T$ is again nuclear, and, because $\| D \| \leq 1$, taking the infimum over all representatives $u$ of $T$ gives
\[
\calFnucl(\partial T) \leq \calFnucl(T).
\]
Thus the spaces of nuclear currents, equipped with the nuclear norm, form a chain complex of Banach spaces with contractive boundary operators.

The \emph{normal mass} of a metric $m$-current $T \in \calD_m(X)$ is $\calN(T) = \calM(T) + \calM(\partial T)$.
We say that $T$ is a \emph{normal metric $m$-current} whenever $\calN(T) < \infty$, and we write $\calN_m(X)$ for the Banach space of normal metric $m$-currents, normed by $\calN$.
In view of the identification made in \S\ref{subsec:metric} and the definition of the boundary operator above, our normal metric currents are precisely the normal currents of Ambrosio and Kirchheim~\cite[Definition~3.4]{AmbrosioKirchheim2000}.

\subsection{Pushforwards by Lipschitz maps}

Let $F \colon X \to Y$ be a Lipschitz mapping between two pointed complete separable metric spaces.
The \emph{pushforward} of a metric $m$-current $T \in \calD_m(X)$ under $F$ is the metric current $F_\# T \in \calD_m(Y)$ defined by
\[
F_\#T(f, \pi_1, \dots, \pi_m) = T(f \circ F, \pi_1 \circ F - \pi_1(F(0_X)), \dots, \pi_m \circ F - \pi_m(F(0_X))).
\]
The definitions immediately give $\partial F_\#T=F_\#\partial T$ when $m\geq1$.
\begin{Proposition}
\label{prop:pushforward-nuclear}
    The pushforward operator $F_\#$ restricts to $\calDnucl_{m}(X) \to \calDnucl_{m}(Y)$, and
    \begin{equation}
    \label{eq:pushforwardFpi}
       \calFnucl(F_\#T) \leq \max \left\{ 
    (\rmLip F)^m , (\rmLip F)^{m+1} \right\} \calFnucl(T)
    \end{equation}
    for each nuclear current $T \in \calDnucl_{m}(X)$.
\end{Proposition}

\begin{proof}
    Consider the operator
    \[
    L = \calFb(F) \otimes_\pi \calF(F) \otimes_\pi \cdots \otimes_\pi \calF(F) \colon \calFb(X) \hat\otimes_\pi \calF(X)^{\hat\otimes_\pi m} \to \calFb(Y) \hat\otimes_\pi \calF(Y)^{\hat\otimes_\pi m}
    \]
    whose norm satisfies
    \[
    \|L\| = \|\calFb(F)\| \, \| \calF(F)\|^{m} \leq \max\{ 1, \rmLip F \}(\rmLip F)^m,
    \]
    where we used~\eqref{eq:normcalFb} to derive the inequality.
    We claim that
    \begin{equation}
    \label{eq:J(L(u))}
    J(L(u))(f, \pi_1, \dots, \pi_m) = 
    J(u)(f \circ F, \pi_1 \circ F - \pi_1(F(0_X)), \dots, \pi_m \circ F - \pi_m(F(0_X)))
    \end{equation}
    for all $u \in \calFb(X) \hat\otimes_\pi \calF(X)^{\hat\otimes_\pi m}$, $f \in \rmLipb(Y)$ and $\pi_1, \dots, \pi_m \in \rmLip_0(Y)$.
    To prove this identity, it suffices to consider the case of an elementary tensor $u = \alpha \otimes \beta_1 \otimes \cdots \otimes \beta_m$.
    Recall that $J$ restricts to the identity map on the algebraic tensor product $\calFb(X) \otimes \calF(X)^{\otimes m}$; therefore
    \[
    J(L(u)) = \calFb(F)(\alpha) \otimes \calF(F)(\beta_1) \otimes \cdots \otimes \calF(F)(\beta_m).
    \]
    Consequently,
    \begin{align*}
        J(L(u))(f, \pi_1, \dots, \pi_m) & = \langle \calFb(F)(\alpha), f \rangle \prod_{i=1}^m \langle \calF(F)(\beta_i), \pi_i \rangle \\
        & = \langle \alpha, f \circ F \rangle \prod_{i=1}^m \langle \beta_i, \pi_i \circ F - \pi_i(F(0_X)) \rangle \\
        & = u(f \circ F, \pi_1 \circ F - \pi_1(F(0_X)), \dots, \pi_m \circ F - \pi_m(F(0_X))) \\
        & = J(u)(f \circ F, \pi_1 \circ F - \pi_1(F(0_X)), \dots, \pi_m \circ F - \pi_m(F(0_X))).
    \end{align*}

    Finally, by the nuclearity of $T$ there is $u \in \calFb(X) \hat\otimes_\pi \calF(X)^{\hat\otimes_\pi m}$ such that $T = J(u)$.
    By~\eqref{eq:J(L(u))}, one has $F_\# T = J(L(u))$, and so $F_\#T \in \calDnucl_{m}(Y)$ and
    \[
    \calFnucl(F_\# T) \leq \| L(u) \|_\pi \leq \max \left\{ (\rmLip F)^{m}, (\rmLip F)^{m+1} \right\} \|u\|_\pi.
    \]
    Passing to the infimum over all possible $u$ yields~\eqref{eq:pushforwardFpi}.
\end{proof}

\subsection{Alternating property and chain rule}
\label{subsec:chainrule}

The properties established in this subsection were first proved by Ambrosio and Kirchheim~\cite[Theorem~3.5 and its proof]{AmbrosioKirchheim2000} for metric currents of finite mass, and subsequently by Lang~\cite[Proposition~2.4 and Theorem~2.5]{Lang2011} without the finite mass assumption, in the setting of locally compact spaces and compactly supported test functions $f$.
We follow Lang's arguments, adapting them to our setting: the compactness of supports is only used to make certain sums finite, and we replace it by a truncation of the functions $\pi_i$.
We include the proofs for completeness.

We use the following piecewise affine functions $\R \to \R$.
For $k \in \Z$, let $\lambda_k$ be equal to $1$ on $[2k, 2k+1]$, to $0$ outside $(2k-1, 2k+2)$, and affine on the two remaining intervals, so that $\sum_{k \in \Z} \lambda_k = 1$.
Let $c_k := 2k$ if $k$ is even and $c_k := 2k+2$ if $k$ is odd.
Let $s$ (resp.\ $\bar{s}$) be equal to $c_k$ on $[2k-1, 2k+2]$ for every even (resp.\ odd) $k$, and affine on the complementary intervals.
Finally, let $\tau := \sum_{k \in \Z} c_k \lambda_k$.
The functions $s$, $\bar{s}$ and $\tau$ are $4$-Lipschitz and vanish at $0$.
Moreover, since $c_{k+2} = c_k + 4$, they satisfy $s(t+4) = s(t) + 4$, and similarly for $\bar{s}$ and $\tau$; hence $s - \mathrm{id}$, $\bar{s} - \mathrm{id}$ and $\tau - \mathrm{id}$ are continuous and $4$-periodic, thus bounded.
For $n \geq 1$, we rescale $s_n \colon t \mapsto s(nt)/n$, and similarly for $\bar{s}_n$ and $\tau_n$, and we define $\lambda_{k,n} \colon t \mapsto \lambda_k(nt)$.
Then $(s_n)$, $(\bar{s}_n)$ and $(\tau_n)$ converge uniformly to the identity, with the same Lipschitz constants.
On the support of $\lambda_{k,n}$, the function $s_n$ is equal to $c_k/n$ if $k$ is even, $\bar{s}_n$ is equal to $c_k/n$ if $k$ is odd.
Moreover, $\tau_n = \sum_{k \in \Z} (c_k/n) \lambda_{k,n}$.

Finally, for $R > 0$, the truncation $t_R\colon t \mapsto \max\{-R, \min\{R, t\}\}$ is $1$-Lipschitz and vanishes at $0$, and $t_R \circ \pi \wstarto \pi$ in $\rmLip_0(X)$ as $R \to \infty$, for every $\pi \in \rmLip_0(X)$.

\begin{Proposition}[Alternating property]
\label{prop:alternating}
Let $m \geq 2$ and $T \in \calD_m(X)$ be a metric $m$-current.
Then $T(f, \pi_1, \dots, \pi_m) = 0$ whenever $\pi_i = \pi_j$ for some $i \neq j$.
Consequently, $T(f, \pi_{\sigma(1)}, \dots, \pi_{\sigma(m)}) = (\rmsign \sigma) \, T(f, \pi_1, \dots, \pi_m)$ for every permutation $\sigma$ of $\{1, \dots, m\}$.
\end{Proposition}

\begin{proof}
Freezing the other arguments, we may assume that $m = 2$, and we have to show that $T(f, \pi, \pi) = 0$ for $\pi \in \rmLip_0(X)$.
Assume first that $\pi$ is bounded.
Fix $n \geq 1$.
Since $\sum_{k \in \Z} \lambda_{k,n} \circ \pi = 1$ and only finitely many terms are nonzero,
\[
T(f, s_n \circ \pi, \bar{s}_n \circ \pi)
= \sum_{k \in \Z} T\left((\lambda_{k,n} \circ \pi) f, s_n \circ \pi,
\bar{s}_n \circ \pi\right).
\]
The support of $(\lambda_{k,n} \circ \pi) f$ is contained in $\{\pi \in [(2k-1)/n, (2k+2)/n]\}$, on which $s_n \circ \pi$ is constant if $k$ is even, and $\bar{s}_n \circ \pi$ is constant if $k$ is odd.
By locality, every term vanishes.
As $n \to \infty$, the functions $s_n \circ \pi$ and $\bar{s}_n \circ \pi$, which belong to $\rmLip_0(X)$, converge uniformly to $\pi$ with bounded Lipschitz constants, hence weak* in $\rmLip_0(X)$.
The continuity axiom gives $T(f, \pi, \pi) = 0$.

For a general $\pi$, we apply the above to the bounded functions $t_R \circ \pi$ and let $R \to \infty$.
The last assertion follows, since an alternating multilinear map is antisymmetric.
\end{proof}

\begin{Lemma}[Product rule]
\label{lem:product}
Let $m\geq1$, $T \in \calD_m(X)$ and $g, h \in \rmLip_0(X) \cap \rmLipb(X)$.
Then, for all $f \in \rmLipb(X)$ and $\pi_2, \dots, \pi_m \in \rmLip_0(X)$,
\[
T(f, gh, \pi_2, \dots, \pi_m) = T(fg, h, \pi_2, \dots, \pi_m)
+ T(fh, g, \pi_2, \dots, \pi_m).
\]
\end{Lemma}

\begin{proof}
Freezing the variables $\pi_2, \dots, \pi_m$, we may assume that $m = 1$.
Writing $gh = \left((g+h)^2 - (g-h)^2\right)/4$, it suffices to show that $T(f, g^2) = 2 T(fg, g)$.
Fix $n \geq 1$.
As in the previous proof,
\[
T\left(f, (s_n \circ g)(\bar{s}_n \circ g)\right)
= \sum_{k \in \Z} T\left((\lambda_{k,n} \circ g) f,
(s_n \circ g)(\bar{s}_n \circ g)\right)
\]
is a finite sum since $g$ is bounded.
On the support of $(\lambda_{k,n} \circ g) f$, one of the factors $s_n \circ g$ and $\bar{s}_n \circ g$ is equal to $c_k/n$, so that the product differs from $\frac{c_k}{n} (s_n + \bar{s}_n) \circ g$ by a constant there.
By locality,
\[
T\left(f, (s_n \circ g)(\bar{s}_n \circ g)\right)
= \sum_{k \in \Z} \frac{c_k}{n}  T\left((\lambda_{k,n} \circ g) f,
(s_n + \bar{s}_n) \circ g\right)
= T\left((\tau_n \circ g) f, (s_n + \bar{s}_n ) \circ g\right).
\]
As $n \to \infty$, since $g$ is bounded, we have $(s_n \circ g)(\bar{s}_n \circ g) \wstarto g^2$ and $(s_n + \bar{s}_n) \circ g \wstarto 2g$ in $\rmLip_0(X)$, and $(\tau_n \circ g) f \wstarto gf$ in $\rmLipb(X)$.
The continuity axiom yields $T(f, g^2) = 2T(fg, g)$.
\end{proof}

\begin{Proposition}[Chain rule]
\label{prop:chainrule}
Let $d,m \geq 1$, $T \in \calD_m(X)$, $\pi_1, \dots, \pi_d \in \rmLip_0(X)$, and write $\pi = (\pi_1, \dots, \pi_d) \colon X \to \R^d$.
Let $g \in C^1(\R^d)$ be such that $g(0) = 0$ and $\nabla g$ is bounded and Lipschitz.
Then, for every $f \in \rmLipb(X)$ and all $\pi'_2, \dots, \pi'_m \in \rmLip_0(X)$,
\[
T(f, g \circ \pi, \pi'_2, \dots, \pi'_m) =
\sum_{k=1}^d T\left(f \, (\partial_k g \circ \pi), \pi_k, \pi'_2, \dots,
\pi'_m\right).
\]
\end{Proposition}

\begin{proof}
Note that $g \circ \pi \in \rmLip_0(X)$ and $f \, (\partial_k g \circ \pi) \in \rmLipb(X)$.
Again, we may assume that $m = 1$.
Assume first that $\pi$ is bounded, with values in a compact cube $Q \subset \R^d$.
For monomials $g$ of positive degree, the formula follows from Lemma~\ref{lem:product} by induction on the degree, since the functions $\pi_k$ are now bounded; by linearity, it holds for polynomials vanishing at~$0$.
If $g \in C^2(\R^d)$, there is a sequence of polynomials $(p_n)$ vanishing at $0$ such that $(p_n)$, $(\nabla p_n)$ and $(\nabla^2 p_n)$ converge uniformly on $Q$ to $g$, $\nabla g$ and $\nabla^2 g$, respectively.
Then $p_n\circ \pi \wstarto g \circ \pi$ in $\rmLip_0(X)$ and $f \, (\partial_k p_n \circ \pi) \wstarto f \, (\partial_k g \circ \pi)$ in $\rmLipb(X)$, and the continuity axiom gives the formula for $g$.
If $g$ is only $C^1$ with a Lipschitz gradient, we apply this to $g_\varepsilon - g_\varepsilon(0)$, where the $g_\varepsilon = g * \rho_\varepsilon$ are smooth mollifications of $g$; they converge uniformly to $g$, and their gradients converge uniformly to $\nabla g$, with Lipschitz constants bounded by $\rmLip(\nabla g)$.
We then let $\varepsilon \to 0$.

For a general unbounded $\pi$, we apply the above to $t_R \circ \pi = (t_R \circ \pi_1, \dots, t_R \circ \pi_d)$.
As $R \to \infty$, $g \circ t_R \circ \pi \to g \circ \pi$ pointwise, with Lipschitz constants bounded by $\|\nabla g\|_\infty \rmLip(\pi)$, and $f \, (\partial_k g \circ t_R \circ \pi) \to f \, (\partial_k g \circ \pi)$ pointwise, with norms bounded in $\rmLipb(X)$ because $\partial_k g$ is bounded and Lipschitz.
The continuity axiom concludes the proof.
\end{proof}

\subsection{Convolution of metric currents}

For any metric $m$-current $T \in \calD_m(\R^d)$, we define the \emph{convolution}
\begin{align}
    \label{eq:convol}
T * \rho_\varepsilon(f, \pi_1, \dots, \pi_m) & = 
\int_{\R^d} \rho_\varepsilon(h)  \tau_{h\#} T(f, \pi_1, \dots, \pi_m) \, dh \\ & =
\int_{\R^d} \rho_\varepsilon(h) T(f \circ \tau_h, \pi_1 \circ \tau_h - \pi_1(h), \dots, \pi_m \circ \tau_h - \pi_m(h)) \, dh \notag
\end{align}
with $\tau_{h}$ denoting the translation $x \mapsto x+h$.
We claim that $T * \rho_\varepsilon$ is a metric $m$-current.

Indeed, for any sequence $(h_n)$ that converges to some $h \in \R^d$, one has $f \circ \tau_{h_n} \wstarto f \circ \tau_{h}$ in $\rmLipb(\R^d)$, and analogously $\pi_i \circ \tau_{h_n} - \pi_i(h_n) \wstarto \pi_i \circ \tau_{h} - \pi_i(h)$ in $\rmLip_0(\R^d)$.
These two convergence properties and the continuity axiom guarantee that the function to be integrated in~\eqref{eq:convol} is continuous.
Since moreover,
\[
|\rho_\varepsilon(h) \tau_{h\#} T(f, \pi_1, \dots, \pi_m)| \leq
\rho_\varepsilon(h) \|T\|_{\calD_m(\R^d)} \|f\|_{\rmLipb(\R^d)} \prod_{i=1}^m \rmLip \pi_i,
\]
the integral in~\eqref{eq:convol} is convergent.
The locality of $T * \rho_\varepsilon$ is inherited from that of $T$ in a straightforward manner.
Let us check the continuity of $T * \rho_\varepsilon$.
For that purpose, consider weak* convergent sequences $f_n \wstarto f$ and $\pi_{i,n} \wstarto \pi_i$ for $1 \leq i \leq m$.
For any $h$, one estimates
\[
|\rho_\varepsilon(h) \tau_{h\#} T(f_n, \pi_{1,n}, \dots, \pi_{m,n})| \leq \rho_\varepsilon(h) \|T\|_{\calD_m(\R^d)} \sup_{n \in \N} \|f_n\|_{\rmLipb(\R^d)} \prod_{i=1}^m \sup_{n \in \N} \rmLip \pi_{i,n}.
\]
Thus one may apply dominated convergence to deduce that
\[
T*\rho_\varepsilon(f_n, \pi_{1,n}, \dots, \pi_{m,n}) \to T*\rho_\varepsilon(f, \pi_1, \dots, \pi_m)
\]
as $n \to \infty$.
If $T$ has finite mass, the mass inequality in~\eqref{eq:convol} and Fubini's theorem show that $\|T*\rho_\varepsilon\|\leq \|T\|*\rho_\varepsilon$, where the latter is the convolution of the mass measure with the probability density $\rho_\varepsilon$.
In particular,
\begin{equation}
\label{eq:metric-mass-convolution}
\calM(T*\rho_\varepsilon)\leq\calM(T).
\end{equation}

The following lemma addresses the smoothing of metric currents.
Since it is not needed until~\S\ref{subsec:Upsilon}, the reader may safely postpone it until then.
We will see later that part~(A) can in fact be strengthened to a strong convergence result, see the remark after Theorem~\ref{thm:caracDm}.

\begin{Lemma}
\label{lem:34}
    Let $T \in \calD_{m}(\R^d)$.
    \begin{itemize}
        \item[\upshape{(A)}] $T * \rho_\varepsilon \rightharpoonup T$ weakly\footnote{Throughout this paper, we follow the terminology of functional analysis, distinguishing between the weak topology $\sigma(E,E^*)$ of a Banach space $E$ and the weak* topology $\sigma(E^*,E)$ of its dual. This differs from a common usage in geometric measure theory, where the term weak convergence often refers to weak* convergence. In particular, weak convergence in $\calD_m(\R^d)$ means convergence against every member of its Banach dual, not merely pointwise convergence on tuples of Lipschitz functions.} in $\calD_m(\R^d)$ as $\varepsilon \to 0$.
        \item[\upshape{(B)}] If $T \in \calDnucl_{m}(\R^d)$, then $ \lim_{\varepsilon \to 0} \calFnucl(T * \rho_\varepsilon - T) = 0$.
    \end{itemize}
\end{Lemma}

\begin{proof}
    (A) We first show that $T * \rho_\varepsilon(f, \pi_1, \dots, \pi_m) \to T (f, \pi_1, \dots, \pi_m)$ for all $f \in \rmLipb(\R^d)$ and $\pi_1, \dots, \pi_m \in\rmLip_0(\R^d)$.
    In fact, this follows from the continuity of the function $h \mapsto \tau_{h\#}T(f, \pi_1, \dots, \pi_m)$, already established, and the convolution formula~\eqref{eq:convol}.

    As observed before, the restriction map $S \mapsto S_{\mid K_{\R^d}}$, where $K_{\R^d}$ is the metrizable compact set defined in~\eqref{eq:KX}, is an isometric embedding $\iota \colon \calD_m(\R^d) \to C(K_{\R^d})$.
    Therefore, by the Hahn--Banach theorem, for any continuous linear form $\lambda \in \calD_m(\R^d)^*$, there is a continuous linear ``extension'' $s \in C(K_{\R^d})^*$ such that $\lambda = s \circ \iota$.
    By the Riesz representation theorem, $s$ corresponds to a signed Borel measure $\mu$ on $K_{\R^d}$.
    Therefore, for all $S \in \calD_m(\R^d)$,
    \[
    \lambda(S) = \int_{K_{\R^d}} S(f, \pi_1, \dots, \pi_m) \, d\mu(f, \pi_1, \dots, \pi_m).
    \]
    Applying this identity to $T * \rho_\varepsilon$ and $T$, one readily observes that the limit $\lambda(T * \rho_\varepsilon) \to \lambda(T)$ as $\varepsilon \to 0$ follows from Lebesgue's dominated convergence theorem.

    \medskip
    (B) By Proposition~\ref{prop:pushforward-nuclear} and its proof, the metric $m$-currents $\tau_{h\#} T$ are nuclear, of norm $\calFnucl(\tau_{h\#} T) \leq \calFnucl(T)$, and $\tau_{h\#} T = L_h(T)$, with
    \[
    L_h := \calFb(\tau_h) \otimes_\pi \calF(\tau_h) \otimes_\pi \cdots \otimes_\pi \calF(\tau_h).
    \]
    Let us first show that the map $h \mapsto \calF(\tau_h)(\beta)$ is continuous, for every $\beta \in \calF(\R^d)$.
    Fix $\varepsilon' > 0$.
    There is a finite linear combination $\sum_{i = 0}^n \lambda_i \delta_{x_i}$ such that
    \[
    \left\| \beta - \sum_{i=0}^n \lambda_i \delta_{x_i} \right\|_{\calF(\R^d)} \leq \varepsilon'.
    \]
    Without loss of generality, we assume that $x_0 = 0$ and $\sum_{i=0}^n \lambda_i = 0$.
    Since $\calF(\tau_h)$ has norm $\rmLip(\tau_h) = 1$, one has
    \[
    \left\| \calF(\tau_h)(\beta) - \sum_{i=0}^n \lambda_i \delta_{x_i + h} \right\|_{\calF(\R^d)} \leq \varepsilon'.
    \]
    Moreover, the function $h \mapsto \sum_{i=0}^n \lambda_i \delta_{x_i + h}$ is continuous.
    It ensures that $h \mapsto \calF(\tau_h)(\beta)$ is a uniform limit of continuous functions, hence it is itself continuous.
    One proves similarly that $h \mapsto \calFb(\tau_h)(\alpha)$ is continuous for every $\alpha \in \calFb(\R^d)$.

    It follows that the map $h \mapsto L_h(u)$ is continuous for every elementary tensor of the form $\alpha \otimes \beta_1 \otimes \cdots \otimes \beta_m$, then, for every tensor in the algebraic tensor product $\calFb(\R^d) \otimes \calF(\R^d)^{\otimes m}$.

    Since $\|L_h\| \leq 1$ and $T$ is approximated by such $u$, we conclude that $h \mapsto L_h(T) = \tau_{h\#}T$ is continuous.
    In addition, one has the estimate $\calFnucl( \rho_\varepsilon(h) \tau_{h\# } T ) \leq \rho_\varepsilon(h) \calFnucl(T)$, hence the right-hand side in
    \[
    T * \rho_\varepsilon = \int_{\R^d} \rho_\varepsilon(h) \tau_{h\#} T \, dh
    \]
    makes sense as a Bochner integral in the separable space $\calFb(\R^d) \hat\otimes_\pi \calF(\R^d)^{\hat\otimes_\pi m}$, and the equality is checked by evaluating at any $(f, \pi_1, \dots, \pi_m)$.
    This shows first that $T * \rho_\varepsilon \in \calDnucl_{m}(\R^d)$.

    Finally,
    \begin{align*}
        \calFnucl \left( T * \rho_\varepsilon - T \right) & = \calFnucl \left( \int_{\R^d} \rho_\varepsilon (h) ( \tau_{h\#} T - T) \, dh \right) \\
        & \leq \sup_{|h|\leq\varepsilon}\calFnucl(\tau_{h\#}T-T)\longrightarrow0
    \end{align*}
    as $\varepsilon\to0$, by the continuity just established.
\end{proof}

\subsection{De Rham current associated to a metric current}
\label{subsec:metric2FF}
To each metric $m$-current $T$ over $\R^d$, one associates the de Rham $m$-current $C_m(T)$ defined by
    \[
C_m(T)(\omega) = \sum_{1 \leq i_1 < \dots < i_m \leq d} T(\omega_{i_1, \dots, i_m}, x_{i_1}, \dots, x_{i_m}), \qquad \omega \in C^\infty_c(\R^d; {\textstyle \bigwedge^m \R^d}),
\]
where $x_1, \dots, x_d$ denote the coordinate functions on $\R^d$ and
\[
\omega = \sum_{i_1 < \cdots < i_m} \omega_{i_1, \dots, i_m} dx_{i_1} \wedge \cdots \wedge dx_{i_m}.
\]
The functional $C_m(T)$ is linear and satisfies
\begin{equation}
\label{eq:comparison-bound}
|C_m(T)(\omega)|\leq\|T\|_{\calD_m(\R^d)}\sum_I\|\omega_I\|_{\rmLipb(\R^d)}.
\end{equation}
The right-hand side is controlled by the $C^1$ norm of $\omega$, so $C_m(T)$ is indeed a de Rham current.
We call $C_m \colon \calD_m(\R^d) \to \calDDR_m(\R^d)$ the \emph{comparison map}.
\begin{Proposition}
\label{prop:comparison}
The comparison map has the following properties.
\begin{itemize}
    \item[\upshape{(A)}] The map $C_m$ is injective.
    \item[\upshape{(B)}] For $m \geq 1$, the following diagram commutes:
\[
\begin{tikzcd}
    \calD_m(\R^d) \arrow[r, "\partial"] \arrow[d, "C_m"] & \calD_{m-1}(\R^d) \arrow[d, "C_{m-1}"] \\
    \calDDR_m(\R^d) \arrow[r, "\partial"]  & \calDDR_{m-1}(\R^d)
\end{tikzcd}
\]
\item[\upshape{(C)}] A metric current $T\in\calD_m(\R^d)$ has finite mass if and only if $C_m(T)$ has finite mass.
In addition, the map $C_m$ restricts to a Banach space isomorphism $\calN_m(\R^d) \to \bN_m(\R^d)$ between normal metric currents and normal de Rham currents.
\item[\upshape{(D)}] For any $T\in\calD_m(\R^d)$ and $\varepsilon>0$, the regularization $C_m(T)*\rho_\varepsilon$ is a normal current and
\[
C_m(T*\rho_\varepsilon)=C_m(T)*\rho_\varepsilon.
\]
\end{itemize}
\end{Proposition}

\begin{proof}
(A) Let $f\in C^\infty_c(\R^d)$ and let $\pi_1,\dots,\pi_m\in C^\infty(\R^d)\cap\rmLip_0(\R^d)$ have Lipschitz gradients.
Successive applications of Proposition~\ref{prop:chainrule}, together with Proposition~\ref{prop:alternating}, yield
\begin{align*}
T(f,\pi_1,\dots,\pi_m)
&=\sum_{i_1,\dots,i_m=1}^d T\left(f\prod_{k=1}^m\partial_{i_k}\pi_k,x_{i_1},\dots,x_{i_m}\right)\\
&=C_m(T)(f\,d\pi_1\wedge\cdots\wedge d\pi_m).
\end{align*}
Consequently, if $C_m(T)=0$, then $T$ vanishes on all such tuples.
Every member of $\rmLipb(\R^d)$ can be approximated weak* by smooth compactly supported functions, by mollification and cut-off, and every member of $\rmLip_0(\R^d)$ can be approximated weak* by smooth functions vanishing at the origin and having Lipschitz gradients, by mollification and subtraction of the value at the origin.
The continuity axiom therefore gives $T=0$.
The same argument applies when $m=0$, with the empty-product convention.

\medskip

(B) Let $\omega \in C^\infty_c(\R^d; \bigwedge^{m-1} \R^d)$ and let $i_1 < \dots < i_{m-1}$.
By Proposition~\ref{prop:chainrule}, applied with $f = 1$, $\pi = (x_1, \dots, x_d)$ the identity map of $\R^d$ and $g = \omega_{i_1, \dots, i_{m-1}} - \omega_{i_1, \dots, i_{m-1}}(0)$,
\begin{align*}
\partial T(\omega_{i_1, \dots, i_{m-1}}, x_{i_1}, \dots, x_{i_{m-1}})
& = T(1, \omega_{i_1, \dots, i_{m-1}} - \omega_{i_1, \dots, i_{m-1}}(0), x_{i_1}, \dots, x_{i_{m-1}})
\\ & = \sum_{k=1}^d T(\partial_k \omega_{i_1, \dots, i_{m-1}}, x_k, x_{i_1}, \dots, x_{i_{m-1}}).
\end{align*}
By Proposition~\ref{prop:alternating}, the terms with $k \in \{i_1, \dots, i_{m-1}\}$ vanish.
Otherwise, let $j_0 < \dots < j_{m-1}$ be the increasing rearrangement of $k, i_1, \dots, i_{m-1}$, with $k = j_\ell$.
Then
\[
T(\partial_k \omega_{i_1, \dots, i_{m-1}}, x_k, x_{i_1}, \dots, x_{i_{m-1}}) =
(-1)^{\ell} T(\partial_{j_\ell} \omega_{j_0, \dots, j_{\ell-1}, j_{\ell+1}, \dots, j_{m-1}}, x_{j_0}, \dots, x_{j_{m-1}}).
\]
Summing over $i_1, \dots, i_{m-1}$ and $k$, and using the formula for the coefficients of $d\omega$ in~\S\ref{subsec:flatforms}, we get
\begin{align*}
C_{m-1}(\partial T)(\omega)
& = \sum_{j_0 < \cdots < j_{m-1}} T\left( \sum_{\ell=0}^{m-1} (-1)^{\ell}
\partial_{j_\ell} \omega_{j_0, \dots, j_{\ell-1}, j_{\ell+1}, \dots, j_{m-1}}, x_{j_0}, \dots, x_{j_{m-1}} \right) \\ &
= \sum_{j_0 < \cdots < j_{m-1}} T\left((d\omega)_{j_0, \dots, j_{m-1}}, x_{j_0}, \dots, x_{j_{m-1}} \right) \\ & 
= C_m(T)(d\omega) \\
& = \boldsymbol{\partial} C_m(T)(\omega).
\end{align*}

(C) This is the analogue, in our setting, of~\cite[Theorem~5.5(2),(3)]{Lang2011}, and Lang's proof carries over with minor changes; we only indicate them.
As in~\cite[Theorem~5.5(2)]{Lang2011}, one has $\|T\| \leq \|C_m(T)\| \leq \binom{d}{m} \|T\|$ for all $T \in \calM_m(\R^d)$.
Conversely, if $C_m(T)$ has finite mass, the comparison identity in~(A) and the comass inequality give
\[
|T(f,\pi_1,\dots,\pi_m)|\leq \prod_{i=1}^m\rmLip\pi_i\int_{\R^d}|f|\,d\|C_m(T)\|
\]
for the smooth test tuples considered there.
The weak* approximations described in~(A), with bounded first arguments and with the Lipschitz constants of the differential arguments not increased, extend this inequality to all test tuples, by the continuity axiom and dominated convergence with respect to the finite measure $\|C_m(T)\|$.
Thus $T$ has finite mass and $\|T\|\leq\|C_m(T)\|$.
Together with~(A) and~(B), this shows that $C_m$ maps $\calN_m(\R^d)$ injectively into $\bN_m(\R^d)$, with
\[
\calN(T)\leq\bN(C_m(T))\leq\max\left\{\binom{d}{m},\binom{d}{m-1}\right\}\calN(T)
\]
when $m\geq1$, and $\calN(T)=\bN(C_0(T))$ when $m=0$.
For the surjectivity, given $\boldsymbol{S} \in \bN_m(\R^d)$, one defines
\[
T(f, \pi_1, \dots, \pi_m) := \lim_{k \to \infty} \boldsymbol{S}\bigl(f^k \, d\pi_1^k \wedge \cdots \wedge d\pi_m^k\bigr),
\]
where $f^k$ and $\pi_i^k$ are mollifications of $f$ and $\pi_i$.
The existence of the limit, as well as the locality and continuity of $T$, follow from the classical analogue of the uniform continuity of normal currents~\cite[(5.4)]{Lang2011}.
The only differences with~\cite{Lang2011} are that our functions $f$ need not have compact support, and that weak* convergence in $\rmLip_0(\R^d)$ only yields locally uniform convergence.
Both issues are handled by a cut-off argument, using the finiteness of $\bM(\boldsymbol{S})$ and $\bM(\boldsymbol{\partial S})$.
Clearly $C_m(T) = \boldsymbol{S}$.

\medskip

(D) Let $\varepsilon>0$.
For each coefficient $\omega_I$ of a test form $\omega$, Young's inequality gives
\[
\|\omega_I*\rho_\varepsilon\|_{\rmLipb(\R^d)}\leq\max\{1,\varepsilon^{-1}\|D\rho\|_{L^1}\}\|\omega_I\|_\infty.
\]
Applying~\eqref{eq:comparison-bound} to $\omega*\rho_\varepsilon$, we obtain
\[
\bM(C_m(T)*\rho_\varepsilon)\leq\binom{d}{m}\max\{1,\varepsilon^{-1}\|D\rho\|_{L^1}\}\|T\|_{\calD_m(\R^d)}.
\]
When $m\geq1$, by~(B) and the commutation of convolution with the boundary operator, we have
\[
\boldsymbol{\partial}(C_m(T)*\rho_\varepsilon)=C_{m-1}(\partial T)*\rho_\varepsilon.
\]
Applying the same estimate to $\partial T\in\calD_{m-1}(\R^d)$ shows that the boundary also has finite mass.
Thus $C_m(T)*\rho_\varepsilon$ is a normal current.

Since $x_i \circ \tau_h - x_i(h) = x_i$, the definition of the convolution gives
\begin{align*}
C_m(T * \rho_\varepsilon)(\omega)
& = \int_{\R^d} \rho_\varepsilon(h) \sum_{i_1 < \cdots < i_m} T(\omega_{i_1 , \dots , i_m} \circ \tau_h, x_{i_1}, \dots, x_{i_m}) \, dh \\
& = \sum_{i_1 < \cdots < i_m} T\left( \int_{\R^d} \rho_\varepsilon(h) \, \omega_{i_1, \dots, i_m} \circ \tau_h \, dh,
 x_{i_1}, \dots, x_{i_m} \right).
\end{align*}
The exchange of $T$ and of the integral is justified because $h \mapsto \omega_{i_1, \dots, i_m} \circ \tau_h$ is continuous from $\R^d$ to $\rmLipb(\R^d)$ for the norm topology, so that the integral is a Bochner integral in $\rmLipb(\R^d)$, on which $T(\cdot, x_{i_1}, \dots, x_{i_m})$ is a bounded linear form.
Since $\rho$ is even,
\[
\int \rho_\varepsilon(h) \, \omega_{i_1, \dots, i_m} \circ \tau_h \, dh =
\omega_{i_1, \dots, i_m} * \rho_\varepsilon,
\]
and the right-hand side equals $C_m(T)(\omega * \rho_\varepsilon) = (C_m(T) * \rho_\varepsilon)(\omega)$.
\end{proof}

\section{Nuclearity of flat chains}
\label{sec:nuclear-flat}

\subsection{\texorpdfstring{Dual space of $\calFb(\R^d) \hat\otimes_\pi \calF(\R^d)^{\hat{\otimes}_\pi m}$}{Dual space of the projective tensor product}}
\label{subsec:Hmd}

For reasons that will soon become clear, we will consider differential forms on both $\R^d$ and the product space $(\R^d)^{m+1}$.
A typical point of $\R^d$ is denoted by $x$, whereas points of $(\R^d)^{m+1}$ are written in boldface: $\boldx = (x^{(0)}, \dots, x^{(m)})$.
We let $\operatorname{pr}_k \colon (\R^d)^{m+1} \to \R^d$ be the projection onto the $k$-th factor $\boldx \mapsto x^{(k)}$.

Recall that elements of $\calFb(\R^d) \hat\otimes_\pi \calF(\R^d)^{\hat\otimes_\pi m}$ are $(m+1)$-linear forms defined on $\rmLipb(\R^d) \times \rmLip_0(\R^d)^m$, with no locality condition (in the sense of metric currents) imposed on them.
Applying Theorem~\ref{thm:L1tensor} componentwise and using the continuous linear maps introduced in \S\ref{subsec:LFspaces} and \S\ref{subsec:Lipb}, one can show, for instance, that the multilinear map
\[
(f, \pi_1, \dots, \pi_m) \mapsto \int_{(\R^d)^{m+1}}
f(x^{(0)}) \, \xi(\boldx) \bigl(\nabla \pi_1(x^{(1)}), \dots,
\nabla \pi_m(x^{(m)})\bigr) \, d\boldx,
\]
where $\xi$ is an $L^1$ field over $(\R^d)^{m+1}$ of $m$-linear maps on $\R^d \times \cdots \times \R^d$, defines an element in the projective tensor product $\calFb(\R^d) \hat\otimes_\pi \calF(\R^d)^{\hat\otimes_\pi m}$.
Here the non-locality is witnessed by the fact that the gradients $\nabla \pi_1, \dots, \nabla \pi_m$ are evaluated at independent points.

We therefore expect the dual of $\calFb(\R^d) \hat\otimes_\pi \calF(\R^d)^{\hat\otimes_\pi m}$ to be a large space of generalized differential forms on the product space $(\R^d)^{m+1}$.
This is made precise by the following definition and the subsequent duality result, Theorem~\ref{thm:duality}.
\begin{Definition}
  Let $0 \leq m \leq d$ be integers.
  We define $\bH^{m, d}$ as the subspace of $\bF^m((\R^d)^{m+1})$ consisting of all flat $m$-forms $\omega$ such that
  \begin{itemize}
  \item $\omega$ is of type $(0, 1, \dots, 1)$, \ie it has the form
  \begin{equation}
  \label{eq:type01}
  \omega = \sum_{1 \leq i_1, \dots, i_m \leq d} \omega_{i_1, \dots, i_m} \, dx_{i_1}^{(1)} \wedge \cdots \wedge dx_{i_m}^{(m)}
  \end{equation}
  \item $d\omega$ is of type $(1, 1, \dots, 1)$, \ie it has the form
  \[
  d \omega = \sum_{1 \leq i_0, \dots, i_m \leq d} (d \omega)_{i_0, \dots, i_m} \, dx_{i_0}^{(0)} \wedge dx_{i_1}^{(1)} \wedge \cdots \wedge dx_{i_m}^{(m)}
  \]
  \end{itemize}
\end{Definition}
The type constraint in~\eqref{eq:type01} allows us to encode arbitrary, not necessarily alternating, tensors as alternating covectors on the product space.
Indeed, for $m\geq1$, the linear map induced by
\[
\begin{aligned}
((\R^d)^*)^m &\longrightarrow {\textstyle\bigwedge^m}(\R^d)^{m+1},\\
(\alpha_1,\dots,\alpha_m)&\longmapsto
\operatorname{pr}_1^\#\alpha_1\wedge\cdots\wedge\operatorname{pr}_m^\#\alpha_m
\end{aligned}
\]
is an isomorphism from the $m$-fold ordinary tensor product of $(\R^d)^*$ onto the subspace of $m$-covectors of type $(0,1,\dots,1)$, as is seen on the canonical bases.
In particular, no symmetry or antisymmetry condition is imposed on the array of coefficients $\omega_{i_1,\dots,i_m}$.
In a qualified sense these covectors are of maximal degree: they involve exactly one differential from each of the last $m$ factors, so their restrictions to products of one-dimensional subspaces of these factors are top-degree covectors.
The analogous observations apply to covectors of type $(1,\dots,1)$, now involving all $m+1$ factors.
It is through these type constraints that we reconcile the ordinary tensor products under consideration with the exterior algebra of the product space.
The maximal-degree observation does not imply that the forms are closed on the full product space.

Taking the distributional exterior derivative in~\eqref{eq:type01} yields
\[
d \omega = \sum_{k=0}^m \sum_{1 \leq i_0, \dots, i_m \leq d} \frac{\partial \omega_{i_1, \dots, i_m}}{\partial x_{i_0}^{(k)}} 
dx_{i_0}^{(k)} \wedge dx_{i_1}^{(1)} \wedge \cdots \wedge dx_{i_m}^{(m)}.
\]
The term corresponding to $k = 0$ is the only one of type $(1, 1, \dots, 1)$.
The next term, corresponding to $k=1$, is the component of type $(0, 2, 1, \dots, 1)$, and so on.
Thus the condition that $d\omega$ be of type $(1, 1, \dots, 1)$ says exactly that all the $k \geq 1$ components vanish, \ie that $\omega$ is closed in each variable $x^{(k)}$ separately, for $k \geq 1$: for every $k \in \{1, \dots, m\}$, every pair $i, j \in \{1, \dots, d\}$, and all indices $i_1, \dots, i_{k-1}, i_{k+1}, \dots, i_m$,
\begin{equation}
    \label{eq:closed_in_y}
\frac{\partial \omega_{i_1, \dots, i_{k-1}, j, i_{k+1}, \dots,
i_m}}{\partial x^{(k)}_i} =
\frac{\partial \omega_{i_1, \dots, i_{k-1}, i, i_{k+1}, \dots,
i_m}}{\partial x^{(k)}_j}
\end{equation}
holds in the sense of distributions; and that, in addition, the remaining ($k=0$) component
\[
(d\omega)_{i_0, \dots, i_m} = \frac{\partial \omega_{i_1, \dots,
i_m}}{\partial x^{(0)}_{i_0}}
\]
belongs to $L^\infty((\R^d)^{m+1})$ for all $1 \leq i_0, \dots, i_m \leq d$.

One can already sense that $\bH^{m,d}$ is itself a dual space, being a weak* closed subspace of the dual space $\bF^m((\R^d)^{m+1})$.
Indeed:
\begin{Lemma}	
\label{lem:weak*closed}
  $\bH^{m, d}$ is a weak* closed subspace of $\bF^m( (\R^d)^{m+1} )$.
\end{Lemma}
\begin{proof}
Let $U=(\R^d)^{m+1}$, and let $V$ and $W$ denote the subspaces of $\bigwedge^m U$ and $\bigwedge^{m+1} U$ consisting of covectors of type $(0,1,\dots,1)$ and $(1,\dots,1)$, respectively.
For any finite-dimensional normed space $E$ and linear subspace $V_0\subset E$, the space $L^\infty(U;V_0)$ is weak* closed in $L^\infty(U;E)$.
Indeed, if $q:E\to E/V_0$ is the quotient map, then the operator $u\mapsto q\circ u$ from $L^\infty(U;E)$ to $L^\infty(U;E/V_0)$ is weak* continuous, being the adjoint of the operator induced by $q^*$ on the corresponding $L^1$ spaces, and its kernel is precisely $L^\infty(U;V_0)$.
Now
\[
\bH^{m,d}=\{\omega\in\bF^m(U):\omega\in L^\infty(U;V),\ d\omega\in L^\infty(U;W)\}.
\]
The maps $\omega\mapsto\omega$ and $\omega\mapsto d\omega$ into the respective $L^\infty$ spaces are weak* continuous by Theorems~\ref{thm:flat-cochains-representation} and~\ref{thm:flat-chains-representation}, so the conclusion follows.
\end{proof}

Recall from Theorems~\ref{thm:repr-F(R^d)} and~\ref{thm:repr-Fb(R^d)} that every element of $\calF(\R^d)$ can be represented as $\rmdiv g$, and every element of $\calFb(\R^d)$ as $T_h+\rmdiv g$, where $h$ and $g$ are summable scalar and vector fields, respectively.
Consequently, every elementary tensor in the projective tensor product under consideration can be written in the form
\[
(T_h+\rmdiv f_0)\otimes\rmdiv f_1\otimes\cdots\otimes\rmdiv f_m,
\]
where $h\in L^1(\R^d)$ and $f_0,\dots,f_m\in L^1(\R^d;\R^d)$.
The duality bracket in the following theorem is described in terms of these representations, and part of the proof consists in showing that it is independent of their choice.

\begin{Theorem}
\label{thm:duality}
The dual space of $\calFb(\R^d) \hat\otimes_\pi \calF(\R^d)^{\hat\otimes_\pi m}$ is $\bH^{m, d}$, with a duality bracket characterized by
\begin{multline*}
  \bigl\langle \, (T_h + \rmdiv f_0) \otimes \rmdiv f_1 \otimes
  \cdots \otimes \rmdiv f_m, \omega \bigr\rangle
  \\[4pt]
  \begin{aligned}
    = \; & (-1)^m \sum_{1 \leq i_1, \dots, i_m \leq d}
    \int_{(\R^d)^{m+1}} h(x^{(0)})  \left(
    \prod_{k=1}^m f_{k, i_k}(x^{(k)}) \right)\omega_{i_1, \dots, i_m}(\boldx)\; d\boldx
    \\[4pt]
    & + (-1)^{m+1} \sum_{1 \leq i_0, \dots, i_m \leq d}
    \int_{(\R^d)^{m+1}} \left( \prod_{k=0}^m f_{k,
    i_k}(x^{(k)}) \right) \frac{\partial \omega_{i_1, \dots,
    i_m}}{\partial x^{(0)}_{i_0}}(\boldx) \; d\boldx.
  \end{aligned}
\end{multline*}
Moreover, the weak* topology on $\bH^{m, d}$ for the duality with $\calFb(\R^d) \hat\otimes_\pi \calF(\R^d)^{\hat\otimes_\pi m}$ is the trace of the weak* topology on $\bF^m((\R^d)^{m+1})$.
\end{Theorem}

\begin{proof}
When $m=0$, the assertion reduces to the identification of $\calFb(\R^d)^*$ with $\rmLipb(\R^d)=\bF^0(\R^d)$, including the weak* topology by the isometric identification of $\calFb(\R^d)$ with $\bF_0(\R^d)$ in~\S\ref{subsec:Lipb}.
To lighten notation, we give the proof in the case $m = 1$; the easy modifications needed for arbitrary $m\geq1$ are explained right after the proof.
A typical point of $\R^d \times \R^d$ will be denoted $(x, y)$ rather than $\boldx = (x^{(0)}, x^{(1)})$.
Recall that, by the definition of $\bH^{1,d}$, we have
\[
\omega(x,y)=\sum_{j=1}^d\omega_j(x,y)\,dy_j.
\]
Since $d\omega$ is of type $(1,1)$, the component of type $(0,2)$ in its distributional exterior derivative vanishes, and hence
\[
d\omega=\sum_{i,j=1}^d\frac{\partial\omega_j}{\partial x_i}\,dx_i\wedge dy_j.
\]
In particular, both $\omega_j$ and its distributional partial derivatives with respect to the $x$ variables belong to $L^\infty(\R^d\times\R^d)$.

    We define, as required, the action of $\omega \in \bH^{1, d}$ on an elementary tensor $(T_h + \rmdiv f) \otimes \rmdiv g$ by
    \begin{multline}
    \label{eq:defbracket}
    \langle (T_h + \rmdiv f) \otimes \rmdiv g, \omega \rangle = \\ -\sum_{j=1}^d \int_{(\R^d)^2} h(x) g_j(y) \omega_{j}(x, y) \,dx \,dy  + \sum_{i,j=1}^d \int_{(\R^d)^2} f_i(x) g_j(y) \frac{\partial \omega_j}{\partial x_i}
(x, y) \, dx\,dy.
\end{multline}
    Both integrals are absolutely convergent since their integrands are products of summable functions, by Fubini's theorem, and essentially bounded functions, by the preceding observation.

    We must also check that the right-hand side depends only on the tensor and not on the representatives $h, f, g$; this is the purpose of the first two claims.

\medskip
    \emph{Claim: the right-hand side in~\eqref{eq:defbracket} vanishes if $T_h + \rmdiv f = 0$.}
    Recall that $T_h  + \rmdiv f = 0$ means that
    \begin{equation}
        \label{eq:h+div_f=0}
    \int_{\R^d} h(x) \varphi(x) dx - \int_{\R^d} f(x) \cdot \nabla \varphi(x) dx = 0
    \end{equation}
    for all $\varphi \in \rmLipb(\R^d)$.
    The right-hand side in~\eqref{eq:defbracket} can be rewritten
    \[
    - \sum_{j=1}^d \int_{\R^d} g_j(y) \left( \int_{\R^d} h(x) 
    \omega_j(x, y) dx - \int_{\R^d} f(x) \cdot \nabla_x \omega_j(x, y) dx\right) dy.
    \]
    It is worth emphasizing here the role of the type of $\omega$.
    In general, the flat norm of a differential form does not control the full gradient of its coefficients.
    However, since $\omega$ is of type $(0,1)$, differentiation with respect to the $x$ variables does not involve any cancellation among the coefficients of $\omega$.
    Consequently, the essential supremum of the comass of $d\omega$ controls the full gradient of each $\omega_j$ with respect to the $x$ variables:
    \[
    \|\nabla_x\omega_j\|_\infty\leq\|d\omega\|_\infty.
    \]
    Indeed, let $(\rho_\varepsilon)_{\varepsilon > 0}$ be the mollifier of~\S\ref{subsec:notation} on $\R^d \times \R^d = \R^{2d}$ (recall that $\rho$ is fixed in every dimension), so that $\rho_\varepsilon(z) = \varepsilon^{-2d} \rho(z/\varepsilon)$.
    We abbreviate $\omega_j^\varepsilon := \omega_j * \rho_\varepsilon$.
    Then $\omega_j^\varepsilon \in C^\infty(\R^d \times \R^d)$ and, since convolution commutes with distributional differentiation, $\nabla_x \omega_j^\varepsilon = (\nabla_x \omega_j) * \rho_\varepsilon$, so that by Young's inequality
\[
\|\omega_j^\varepsilon\|_{\infty} \le \|\omega_j\|_{\infty},
\qquad
\|\nabla_x \omega_j^\varepsilon\|_{\infty} \le \|\nabla_x \omega_j\|_{\infty}
\]
uniformly in $\varepsilon$.
In particular, for every $y \in \R^d$ the map $x \mapsto \omega_j^\varepsilon(x,y)$ belongs to $\rmLipb(\R^d)$, hence it is an admissible test function in~\eqref{eq:h+div_f=0}:
\[
\int_{\R^d} h(x) \omega_j^\varepsilon(x,y) dx
- \int_{\R^d} f(x) \cdot \nabla_x \omega_j^\varepsilon(x,y) dx = 0
\qquad \text{for every } y \in \R^d, \ \varepsilon > 0 .
\]
Multiplying by $g_j(y)$, summing over $j$ and integrating in $y$, which is justified by Fubini's theorem, since $f, g_j, h \in L^1(\R^d)$ and $\omega_j^\varepsilon, \nabla_x \omega_j^\varepsilon$ are bounded, we obtain
\begin{equation}
    \label{eq:regularized_vanishes}
\sum_{j=1}^d \int_{\R^d} \int_{\R^d} g_j(y)
\Big( h(x) \omega_j^\varepsilon(x,y) - f(x) \cdot \nabla_x \omega_j^\varepsilon(x,y) \Big)
\, dx \, dy = 0 .
\end{equation}
Finally, $\omega_j^\varepsilon \to \omega_j$ and $\nabla_x \omega_j^\varepsilon \to \nabla_x \omega_j$ almost everywhere on $\R^d \times \R^d$ as $\varepsilon \to 0$ (at every Lebesgue point), while
\[
\Big| g_j(y) \big( h(x) \omega_j^\varepsilon(x,y)
- f(x) \cdot \nabla_x \omega_j^\varepsilon(x,y) \big) \Big|
\leq |g_j(y)| \Big( \|\omega_j\|_{\infty} |h(x)|
+ \|\nabla_x \omega_j\|_{\infty} |f(x)| \Big)
\]
belongs to $L^1(\R^d \times \R^d)$.
Dominated convergence then allows us to pass to the limit in~\eqref{eq:regularized_vanishes}, which gives the claim.

\medskip
    \emph{Claim: the right-hand side in~\eqref{eq:defbracket} vanishes if $\rmdiv g = 0$. }
    Since convolution commutes with distributional differentiation,~\eqref{eq:closed_in_y} implies that
    \[
    \partial_{y_i}\omega_j^\varepsilon=\partial_{y_j}\omega_i^\varepsilon
    \qquad\text{for }1\leq i,j\leq d
    \]
    everywhere on $\R^d\times\R^d$.
    It follows that, for every $x\in\R^d$, the differential form $\omega^\varepsilon(x,\cdot)$ is closed in the $y$ variables.
    By the Poincar\'e lemma, the function
    \[
    \Phi^\varepsilon(x,y):=\int_0^1\langle y,\omega^\varepsilon(x,ty)\rangle\,dt
    \]
    satisfies $d_y\Phi^\varepsilon(x,\cdot)=\omega^\varepsilon(x,\cdot)$.
    In particular, $\Phi^\varepsilon(x,\cdot)$ is Lipschitz, with Lipschitz constant at most $\|\omega\|_\infty$, and vanishes at the origin.
    It therefore belongs to $\rmLip_0(\R^d)$, and the assumption that $\rmdiv g=0$ yields
    \[
    0=\int_{\R^d}\langle g(y),d_y\Phi^\varepsilon(x,y)\rangle\,dy
    =\int_{\R^d}\langle g(y),\omega^\varepsilon(x,y)\rangle\,dy.
    \]
    Differentiating this identity with respect to $x_i$ under the integral sign, which is justified by the boundedness of $\partial_{x_i}\omega^\varepsilon$ and the summability of $g$, we also obtain
    \[
    \int_{\R^d}\left\langle g(y),\frac{\partial\omega^\varepsilon}{\partial x_i}(x,y)\right\rangle\,dy=0.
    \]
    Multiplying these two identities by $h(x)$ and $f_i(x)$, respectively, integrating with respect to $x$, and letting $\varepsilon\to0$, we infer from the dominated convergence theorem, as in the proof of the previous claim, that
    \[
    \sum_{j=1}^d\int_{(\R^d)^2}h(x)g_j(y)\omega_j(x,y)\,dx\,dy=0
    \]
    and
    \[
    \sum_{j=1}^d\int_{(\R^d)^2}f_i(x)g_j(y)\frac{\partial\omega_j}{\partial x_i}(x,y)\,dx\,dy=0
    \]
    for every $i\in\{1,\dots,d\}$.
    This completes the proof of the claim.

\medskip
\emph{Claim: the duality bracket $\langle \cdot, \cdot \rangle$ extends to a continuous bilinear form on $(\calFb(\R^d) \hat\otimes_\pi \calF(\R^d)) \times \bH^{1, d}$.}
It follows from the previous claims that the action of $\omega$ on an elementary tensor $\alpha \otimes \beta$ is well-defined and
    \[
    \left|
    \langle \alpha \otimes \beta, \omega \rangle \right| \leq C \left( \|h\|_{L^1} + \|f\|_{L^1} \right) \|g\|_{L^1} \| \omega\|_{\mathrm{flat}},
    \]
    where $\alpha$ and $\beta$ are represented by $\alpha = T_h + \rmdiv f$ and $\beta = \rmdiv g$.
    Passing to the infimum over all possible $f, g, h$ yields
    \[
    \left|
    \langle \alpha \otimes \beta, \omega \rangle \right| \leq C \|\alpha \|_{\calFb(\R^d)} \|\beta\|_{\calF(\R^d)} \| \omega\|_{\mathrm{flat}}.
    \]
    Consequently, one can extend the action of $\omega$ against any element of the algebraic tensor product $\calFb(\R^d) \otimes \calF(\R^d)$.
    By definition of the projective norm, one infers
    \[
    \left|
    \langle u, \omega \rangle \right| \leq C \|u\|_{\pi} \| \omega\|_{\mathrm{flat}}, \qquad \text{for all } u \in \calFb(\R^d) \otimes \calF(\R^d).
    \]
    By density, we extend this bracket for all $u$ that belong to the (completed) projective tensor product $\calFb(\R^d) \hat\otimes_\pi \calF(\R^d)$ and $\omega \in \bH^{1, d}$.

\medskip
    \emph{Claim: if $\omega\in\bH^{1,d}$ satisfies $\langle u,\omega\rangle = 0$ for all $u$, then $\omega=0$.}
    Let $B, B' \subset \R^d$ be two Borel sets of finite Lebesgue measure and $i \in \{1, \dots, d\}$.
    By the formula~\eqref{eq:defbracket}, one has
    \[
    \langle T_{\ind_B} \otimes \rmdiv (\ind_{B'} e_i), \omega\rangle = - \int_{B \times B'} \omega_i(x, y) \, dx dy = 0.
    \]
    Since $B, B'$ are arbitrary, one concludes that $\omega_i = 0$ almost everywhere.
    Thus $\omega = 0$.

\medskip
    \emph{Claim: for all $\eta \in (\calFb(\R^d) \hat\otimes_\pi \calF(\R^d))^*$, there is $\omega \in \bH^{1, d}$ such that $\eta = \langle \cdot, \omega \rangle$.}
    The argument is reminiscent of the proof of Theorem~\ref{thm:flat-cochains-representation}: we construct separately an essentially bounded $1$-form $\omega$ and an essentially bounded $2$-form $\theta$, by composing $\eta$ with suitable maps between projective tensor products.
    The algebraic relations among the representatives of elements of the Lipschitz-free spaces then translate, by distributional duality, into the identity $d\omega=\theta$.
    Let us define the map $\eta' := \eta \circ (T_{\bullet} \otimes_\pi \rmdiv)$, which belongs to $(L^1(\R^d) \hat\otimes_\pi L^1(\R^d; \R^d))^*$ and satisfies
    \[
    \eta'( h \otimes g) = \eta(T_h \otimes \rmdiv g)
    \]
    for every $h \in L^1(\R^d)$ and $g \in L^1(\R^d; \R^d)$.
    Because of the isomorphism
    \[
    L^1(\R^d) \hat\otimes_\pi L^1(\R^d; \R^d) \equiv L^1(\R^d \times \R^d; \R^d)
    \]
    the linear form $\eta'$ corresponds to an element $\omega' \in L^\infty(\R^d \times \R^d; \R^d)$.
    We then define
    \[
    \omega = - \sum_{j=1}^d \omega_j' dy_j
    \]
    which is, by definition, an $L^\infty$ differential form on $\R^d \times \R^d$ of type $(0, 1)$ with components $\omega_j = - \omega_j'$.

    We have
    \[
    \eta'(h \otimes g) = \int_{\R^d \times \R^d} h(x) g(y) \cdot \omega'(x, y) \, dx\, dy.
    \]

    Similarly, we define the map $\zeta = \eta \circ (\rmdiv \otimes_\pi \rmdiv)$, which is an element of the dual space of $L^1(\R^d; \R^d) \hat\otimes_\pi L^1(\R^d; \R^d)$.
    Because of the isomorphism
    \[
    L^1(\R^d; \R^d) \hat\otimes_\pi L^1(\R^d; \R^d) \equiv
    L^1(\R^d \times \R^d; \R^d \otimes \R^d)
    \]
    the linear form $\zeta$ corresponds to an element
    \[
    \theta' = \sum_{1 \leq i,j\leq d} \theta'_{i, j} e_i \otimes e_j \in L^\infty(\R^d \times \R^d; \R^d \otimes \R^d).
    \]
    We then define
    \[
    \theta = \sum_{1 \leq i, j \leq d} \theta'_{i,j} dx_i \wedge dy_j,
    \]
   which is an $L^\infty$ differential form of type $(1, 1)$.
   We claim that $d\omega = \theta$ in the sense of distributions.
   This will establish $\omega \in \bH^{1, d}$.

    The point is that the two representations of the same element of $\calFb(\R^d)$, one as a summable function and the other as a divergence, must give the same value when tensored with $\rmdiv g$ and evaluated by $\eta$.
    For any $f, g \in C^\infty_c(\R^d; \R^d)$, one has $(T_{-\rmdiv f} + \rmdiv f) \otimes \rmdiv g = 0$.
    By applying $\eta$, one obtains
    \begin{align*} 
    0 & = \eta\left( (T_{-\rmdiv f} + \rmdiv f) \otimes \rmdiv g\right)  \\
    & = \eta(T_{-\rmdiv f} \otimes \rmdiv g) + \eta(\rmdiv f \otimes \rmdiv g) \\
    & = \sum_{j=1}^d \int_{\R^d \times \R^d} \left( \rmdiv f (x) g_j(y)  \omega_j(x, y) + \sum_{i=1}^d f_i(x) g_j(y) \theta_{i,j}(x, y) \right) \,dx dy \\
    & =\sum_{i, j=1}^d \int_{\R^d \times \R^d} \left(  \frac{\partial f_i}{\partial x_i}(x) g_j(y) \omega_j(x, y) + f_i(x) g_j(y) \theta_{i, j} (x, y)\right) \, dx dy
    \end{align*}
    Since $f$ and $g$ are arbitrary, each term of the previous sum vanishes.
    This means that, for all $i, j$, one has
    \[
    \left\langle -\frac{\partial \omega_j}{\partial x_i} + \theta_{i, j}, f_i(x) g_j(y) \right\rangle = 0,
    \]
    where $\langle \cdot, \cdot \rangle$ denotes here the duality bracket between distributions on $\R^d \times \R^d$ and $C^\infty_c(\R^d \times \R^d)$.
    It is a standard result in the theory of distributions (see~\cite[Theorem~39.2]{Treves1967}) that test functions of the form $(x, y) \mapsto f_i(x) g_j(y)$ span a dense subspace $C^\infty_c(\R^d) \otimes C^\infty_c(\R^d)$ of $C^\infty_c(\R^d \times \R^d)$.
    Thus we conclude that $\theta_{i, j} = \partial_{x_i} \omega_j$ for all $i, j \in \{1, \dots, d\}$.

    Next we prove that $\omega$ is ``closed in $y$'', \ie $\partial_{y_i} \omega_j = \partial_{y_j} \omega_i$ for all $i, j$.
    Let $h, \varphi \in C^\infty_c(\R^d)$ be arbitrary, and define $g = (\partial_j \varphi)e_i - (\partial_i \varphi)e_j$.
    Note that $\rmdiv g = 0$.
    Consequently, from $\eta(T_h \otimes \rmdiv g) = 0$, one infers
    \[
    \int_{\R^d \times \R^d} \left( h(x) \partial_{i} \varphi(y) \omega_j(x, y) - h(x) \partial_j \varphi(y) \omega_i(x, y) \right) \, dx dy = 0.
    \]
    Equivalently,
    \[
    \left\langle \frac{\partial \omega_i}{\partial y_j} - \frac{\partial \omega_j}{\partial y_i} , h(x) \varphi(y)\right\rangle = 0.
    \]
    Reasoning as before, this guarantees that $\partial_{y_i} \omega_j = \partial_{y_j}\omega_i$.
    At this point, we have proven that $d \omega = \theta$ and therefore that $\omega \in \bH^{1, d}$.

    By definition of $\omega$ and $\omega'$, one has, for every $h \in L^1(\R^d)$ and $g \in L^1(\R^d; \R^d)$:
    \begin{align*}
    \eta(T_h \otimes \rmdiv g) & = \eta'(h \otimes g) \\
    & = \int_{\R^d \times \R^d} h(x) g(y) \cdot \omega'(x, y) \, dx dy \\
    & = - \sum_{j=1}^d \int_{\R^d \times \R^d} h(x) g_j(y)\omega_j(x, y)  dx dy\\
    & = \langle T_h \otimes \rmdiv g, \omega \rangle.
    \end{align*}
    Besides, $T_\bullet$ has dense image in $\calFb(\R^d)$.
    This is because its adjoint map $\varphi \in \rmLipb(\R^d) \mapsto \varphi \in L^\infty(\R^d)$ is injective.
    For this reason, the linear forms $\eta$ and $\langle \cdot, \omega \rangle$ coincide on elementary tensors, and therefore everywhere on $\calFb(\R^d) \hat\otimes_\pi \calF(\R^d)$.

\medskip
\emph{Claim: the weak* topologies on $\bH^{1, d}$ and $\bF^1(\R^d \times \R^d)$ are compatible.}
By Theorems~\ref{thm:flat-cochains-representation} and~\ref{thm:flat-chains-representation}, the weak* topology of $\bF^1(\R^d\times\R^d)$ is induced by the linear forms
\[
\omega\mapsto\int_{(\R^d)^2}\langle\zeta_1,\omega\rangle
+\int_{(\R^d)^2}\langle\zeta_2,d\omega\rangle,
\]
where $\zeta_1\in L^1((\R^d)^2;\bigwedge_1(\R^d)^2)$ and $\zeta_2\in L^1((\R^d)^2;\bigwedge_2(\R^d)^2)$ are arbitrary.
It therefore suffices to show that the restrictions of these linear forms to $\bH^{1,d}$ are exactly the linear forms $\omega\mapsto\langle u,\omega\rangle$, for $u\in\calFb(\R^d)\hat\otimes_\pi\calF(\R^d)$.
Since $\omega$ is of type $(0,1)$ and $d\omega$ is of type $(1,1)$, only the corresponding components of $\zeta_1$ and $\zeta_2$ contribute to the integrals.
Recall that the linear map induced by
\[
(v,w)\longmapsto(v,0)\wedge(0,w)
\]
identifies $\R^d\otimes\R^d$ with the subspace of $2$-vectors of type $(1,1)$ in $\bigwedge_2(\R^d)^2$.
Writing $e_i^{(0)}=(e_i,0)$ and $e_i^{(1)}=(0,e_i)$, we express the relevant components of $\zeta_1$ and $\zeta_2$, respectively, as
\[
\sum_{j=1}^d\xi_{1,j}e_j^{(1)}
\qquad\text{and}\qquad
\sum_{i,j=1}^d\xi_{2,ij}e_i^{(0)}\wedge e_j^{(1)}.
\]
Conversely, every summable field of ordinary tensors of the indicated kind determines a summable field of multivectors by these linear identifications.
The restrictions to $\bH^{1,d}$ of the above linear forms are therefore precisely the linear forms

\[
\Lambda_{\xi_1, \xi_2} \colon \omega \mapsto \sum_{j=1}^d \int_{(\R^d)^2}
\xi_{1,j} \, \omega_j
+ \sum_{i,j=1}^d \int_{(\R^d)^2} \xi_{2,ij} \, \frac{\partial \omega_j}{\partial x_i},
\]
where $\xi_1 \in L^1((\R^d)^2; \R^d)$ and $\xi_2 \in L^1((\R^d)^2; \R^d \otimes \R^d)$.
To lighten notation, put
\[
A=L^1(\R^d),\qquad B=L^1(\R^d;\R^d).
\]
By Theorem~\ref{thm:L1tensor}, applied componentwise, the maps
\[
\begin{aligned}
h\otimes g&\longmapsto((x,y)\mapsto h(x)g(y)),\\
f\otimes g&\longmapsto((x,y)\mapsto f(x)\otimes g(y))
\end{aligned}
\]
induce Banach space isomorphisms
\[
\begin{aligned}
A\hat\otimes_\pi B&\cong L^1((\R^d)^2;\R^d),\\
B\hat\otimes_\pi B&\cong L^1((\R^d)^2;\R^d\otimes\R^d).
\end{aligned}
\]
Recall also that the projective tensor product commutes isometrically with $\ell^1$-sums (see~\cite[Proposition~1.3]{Ryan2002} for the algebraic counterpart):
\[
\begin{aligned}
(A\oplus_1 B)\hat\otimes_\pi B&\cong (A\hat\otimes_\pi B)\oplus_1(B\hat\otimes_\pi B),\\
(h,f)\otimes g&\longmapsto(h\otimes g,f\otimes g).
\end{aligned}
\]
The isometric assertion follows from the universal property of the projective tensor product: the displayed map is a contraction, since the norm of the image of an elementary tensor is $(\|h\|+\|f\|)\|g\|$; its inverse is the sum of the maps induced by the two canonical inclusions into $A\oplus_1 B$, and is therefore also a contraction.
Combining these identifications, we obtain an isomorphism
\[
\Psi:(A\oplus_1 B)\hat\otimes_\pi B\longrightarrow
L^1((\R^d)^2;\R^d)\oplus_1 L^1((\R^d)^2;\R^d\otimes\R^d),
\]
characterized by
\[
\Psi((h,f)\otimes g)(x,y)=\big(h(x)g(y),f(x)\otimes g(y)\big).
\]
Let $Q_b$ and $Q$ denote the quotient maps
\[
\begin{aligned}
Q_b:A\oplus_1 B&\longrightarrow\calFb(\R^d), &(h,f)&\longmapsto T_{-h}+\rmdiv f,\\
Q:B&\longrightarrow\calF(\R^d), &g&\longmapsto\rmdiv g,
\end{aligned}
\]
provided by Theorems~\ref{thm:repr-Fb(R^d)} and~\ref{thm:repr-F(R^d)}, with the harmless sign change $h\mapsto-h$ in the first map.
According to~\cite[Proposition~2.5]{Ryan2002}, their projective tensor product is a quotient map.
Consequently, the map
\[
\Phi=(Q_b\otimes_\pi Q)\circ\Psi^{-1}
\]
is surjective.
By~\eqref{eq:defbracket}, we have
\[
\langle\Phi(\xi_1,\xi_2),\omega\rangle=\Lambda_{\xi_1,\xi_2}(\omega)
\]
whenever $(\xi_1,\xi_2)=\Psi((h,f)\otimes g)$, and hence everywhere by linearity, density and continuity.
Together with the surjectivity of $\Phi$, this proves the claim.
\end{proof}

Let us emphasize the algebraic nature of the argument establishing surjectivity.
The two relations
\[
T_{-\rmdiv f}+\rmdiv f=0
\qquad\text{and}\qquad
\rmdiv\big((\partial_j\varphi)e_i-(\partial_i\varphi)e_j\big)=0
\]
translate, by distributional duality, into the differential identities
\[
\theta_{ij}=\frac{\partial\omega_j}{\partial x_i}
\qquad\text{and}\qquad
\frac{\partial\omega_j}{\partial y_i}=\frac{\partial\omega_i}{\partial y_j},
\]
respectively.
Thus, the differential constraints defining $\bH^{1,d}$ emerge naturally from the algebraic relations in the quotient representations of the Lipschitz-free spaces; the same phenomenon occurs in arbitrary degree.
As in Theorem~\ref{thm:flat-cochains-representation}, the exterior derivative emerges from the identification of the annihilator of the kernel of a quotient map.

The identification of Theorem~\ref{thm:duality} is an isomorphism of Banach spaces; we have not investigated whether it is isometric for a suitable choice of norms on $\bH^{m,d}$, since only the isomorphism and the weak* topologies play a role in what follows.

The proof of Theorem~\ref{thm:duality} for arbitrary $m$ follows the same lines as for $m = 1$, with heavier notation.
The only point that requires some care is the construction of the form $\omega$ representing a given $\eta \in (\calFb(\R^d) \hat\otimes_\pi \calF(\R^d)^{\hat\otimes_\pi m})^*$, which we now explain.
Let
\[
\eta' := \eta \circ (T_\bullet \otimes_\pi \rmdiv \otimes_\pi \cdots \otimes_\pi \rmdiv) \in \left( L^1(\R^d) \hat\otimes_\pi L^1(\R^d; \R^d)^{\hat\otimes_\pi m} \right)^*.
\]
By Theorem~\ref{thm:L1tensor}, applied $m$ times and componentwise, the projective tensor product $L^1(\R^d) \hat\otimes_\pi L^1(\R^d; \R^d)^{\hat\otimes_\pi m}$ can be identified with $L^1((\R^d)^{m+1}; (\R^d)^{\otimes m})$.
Hence $\eta'$ is represented by an element $\omega' \in L^\infty((\R^d)^{m+1}; (\R^d)^{\otimes m})$, in the sense that
\[
\eta'(h \otimes g_1 \otimes \cdots \otimes g_m) = \int_{(\R^d)^{m+1}}
h(x^{(0)}) \, \left\langle g_1(x^{(1)}) \otimes \cdots \otimes g_m(x^{(m)}),
\omega'(\boldx) \right\rangle \, d\boldx.
\]
To obtain a differential form, we compose with the linear map
\[
A \colon (\R^d)^{\otimes m} \to {\textstyle \bigwedge^m} (\R^d)^{m+1},
\qquad e_{i_1} \otimes \cdots \otimes e_{i_m} \mapsto
dx^{(1)}_{i_1} \wedge \cdots \wedge dx^{(m)}_{i_m},
\]
which is injective, with range the space of $m$-covectors of type $(0, 1, \dots, 1)$, and we set $\omega := (-1)^m A \circ \omega'$, that is, $\omega_{i_1, \dots, i_m} = (-1)^m \omega'_{i_1, \dots, i_m}$; for $m = 1$, this is the form $\omega = -\sum_j \omega'_j \, dy_j$ of the proof.
In the same way, $\eta \circ (\rmdiv \otimes_\pi \cdots \otimes_\pi \rmdiv)$, with $m+1$ factors, is represented by a tensor field $\theta'\in L^\infty((\R^d)^{m+1};(\R^d)^{\otimes(m+1)})$.
Using the corresponding identification $e_{i_0}\otimes\cdots\otimes e_{i_m}\mapsto dx^{(0)}_{i_0}\wedge\cdots\wedge dx^{(m)}_{i_m}$ and multiplying by $(-1)^{m+1}$, we obtain a form $\theta$ of type $(1,\dots,1)$, with coefficients $\theta_{i_0,\dots,i_m}=(-1)^{m+1}\theta'_{i_0,\dots,i_m}$.
The relation $T_{-\rmdiv f_0}+\rmdiv f_0=0$ in the first factor gives $\theta_{i_0,\dots,i_m}=\partial_{x^{(0)}_{i_0}}\omega_{i_1,\dots,i_m}$, while the divergence-free relations in each of the remaining factors give precisely~\eqref{eq:closed_in_y}.
These identities are obtained as for $m=1$, by testing with products of scalar smooth compactly supported functions and choosing single coordinate components in the vector fields in the other factors; such products determine distributions on the product space.
Consequently $d\omega=\theta$ and $\omega\in\bH^{m,d}$.

\subsection{Another description of the dual}
\label{rem:dual-functions}
This subsection is not needed in the rest of the paper.
Its purpose is to shed some light on the proof of the surjectivity of $\Delta_m^\#$ in Section~\ref{sec:proofDelta}, which relies on the construction of potentials, that is, of functions of the kind described below.

In Theorem~\ref{thm:duality}, we have described the dual of the projective tensor product as a subspace of $\bF^m((\R^d)^{m+1})$ in order to take advantage of the operations available on flat forms, most importantly the pullback by Lipschitz maps: in \S\ref{subsec:Upsilon}, we shall pull back elements of $\bH^{m,d}$ by the diagonal map $\Delta_m \colon x \mapsto (x, \dots, x)$.
That such a pullback makes sense, although the diagonal $\Delta_m(\R^d)$ is negligible in $(\R^d)^{m+1}$, is a genuinely fine property of flat forms.

There is, however, another description of this dual, which is valid for an arbitrary pointed complete separable metric space $X$.
For simplicity, we only discuss the case $m = 1$.
Recall that the dual of $\calFb(X) \hat\otimes_\pi \calF(X)$ is the space of bounded bilinear forms on $\calFb(X) \times \calF(X)$ (\S\ref{subsec:tensor}).
Such a form $B$ is determined by the function $X \times X \to \R$
\[
\Psi_B \colon (x, y) \mapsto B(\delta_x, \delta_y), 
\]
since the evaluation functionals span dense subspaces of $\calFb(X)$ and $\calF(X)$.
Note that $\Psi_B(x, 0_X) = 0$, since $\delta_{0_X} = 0$ in $\calF(X)$.
Every such bilinear form determines a bounded Lipschitz map
\[
\Phi_B:X\longrightarrow\rmLip_0(X),\qquad x\longmapsto B(\delta_x,\cdot)=\Psi_B(x,\cdot),
\]
where we identify the dual of $\calF(X)$ with $\rmLip_0(X)$.
Indeed, the evaluation functionals in $\calFb(X)$ have norm $1$ and satisfy $\|\delta_x-\delta_{x'}\|_{\calFb(X)}\leq d(x,x')$, so that $\max\{\|\Phi_B\|_\infty,\rmLip\Phi_B\}\leq\|B\|$.
Conversely, given a bounded Lipschitz map $\Phi:X\to\rmLip_0(X)$, for each $\beta\in\calF(X)$ the scalar function $f_\beta:x\mapsto\langle\beta,\Phi(x)\rangle$ belongs to $\rmLipb(X)$, and
\[
\|f_\beta\|_{\rmLipb(X)}\leq\max\{\|\Phi\|_\infty,\rmLip\Phi\}\,\|\beta\|_{\calF(X)}.
\]
Consequently, $B(\alpha,\beta):=\langle\alpha,f_\beta\rangle$ defines a bounded bilinear form satisfying $\Phi_B=\Phi$.
These constructions are mutually inverse, by density of the linear span of the evaluation functionals, and $\|B\|=\max\{\|\Phi_B\|_\infty,\rmLip\Phi_B\}$.
Hence the functions $\Psi_B$ are exactly the functions $\Psi$ on $X \times X$, vanishing on $X \times \{0_X\}$, such that
\[
\sup_{x \in X} \rmLip \Psi(x, \cdot) < \infty
\quad \text{and} \quad
|\Psi(x, y) - \Psi(x', y) - \Psi(x, y') + \Psi(x', y')| \leq L  d(x, x') d(y, y')
\]
for some $L \geq 0$, and
\[
\|B\| = \max \left\{ \sup_{x \in X} \rmLip \Psi(x, \cdot), \sup_{\substack{x \neq x' \\ y \neq y'}} \frac{|\Psi(x, y) - \Psi(x', y) - \Psi(x, y') + \Psi(x', y')|}{d(x, x') d(y, y')} \right\}.
\]

When $X = \R^d$, the form $\omega \in \bH^{1,d}$ corresponding to $B$ is recovered from $\Psi := \Psi_B$, which is locally Lipschitz on $\R^d \times \R^d$, as
\[
\omega = \sum_{j=1}^d \frac{\partial \Psi}{\partial y_j}  dy_j,
\qquad
d\omega = \sum_{i,j=1}^d \frac{\partial^2 \Psi}{\partial x_i  \partial y_j}
 dx_i \wedge dy_j,
\]
where the derivatives are taken in the sense of distributions; the coefficients of $\omega$ and $d\omega$ belong to $L^\infty(\R^d \times \R^d)$.

\subsection{\texorpdfstring{Construction of $\Upsilon_m$}{Construction of Upsilon\_m}}
\label{subsec:Upsilon}

Let $\Delta_m \colon \R^d \to (\R^d)^{m+1}$ be the \emph{diagonal} map, defined by
\[
\Delta_m(x) = (x, x, \dots, x), \qquad \text{for all } x \in \R^d.
\]
It is Lipschitz continuous, with $\rmLip \Delta_m = \sqrt{m+1}$, and, from the theory of flat forms sketched in \S\ref{subsec:flatforms}, we infer the existence of a pullback operator
\[
\Delta_m^\# \colon \bF^m ( (\R^d)^{m+1} ) \to \bF^m(\R^d).
\]
It is adjoint to the pushforward operator $\Delta_{m\#} \colon \bF_m(\R^d) \to \bF_m((\R^d)^{m+1})$, and thus it is weak* continuous.
One then restricts $\Delta^\#_m$ to $\bH^{m, d}$.
The restricted operator, still denoted
\begin{equation}
\label{eq:Deltasharp}
\Delta^\#_m \colon \bH^{m, d} \to \bF^{m}(\R^d),
\end{equation}
remains weak* continuous, because the weak* topologies on $\bH^{m, d}$ and $\bF^m((\R^d)^{m+1})$ are compatible, by Theorem~\ref{thm:duality}.
Consequently, it is an adjoint operator, see~\cite[Theorem~3.1.11]{megginson1998introduction}.

We denote by
\[
\Upsilon_m \colon \bF_m(\R^d) \to \calFb(\R^d) \hat\otimes_\pi \calF(\R^d)^{\hat\otimes_\pi m}
\]
the preadjoint operator of $\Delta^\#_m$ in~\eqref{eq:Deltasharp}.
We claim that $\Upsilon_m$ maps each flat chain $\boldsymbol{T}$ to a nuclear metric current which, viewed as a de Rham current, is $\boldsymbol{T}$ itself: $C_m(\Upsilon_m(\boldsymbol{T})) = \boldsymbol{T}$, where $C_m$ is the comparison map of~\S\ref{subsec:metric2FF}.
In particular, flat chains induce nuclear metric currents.
This is proved in Theorem~\ref{thm:flat-nuclear}.

Each $u \in \calFb(\R^d) \hat\otimes_\pi \calF(\R^d)^{\hat\otimes_\pi m}$ is an $(m+1)$-linear form.
For fixed $f, \pi_1, \dots, \pi_m$, the evaluation map $u \mapsto u(f, \pi_1, \dots, \pi_m)$ defines an element of $(\calFb(\R^d) \hat\otimes_\pi \calF(\R^d)^{\hat\otimes_\pi m})^*$.
It must be represented by some element of $\bH^{m, d}$, which we identify in the following lemma.

\begin{Lemma}
    \label{lem:44}
    For all $u \in \calFb(\R^d) \hat\otimes_\pi \calF(\R^d)^{\hat\otimes_\pi m}$ and $f \in \rmLipb(\R^d)$, $\pi_1, \dots, \pi_m \in \rmLip_0(\R^d)$, one has
    \begin{equation}
      \label{eq:repr_fpi1...pim}
    u(f, \pi_1, \dots, \pi_m) = \langle u, \operatorname{pr}_0^\# f \wedge \operatorname{pr}_1^\# d\pi_1 \wedge \cdots \wedge \operatorname{pr}_m^\# d\pi_m \rangle.
    \end{equation}
\end{Lemma}

\begin{proof}
    First one notices that the flat form
    \begin{align*}
        \omega& := \operatorname{pr}_0^\# f \wedge \operatorname{pr}_1^\# d\pi_1 \wedge \cdots \wedge \operatorname{pr}_m^\# d\pi_m\\
        & = \sum_{1 \leq i_1, \dots, i_m \leq d} f(x^{(0)}) \partial_{i_1}\pi_1(x^{(1)}) \cdots \partial_{i_m} \pi_m(x^{(m)}) dx_{i_1}^{(1)} \wedge \cdots \wedge dx_{i_m}^{(m)}
    \end{align*}    
    is of type $(0, 1, \dots, 1)$ and that its exterior derivative
    \begin{align*}
    d \omega & = \operatorname{pr}_0^\# df \wedge \operatorname{pr}_1^\# d\pi_1 \wedge \cdots \wedge \operatorname{pr}_m^\# d\pi_m \\
    & = \sum_{1 \leq i_0, \dots, i_m \leq d}  \partial_{i_0}f(x^{(0)}) \partial_{i_1}\pi_1(x^{(1)}) \cdots \partial_{i_m} \pi_m(x^{(m)}) dx_{i_0}^{(0)} \wedge \cdots \wedge dx_{i_m}^{(m)}
    \end{align*}
    is of type $(1, 1, \dots, 1)$.
    Consequently, $\omega \in \bH^{m, d}$, so that the right-hand side in~\eqref{eq:repr_fpi1...pim} makes sense.

    Let $u$ be an elementary tensor of the form $T_h \otimes \rmdiv f_1 \otimes \cdots \otimes \rmdiv f_m$.
    By Theorem~\ref{thm:duality}, one has
    \begin{align*}
        \langle u, \omega \rangle & = (-1)^m \sum_{1 \leq i_1, \dots ,i_m \leq d} \int_{(\R^d)^{m+1}} h(x^{(0)}) f(x^{(0)}) \left(\prod_{k=1}^m f_{k,i_k}(x^{(k)}) \partial_{i_k} \pi_k(x^{(k)}) \right)  d\boldx \\
        & =(-1)^m \sum_{1 \leq i_1, \dots, i_m \leq d} \left(\int_{\R^d} hf \right)\left(\prod_{k=1}^m \int_{\R^d} f_{k, i_k} \partial_{i_k} \pi_k \right) \\
        & = (-1)^m \langle T_h , f \rangle \prod_{k=1}^m \sum_{i=1}^d \int_{\R^d} f_{k,i} \partial_i \pi_k \\
        & = \langle T_h, f \rangle \prod_{k=1}^m \langle \rmdiv f_k, \pi_k \rangle \\
        & = (T_h \otimes \rmdiv f_1 \otimes \cdots \otimes \rmdiv f_m)(f, \pi_1, \dots, \pi_m) \\
        & = u(f, \pi_1, \dots, \pi_m).
    \end{align*}
    Next we suppose that $u$ has the form $u = \rmdiv f_0 \otimes \rmdiv f_1 \otimes \cdots \otimes \rmdiv f_m$ and run a similar computation.
    We set $\pi_0 := f$ to abbreviate notation.
    \begin{align*}
        \langle u, \omega \rangle & = (-1)^{m+1} \sum_{1 \leq i_0, \dots ,i_m \leq d} \int_{(\R^d)^{m+1}}  \left(\prod_{k=0}^m f_{k,i_k}(x^{(k)}) \partial_{i_k} \pi_k(x^{(k)}) \right)  d\boldx \\
        & = (-1)^{m+1} \prod_{k=0}^m \sum_{i=1}^d \int_{\R^d} f_{k,i} \partial_i \pi_k \\
        & =\prod_{k=0}^m \langle \rmdiv f_k, \pi_k \rangle \\
        & = (\rmdiv f_0 \otimes \rmdiv f_1 \otimes \cdots \otimes \rmdiv f_m)(f, \pi_1, \dots, \pi_m) \\
        & = u(f, \pi_1, \dots, \pi_m).
    \end{align*}
    Consequently, formula~\eqref{eq:repr_fpi1...pim} holds for any elementary tensor $u$.
    By linearity and continuity, it extends to all $u \in \calFb(\R^d) \hat\otimes_\pi \calF(\R^d)^{\hat\otimes_\pi m}$.
\end{proof}

\begin{Theorem}
    \label{thm:flat-nuclear}
    $\Upsilon_m$ maps $\bF_m(\R^d)$ into $\calDnucl_{m}(\R^d)$, and for any flat chain $\boldsymbol{T}$, we have $C_m(\Upsilon_m(\boldsymbol{T})) = \boldsymbol{T}$.
\end{Theorem}

\begin{proof}
    Let $f \in \rmLipb(\R^d)$ and $\pi_1, \dots, \pi_m \in \rmLip_0(\R^d)$.
    By Lemma~\ref{lem:44}, one has
    \begin{align*}
        \Upsilon_m(\boldsymbol{T})(f, \pi_1, \dots, \pi_m) & =
        \langle \Upsilon_m(\boldsymbol{T}),  \operatorname{pr}_0^\# f \wedge \operatorname{pr}_1^\# d\pi_1 \wedge \cdots \wedge \operatorname{pr}_m^\# d\pi_m \rangle \\
        & = \left\langle \boldsymbol{T}, \Delta_m^\# \left(  \operatorname{pr}_0^\# f \wedge \operatorname{pr}_1^\# d\pi_1 \wedge \cdots \wedge \operatorname{pr}_m^\# d\pi_m \right) \right\rangle \\
        & = \left\langle \boldsymbol{T}, \Delta_m^\#   \operatorname{pr}_0^\# f \wedge \Delta_m^\# \operatorname{pr}_1^\# d\pi_1 \wedge \cdots \wedge \Delta_m^\# \operatorname{pr}_m^\# d\pi_m \right\rangle \\
        & = \left\langle \boldsymbol{T},  f \wedge  d\pi_1 \wedge \cdots \wedge d\pi_m\right\rangle.
    \end{align*}
    The last equality follows from the fact that $\operatorname{pr}_k \circ \Delta_m = \operatorname{id}$ for all indices $k$.
    If one of the $\pi_i$ is constant on $\rmspt f$, then $d\pi_i=0$ almost everywhere on the open set $\{f\neq0\}$.
    Consequently, the flat form $f\,d\pi_1\wedge\cdots\wedge d\pi_m$ vanishes almost everywhere, and hence $\Upsilon_m(\boldsymbol{T})$ satisfies the locality axiom.
    Proposition~\ref{prop:nuclear-implies-continuous} yields the continuity axiom, since the codomain of $\Upsilon_m$ is the projective tensor product.
    Thus $\Upsilon_m(\boldsymbol{T})$ is a nuclear metric current.
    The equality $C_m(\Upsilon_m(\boldsymbol{T}))=\boldsymbol{T}$ follows directly from the definition of the comparison map.
\end{proof}

From the nuclearity of flat chains, we can derive the following characterization of metric currents.
\begin{Theorem}
\label{thm:caracDm}
    Let $T \in L(\rmLipb(\R^d), \rmLip_0(\R^d), \dots, \rmLip_0(\R^d); \R)$ be an $(m+1)$-linear form.
    Then $T \in \calD_m(\R^d)$ if and only if the following conditions are met:
    \begin{itemize}
        \item[\upshape{(A)}] $T$ satisfies the locality axiom.
        \item[\upshape{(B)}] $T \in \calFb(\R^d) \hat\otimes_{\varepsilon} \calF(\R^d)^{\hat\otimes_\varepsilon m}$.
    \end{itemize}
\end{Theorem}
\begin{proof}
     Suppose that $T$ is a multilinear form that satisfies (A) and~(B).
     Then $T$ satisfies the continuity axiom of metric currents by Proposition~\ref{prop:nuclear-implies-continuous}.

    Conversely, let $T \in \calD_m(\R^d)$.
    By definition, $T$ is local.
    Moreover, we know that $T * \rho_\varepsilon \rightharpoonup T$ in $\calD_m(\R^d)$ from Lemma~\ref{lem:34}(A).
    By Proposition~\ref{prop:comparison}(D), the metric currents $T * \rho_\varepsilon$ correspond to normal currents, so they belong to $\operatorname{im}\Upsilon_m$ by Theorem~\ref{thm:flat-nuclear} and Proposition~\ref{prop:comparison}(A).
    Thus
    \[
    T * \rho_\varepsilon \in \calDnucl_{m}(\R^d) \subset \calFb(\R^d) \hat\otimes_\varepsilon \calF(\R^d)^{\hat\otimes_\varepsilon m}.
    \]
    Now, the set of metric currents satisfying (B) is a closed subspace of $\calD_m(\R^d)$, hence weakly closed, so the weak limit $T$ satisfies (B).
\end{proof}
Together with Theorem~\ref{thm:main} below, this characterization identifies the distinction between metric currents and flat chains with the distinction between the injective and projective tensor products, restricted to multilinear forms satisfying the locality axiom.
The counterexamples of Tak\'a\v{c}, and more recently those of Alberti, Bellettini, Marchese and Tak\'a\v{c}~\cite{ABMT26}, show that this distinction is effective, even for metric currents of finite mass in dimensions $2\leq m<d$.
In addition, now that we know that metric currents belong to the injective tensor product, one can improve the conclusion of Lemma~\ref{lem:34}(A).
The convergence $T * \rho_\varepsilon \to T$ is strong in $\calFb(\R^d) \hat\otimes_\varepsilon \calF(\R^d)^{\hat\otimes_\varepsilon m}$.
This can be proved by mimicking the proof of Lemma~\ref{lem:34}(B).

We have shown that flat chains induce nuclear metric currents.
To prove the converse implication, we need to show that the map $\Upsilon_m$ has closed range.
By the closed range theorem \cite[Theorem~3.1.21]{megginson1998introduction}, this is equivalent to the fact that the adjoint map $\Delta_m^\# \colon \bH^{m, d} \to \bF^m(\R^d)$ has closed range.

\begin{Theorem}
    \label{thm:DeltaSharpSurjective}
    The pullback operator $\Delta_m^\# \colon \bH^{m, d} \to \bF^m(\R^d)$ is onto.
\end{Theorem}

This theorem is the technical core of the paper; its proof is deferred to Section~\ref{sec:proofDelta}.
It plays a central role in the proof of our main equivalence theorem.

\begin{Theorem}
\label{thm:main}
    The map $\Upsilon_m$ restricts to a Banach space isomorphism
    \[
    \Upsilon_m \colon \bF_m(\R^d) \to \calDnucl_{m}(\R^d).
    \]
\end{Theorem}

\begin{proof}
    It is already known that $\Upsilon_m$ is injective.
    To prove the surjectivity, fix $T \in \calDnucl_{m}(\R^d)$.
    By Proposition~\ref{prop:comparison}(D), the metric currents $T * \rho_\varepsilon$ correspond to normal currents, so they belong to $\operatorname{im}\Upsilon_m$ by Theorem~\ref{thm:flat-nuclear} and Proposition~\ref{prop:comparison}(A).
    By Lemma~\ref{lem:34}(B), $T * \rho_\varepsilon \to T$ in $\calDnucl_{m}(\R^d)$.
    Since $\operatorname{im} \Upsilon_m$ is closed by Theorem~\ref{thm:DeltaSharpSurjective} and the closed range theorem, $T \in \operatorname{im} \Upsilon_m$.
    We then conclude by the open mapping theorem that $\Upsilon_m^{-1}$ is continuous and therefore that $\Upsilon_m$ is a Banach space isomorphism.
\end{proof}

\subsection{Flat chain conjecture}
\label{subsec:FCC}
For metric currents of finite mass, the characterization of flat chains established above can be sharpened.
Indeed, it suffices to require nuclearity of the boundary, or equivalently membership of the $m$-linear form $T(1,\cdot,\dots,\cdot)$ in the appropriate projective tensor product.
This provides another formulation of the distinction between metric currents of finite mass and flat chains of finite mass, which is now known to be effective in all intermediate dimensions.
\begin{Proposition}
    \label{prop:FCC-boundary}
    Let $m \geq 1$ and $T \in \calM_m(\R^d)$ be a metric $m$-current of finite mass.
    The following are equivalent:
    \begin{itemize}
        \item[\upshape{(A)}] The de Rham current $C_m(T)$ associated to $T$ is a flat $m$-chain.
        \item[\upshape{(B)}] $T \in \calDnucl_{m}(\R^d)$.
    \item[\upshape{(C)}] $\partial T \in \calDnucl_{m-1}(\R^d)$.
        \item[\upshape{(D)}] $T(1, \cdot, \dots, \cdot) \in \calF(\R^d)^{\hat\otimes_\pi m}$.
    \end{itemize}
\end{Proposition}

\begin{proof}
    The equivalence (A) $\iff$ (B) follows from Theorem~\ref{thm:main}; the finite mass assumption on $T$ is not needed here.
    (B) $\implies$ (D) because $T(1, \cdot, \dots, \cdot)$ is the $m$-linear map obtained by applying $\langle \cdot, 1 \rangle \otimes_\pi \rmid \otimes_\pi \cdots \otimes_\pi \rmid$ to $T$.
    Here, $\langle \cdot, 1 \rangle$ is the linear map $\calFb(\R^d) \to \R$ corresponding to the function $1 \in \rmLipb(\R^d)$ and we further identify
    \[
    \R \hat\otimes_\pi \calF(\R^d)^{\hat\otimes_\pi m} \text{ and } \calF(\R^d)^{\hat\otimes_\pi m}.
    \]
    (D) $\implies$ (C) because the $m$-linear form $\partial T$ can be written
    \[
    \partial T = \left( \gamma \otimes_\pi \rmid \otimes_\pi \cdots \otimes_\pi \rmid \right) \left( T(1, \cdot, \dots, \cdot)\right),
    \]
    where $\gamma \colon \calF(\R^d) \to \calFb(\R^d)$ is the canonical map from~\S\ref{subsec:Lipb}.

    Finally, let us prove (C) $\implies$ (A).
    Suppose that $\partial T \in \calDnucl_{m-1}(\R^d)$.
    By Theorem~\ref{thm:main}, $C_{m-1}(\partial T)$ is a flat chain, so by Theorem~\ref{thm:flat-chains-representation}, there are $\xi \in L^1(\R^d; \bigwedge_{m-1} \R^d)$ and $\eta \in L^1(\R^d; \bigwedge_{m} \R^d)$ such that $C_{m-1}(\partial T) = \calL^d \wedge \xi +\boldsymbol{\partial} (\calL^d \wedge \eta)$.
    Let us abbreviate $\llbracket \xi \rrbracket = \Upsilon_{m-1}(\calL^d \wedge \xi)$ and $\llbracket \eta \rrbracket = \Upsilon_m(\calL^d \wedge \eta)$ for the metric currents associated with $\calL^d \wedge \xi$ and $\calL^d \wedge \eta$.
    Then
    \[
    \partial (T - \llbracket \eta \rrbracket) = \llbracket \xi \rrbracket.
    \]
    By Proposition~\ref{prop:comparison}(C), the metric currents $\llbracket\xi\rrbracket$ and $\llbracket\eta\rrbracket$ have finite mass, since their associated de Rham currents do.
    Thus, the normal mass of $T - \llbracket \eta \rrbracket$ is finite:
    \[
    \calN(T - \llbracket \eta \rrbracket) \leq \calM(T) + \calM(\llbracket \eta \rrbracket) + \calM(\llbracket \xi \rrbracket) < \infty.
    \]
    For this reason, the de Rham current $C_m(T - \llbracket \eta \rrbracket)$ is a normal $m$-current, and in particular it is a flat chain.
    We conclude that $C_m(T) = C_m(T - \llbracket \eta \rrbracket) + \calL^d \wedge \eta$ is a flat chain, as the sum of two flat chains.
\end{proof}

Note in particular that when $m=1$, the continuity axiom implies $T(1,\cdot)\in\calF(\R^d)$, so that~(D), and hence~(C), holds.
This already yields a proof of the one-dimensional flat chain conjecture, essentially the one given in~\cite{bouafia2026another}.

We give next another proof of the flat chain conjecture in top dimension, based on Theorem~\ref{thm:repr-F(R^d)} and on a maximal function characterization of absolutely continuous measures due to Bru\`e, Nguyen and Stefani.
\begin{Theorem}
\label{lem:measure-laplacian}
    Let $d\geq2$ and let $\mu$ be a finite signed Borel measure on $\R^d$.
    If there exist $g_{ij}\in L^1(\R^d)$, $1\leq i,j\leq d$, such that
    \begin{equation}
    \label{eq:measure-laplacian}
    \Delta\mu=\sum_{i,j=1}^d\partial_{ij}g_{ij}
    \end{equation}
    in the sense of distributions, then $\mu\ll\calL^d$.
\end{Theorem}
\begin{proof}
(A) For $r>0$, let
\[
\kappa_r=\frac{\ind_{B(0,r)}}{\alpha(d)r^d}.
\]
Our aim is to estimate the maximal function
\[
\widetilde M\mu(x):=\sup_{r>0}|(\kappa_r*\mu)(x)|.
\]
To this end, we shall obtain a representation of $\kappa_r*\mu$ in terms of convolutions of the $g_{ij}$ with suitable truncations of Calder\'on--Zygmund kernels.
Let $G$ be the radial fundamental solution of the Laplacian, normalized by $\Delta G=\delta_0$, where $\delta_0$ is the Dirac measure at the origin, so that
\[
\partial_iG(x)=\frac{x_i}{d\alpha(d)|x|^d},\qquad x\neq0.
\]
We define
\[
V_r(x)=\begin{cases}
G(re_1)+\dfrac{|x|^2-r^2}{2d\alpha(d)r^d},& |x|\leq r,\\[6pt]
G(x),& |x|>r.
\end{cases}
\]
Since the two expressions defining $V_r$, as well as their first derivatives, agree on the sphere of radius $r$, the distributional second derivatives of $V_r$ are represented by its classical second derivatives off that sphere.
Thus, in the sense of distributions, $\Delta V_r=\kappa_r$ and
\[
H_{ij,r}:=\partial_{ij}V_r=\frac{\delta_{ij}}{d}\kappa_r+\ind_{\R^d\setminus B(0,r)}K_{ij},
\]
where
\[
K_{ij}(x):=\frac{1}{d\alpha(d)}\left(\frac{\delta_{ij}}{|x|^d}-d\frac{x_ix_j}{|x|^{d+2}}\right),\qquad x\neq0.
\]
Here $\delta_{ij}$ is the Kronecker symbol.
In particular, $H_{ij,r}\in L^2(\R^d)\cap L^\infty(\R^d)$.
We deduce from $\Delta V_r=\kappa_r$ that
\[
\Delta H_{ij,r}=\partial_{ij}\kappa_r
\]
in the sense of tempered distributions.
Taking Fourier transforms yields, for almost every $\xi\in\R^d$,
\[
\widehat H_{ij,r}(\xi)=\frac{\xi_i\xi_j}{|\xi|^2}\widehat\kappa_r(\xi).
\]
Similarly, taking the Fourier transform of~\eqref{eq:measure-laplacian} in the sense of tempered distributions and using the continuity of the Fourier transforms of $\mu$ and $g_{ij}$ gives
\[
\widehat\mu(\xi)=\sum_{i,j=1}^d\frac{\xi_i\xi_j}{|\xi|^2}\widehat g_{ij}(\xi),\qquad \xi\neq0.
\]
Consequently,
\[
\widehat\kappa_r\,\widehat\mu=\sum_{i,j=1}^d\widehat H_{ij,r}\,\widehat g_{ij}
\]
almost everywhere.
Since $\kappa_r,H_{ij,r}\in L^2(\R^d)$, the convolution identity recalled in~\S\ref{subsec:fourier} and Plancherel's theorem yield
\begin{equation}
\label{eq:measure-ball-convolution}
\kappa_r*\mu=\sum_{i,j=1}^dH_{ij,r}*g_{ij}
\end{equation}
in $L^2(\R^d)$.

\medskip
(B) For $g\in L^1(\R^d)$, we denote by $Mg=\sup_{r>0}(\kappa_r*|g|)$ its Hardy--Littlewood maximal function and let
\[
K_{ij}^*g(x):=\sup_{r>0}\left|\int_{|z|>r}K_{ij}(z)g(x-z)\,dz\right|.
\]
By the expression of $H_{ij,r}$ established in (A),
\[
\sup_{r>0}|H_{ij,r}*g|\leq\frac{\delta_{ij}}d Mg+K_{ij}^*g.
\]
In view of~\eqref{eq:measure-ball-convolution}, we infer that
\begin{equation}
\label{eq:measure-maximal}
\widetilde M\mu\leq\sum_{i,j=1}^d\left(\frac{\delta_{ij}}d Mg_{ij}+K_{ij}^*g_{ij}\right)
\end{equation}
almost everywhere.
Indeed,~\eqref{eq:measure-ball-convolution} holds simultaneously almost everywhere for all positive rational $r$, and the supremum defining $\widetilde M\mu$ may be restricted to such radii, by continuity from above of $\mu$ on closed balls.
The kernels $K_{ij}$ are smooth off the origin, homogeneous of degree $-d$, and have zero mean on the unit sphere.
Thus, by classical Calder\'on--Zygmund theory, the maximal singular integral operators $K_{ij}^*$, like the Hardy--Littlewood maximal operator $M$, are of weak type $(1,1)$ and strong type $(2,2)$; see~\cite[Theorems~5.3.5 and~5.4.5]{Grafakos2014Classical}.

\medskip
(C) We next observe that, for every $g\in L^1(\R^d)$ and $A=M$ or $A=K_{ij}^*$,
\begin{equation}
\label{eq:measure-tail}
\lim_{\lambda\to\infty}\lambda\calL^d(\{Ag>\lambda\})=0.
\end{equation}
Indeed, given $h\in L^1(\R^d)\cap L^2(\R^d)$, it follows from the subadditivity of $A$ and the two estimates recalled in (B) that
\begin{align*}
\lambda\calL^d(\{Ag>\lambda\})&\leq\lambda\calL^d(\{A(g-h)>\lambda/2\})\\*
&\quad+\lambda\calL^d(\{Ah>\lambda/2\})\\*
&\leq C\|g-h\|_{L^1}+\frac C\lambda\|h\|_{L^2}^2.
\end{align*}
Letting $\lambda\to\infty$ and using the density of $L^1(\R^d)\cap L^2(\R^d)$ in $L^1(\R^d)$, we obtain~\eqref{eq:measure-tail}.
Combining~\eqref{eq:measure-maximal} and~\eqref{eq:measure-tail}, we conclude that
\[
\lim_{\lambda\to\infty}\lambda\calL^d(\{\widetilde M\mu>\lambda\})=0.
\]
According to~\cite[Theorem~1.4]{BNS19},
\[
\liminf_{\lambda\to\infty}\lambda\calL^d(\{\widetilde M\mu>\lambda\})\geq c_d|\mu^s|(\R^d),
\]
where $c_d>0$ is a dimensional constant and $\mu^s$ denotes the singular part of $\mu$ with respect to $\calL^d$.
(The supremum of the absolute values of the averages over balls is unchanged if open rather than closed balls are used, by continuity from below and from above.)
Consequently, $\mu^s=0$.
\end{proof}

Theorem~\ref{lem:measure-laplacian} is also a consequence of the structure theorem of De Philippis and Rindler~\cite[Theorem~1.1]{DPR16}.
Indeed, set $\nu=I_d\mu-(g_{ij})_{ij}\calL^d$, a matrix-valued finite measure, where $I_d$ denotes the identity matrix.
By~\eqref{eq:measure-laplacian}, $\rmdiv\rmdiv\nu=0$ in the sense of distributions.
The wave cone of $\calA=\rmdiv\rmdiv$ consists of the matrices $A$ for which $\langle A\xi,\xi\rangle=0$ for some $\xi\neq0$.
The polar of the singular part of $\nu$, if nonzero, is proportional to $I_d$ or $-I_d$, neither of which belongs to that wave cone; their theorem therefore implies $\mu^s=0$.
Our direct argument above avoids the general structure theorem for $\calA$-free measures.

We now deduce from Theorem~\ref{lem:measure-laplacian} the following theorem of De Philippis and Rindler~\cite[Theorem~1.15]{DPR16}, thereby providing an alternative proof of the flat chain conjecture in top dimension.
\begin{Theorem}[De Philippis and Rindler]
\label{thm:FCC-top}
    If $T\in\calM_d(\R^d)$, then $\|T\|\ll\calL^d$.
    In particular, $C_d(T)$ is a flat chain.
\end{Theorem}
\begin{proof}
The case $d=1$ follows from the representation~\eqref{eq:[[xi]]} in Theorem~\ref{thm:xi-nuclear}; we may thus assume that $d\geq2$.
Since $C_d(T)$ has finite mass, we write
\[
C_d(T)=\mu\wedge(e_1\wedge\cdots\wedge e_d)
\]
for some finite signed Borel measure $\mu$, meaning that $C_d(T)(\varphi\,dx_1\wedge\cdots\wedge dx_d)=\int\varphi\,d\mu$ for every $\varphi\in C_c^\infty(\R^d)$.
For each $i=1,\dots,d$, we define the continuous linear form $\alpha_i$ on $\rmLip_0(\R^d)$ by
\[
\alpha_i(\pi):=T(1,x_1,\dots,x_{i-1},\pi,x_{i+1},\dots,x_d).
\]
By the continuity axiom, $\alpha_i$ is sequentially weak* continuous, and hence belongs to $\calF(\R^d)$, by the Banach--Dieudonn\'e theorem and the weak* metrizability of the closed unit ball of $\rmLip_0(\R^d)$.
For $\varphi\in C_c^\infty(\R^d)$, the chain rule and alternation (Propositions~\ref{prop:chainrule} and~\ref{prop:alternating}, respectively) yield
\begin{align*}
\alpha_i(\varphi-\varphi(0))
&=\sum_{k=1}^d T(\partial_k\varphi,x_1,\dots,x_{i-1},x_k,x_{i+1},\dots,x_d)\\
&=T(\partial_i\varphi,x_1,\dots,x_d)\\
&=\int_{\R^d}\partial_i\varphi\,d\mu.
\end{align*}
In applying the chain rule, the two signs arising from moving the $i$-th differential argument to the first differential slot and back cancel.
Note that neither Proposition~\ref{prop:alternating} nor Proposition~\ref{prop:chainrule} relies on the flat chain conjecture.
By Theorem~\ref{thm:repr-F(R^d)}, there exists $g_i\in L^1(\R^d;\R^d)$ such that $-\alpha_i=\rmdiv g_i$.
It follows that
\begin{align*}
(\partial_i\mu)(\varphi)&=-\alpha_i(\varphi-\varphi(0))\\
&=-\int_{\R^d}\langle g_i,d\varphi\rangle\,d\calL^d\\
&=(\rmdiv g_i)(\varphi).
\end{align*}
Thus $\partial_i\mu=\rmdiv g_i$ in the sense of distributions.
Writing $g_i=(g_{i1},\dots,g_{id})$, we infer that
\[
\Delta\mu=\sum_{i,j=1}^d\partial_{ij}g_{ij}
\]
in the sense of distributions, and Theorem~\ref{lem:measure-laplacian} yields $\mu\ll\calL^d$.
Since $\|T\|\leq\|C_d(T)\|=|\mu|$, by the mass comparison in the proof of Proposition~\ref{prop:comparison}(C), the first assertion follows.
The second follows from the Radon--Nikodym theorem and Theorem~\ref{thm:flat-chains-representation}.
\end{proof}
In fact, the equations $\partial_i\mu=\rmdiv g_i$ obtained in this proof already say that the rows of the matrix-valued measure $I_d\mu-(g_{ij})_{ij}\calL^d$ have zero divergence; one could thus also apply~\cite[Corollary~1.13]{DPR16} directly.
This reduction via Lipschitz-free spaces differs from the original argument of De Philippis and Rindler, which relies on Alberti representations.

We conclude by formulating a consequence of the failure of the flat chain conjecture in the remaining dimensions in terms of nuclear currents.
\begin{Corollary}
\label{cor:FCC-failure}
    For every $2\leq m<d$, there exists $T\in\calM_m(\R^d)$ such that
    \begin{align*}
    T&\notin\calDnucl_m(\R^d),\\
    \partial T&\notin\calDnucl_{m-1}(\R^d),\\
    T(1,\cdot,\dots,\cdot)&\in\calF(\R^d)^{\hat\otimes_\varepsilon m}\setminus\calF(\R^d)^{\hat\otimes_\pi m}.
    \end{align*}
\end{Corollary}
\begin{proof}
By the result of Alberti, Bellettini, Marchese and Tak\'a\v{c}~\cite{ABMT26}, for each such pair $(m,d)$ there exists a metric $m$-current $T$ of finite mass such that $C_m(T)$ is not a flat chain.
The assertions now follow from Proposition~\ref{prop:FCC-boundary}, and from Theorem~\ref{thm:caracDm} for membership in the injective tensor product, by applying the bounded contraction induced by evaluation at $1$ in the first factor.
\end{proof}
Thus, the gap between the injective and projective tensor products manifests itself not only at the level of metric currents but also at the level of boundaries of metric currents of finite mass.
The regularizations $T*\rho_\varepsilon$ of these counterexamples are nuclear currents by Proposition~\ref{prop:comparison}(D) and Theorem~\ref{thm:main}, and their masses are uniformly bounded, by~\eqref{eq:metric-mass-convolution}.
They converge to $T$ in the injective norm, by the observation following Theorem~\ref{thm:caracDm}, but cannot converge in the projective norm, since the space of nuclear currents is complete for that norm and $T$ is not nuclear.
\space

\section{Extension of flat forms off the diagonal}
\label{sec:proofDelta}

\subsection{Some special cases}
\label{subsec:special}

The proof of Theorem~\ref{thm:DeltaSharpSurjective} will be split into several lemmas.
Solving the equation $\Delta_m^\# \eta = \omega$ can be seen as an extension problem, prescribing $\eta$ on the diagonal $\Delta_m(\R^d) = \{ (x, x, \dots, x) \in (\R^d)^{m+1} : x \in \R^d \}$.
The difficulty comes from the requirement that $\eta$ belong to $\bH^{m,d}$.

We first discuss some easy cases.
If $\omega$ has top degree, \ie $\omega = f\, dx_1 \wedge \cdots \wedge dx_d$ for some $f \in L^\infty(\R^d)$, a solution is given by
\[
\eta = f(x_1^{(1)}, \dots, x_d^{(d)}) \, dx_1^{(1)} \wedge \cdots \wedge dx_d^{(d)}.
\]
In other words, $\eta = H^\# \omega$, where $H \colon (\R^d)^{d+1} \to \R^d$ is the map
\[
(x^{(0)}, x^{(1)}, \dots, x^{(d)}) \mapsto (x_1^{(1)}, \dots, x_d^{(d)}).
\]
Clearly $\eta$ is a flat form (as the pullback of a flat form), closed (as $d\eta = dH^\# \omega = H^\# d\omega = 0$), and of type $(0, 1, \dots, 1)$, so $\eta \in \bH^{d,d}$ as required.
Furthermore, $\Delta_d^\# \eta = \Delta_d^\# H^\# \omega = (H \circ \Delta_d)^\# \omega = \omega$.

Another easy case is when $\omega$ has the form $\omega = f \, d\pi_1 \wedge \cdots \wedge d\pi_m$, where $f \in \rmLipb(\R^d)$ and $\pi_1, \dots, \pi_m \in \rmLip_0(\R^d)$.
Here we can construct an explicit solution
\begin{align*}
\eta & = f(x^{(0)}) \, d\big(\pi_1(x^{(1)})\big) \wedge \cdots \wedge d\big(\pi_m(x^{(m)})\big) \\
& = f \circ \operatorname{pr}_0 \, d(\pi_1 \circ \operatorname{pr}_1) \wedge \cdots \wedge
d( \pi_m \circ \operatorname{pr}_m)
\end{align*}
of the required type.
More generally, by a superposition argument, flat forms that can be written as
\[
\omega = \sum_{k=1}^\infty f^{(k)} \, d\pi_1^{(k)} \wedge \cdots \wedge d\pi_m^{(k)}, \qquad \text{where } \sum_{k=1}^\infty \| f^{(k)} \|_{\rmLipb(\R^d)} \prod_{i=1}^m \rmLip\big(\pi_i^{(k)}\big) < \infty,
\]
admit a solution to $\Delta_m^\# \eta = \omega$.
However, not every flat form has this shape, at least when $m=d$; this is precisely Tak\'a\v{c}'s result on the non-regularity of the prescribed Jacobian equation, see \cite[Theorem~1.4]{Takac2025}.

There is another case that admits an easy solution, namely when $\omega$ is a bounded Lipschitz differential $m$-form.
Writing
\[
\omega = \frac{1}{m!} \sum_{1 \leq i_1, \dots, i_m \leq d} \omega_{i_1, \dots, i_m} \, dx_{i_1} \wedge \cdots \wedge dx_{i_m},
\]
with the antisymmetry convention, see \S\ref{subsec:flatforms}, we construct
\[
\eta = \frac{1}{m!} \sum_{1 \leq i_1, \dots, i_m \leq d} \omega_{i_1, \dots, i_m}(x^{(0)}) \, dx_{i_1}^{(1)} \wedge \cdots \wedge dx_{i_m}^{(m)}.
\]
This form is clearly of type $(0, 1, \dots, 1)$, and its distributional exterior derivative
\[
d\eta = \frac{1}{m!} \sum_{1 \leq i_0, \dots, i_m \leq d} \partial_{i_0} \omega_{i_1, \dots, i_m} \, dx_{i_0}^{(0)} \wedge dx_{i_1}^{(1)} \wedge \cdots \wedge dx_{i_m}^{(m)},
\]
which is of type $(1, 1, \dots, 1)$, lies in $L^\infty$ because each $\omega_{i_1, \dots, i_m} \in \rmLipb(\R^d)$.
However, the flat-form hypothesis on $\omega$ only controls $\|\omega\|_\infty$ and $\|d\omega\|_\infty$, not the full derivative $D\omega$; so this construction does not address the general case.

\subsection{Induction on $m$}
For fixed $d$, we prove by induction on $m \geq 0$ the following statement.

\begin{Hm}
    There is a constant $C$ with the following property: for every $\omega \in \bF^m(\R^d)$, there exists $\eta \in \bH^{m,d}$ such that $\Delta_m^\# \eta = \omega$ and
    \begin{equation}
    \label{eq:bounds}
    \| \eta \|_\infty \leq C \| \omega \|_\infty, \qquad \| d \eta \|_\infty \leq C \|d \omega\|_\infty.
    \end{equation}
\end{Hm}

The base case $(\calH_0)$ is trivial: $\Delta_0 = \operatorname{id}$, so we simply take $\eta = \omega$.

Note that, by the open mapping theorem, the surjectivity of $\Delta_m^\#$ alone would already give some constant $C$ for which $\eta$ can be found with $\| \eta \|_{\mathrm{flat}} \leq C \| \omega \|_{\mathrm{flat}}$.
The finer requirement~\eqref{eq:bounds} is more natural, because $\| \omega \|_\infty$ and $\| d\omega \|_\infty$ have different homogeneity properties under rescaling, and we want a bound that reflects this.

In view of~\eqref{eq:bounds}, if $\omega$ is closed, we expect a closed solution $\eta$ to exist.
This is the case we treat first.

\begin{Lemma}
\label{lem:51}
Let $1 \leq m \leq d$, and suppose that $(\calH_{m-1})$ holds.
If $\omega \in C_c^\infty(\R^d; \bigwedge^m \R^d)$ is closed, then there is a closed $\eta \in \bH^{m, d}$ such that $\Delta_m^\# \eta = \omega$ and $\| \eta \|_\infty \leq C \| \omega \|_\infty$.
\end{Lemma}

\begin{proof}
    The case $m = d$ was settled in~\S\ref{subsec:special}, so we may assume $m < d$.
    Since $\R^d$ has trivial de Rham cohomology with compact support whenever $m < d$, see \cite[Corollary~4.7.1]{BottTu1982}, there is a compactly supported smooth $(m-1)$-form $\alpha$ such that $\omega = d \alpha$.
    In particular, $\alpha \in \bF^{m-1}(\R^d)$.
    By $(\calH_{m-1})$, there is $\beta \in \bH^{m-1, d}$ such that $\Delta_{m-1}^\# \beta = \alpha$ and
    \[
    \| d \beta \|_\infty \leq C \| d\alpha\|_\infty = C \| \omega \|_\infty.
    \]
    Furthermore, $d \beta$ is of type $(1, 1, \dots, 1)$ (the $1$ being repeated $m$ times), and, denoting by $\Pi \colon (\R^d)^{m+1} \to (\R^d)^m$ the projection that forgets the $0$-th factor
    \[
    \Pi \colon (x^{(0)}, \dots, x^{(m)}) \mapsto (x^{(1)}, \dots, x^{(m)}),
    \]
    it follows that $\eta := \Pi^\# d \beta$ is of type $(0, 1, \dots, 1)$.
    It is closed, even exact, and therefore $\eta \in \bH^{m, d}$.
    Moreover,
    \[
    \Delta_m^\# \eta = \Delta_{m}^\# \Pi^\# d \beta = (\Pi \circ \Delta_m)^\# d \beta =
    \Delta_{m-1}^\# d \beta = d \Delta_{m-1}^\# \beta = d \alpha = \omega.
    \]
    Finally, one has
    \[
    \| \eta \|_\infty \leq \| \eta \|_{\mathrm{flat}} \leq \max \left\{(\rmLip \Pi)^m, (\rmLip \Pi)^{m+1}\right\} \| d \beta \|_{\mathrm{flat}} = \| d \beta \|_{\mathrm{flat}} \leq C \|\omega\|_\infty
    \]
    and trivially $\| d \eta \|_\infty \leq C \| d \omega \|_\infty$, as both $\eta$ and $\omega$ are closed.
\end{proof}

Lemma~\ref{lem:51} will only be applied to smooth compactly supported forms; general flat forms are handled by approximation at the end of the proof, see~\S\ref{subsec:final}.

\subsection{Decomposition of forms}
Theorem~\ref{thm:DeltaSharpSurjective} would now follow if we could decompose every flat form $\omega$ as a sum $\omega = \alpha + \beta$ of a closed form and a differential form with $\rmLipb$ coefficients, since both cases have already been treated.
Unfortunately, this is not possible: it would require solving the equation $d\beta = d\omega$, where the unknown $\beta$ is a Lipschitz form, and this equation is known to be unsolvable in general.
This negative result is due to Tak\'a\v{c} \cite[Theorem~7.1]{Takac2025}; it can also be derived from the methods of Bourgain--Brezis \cite{BourgainBrezis2003} or McMullen \cite{McMullen1998}.
We may, however, ask for a weaker regularity of $\beta$.
Instead of $\| D\beta \|_\infty < \infty$ (where $D\beta$ is the total derivative of $\beta$), we can require $D\beta$ to have bounded mean oscillation.
A more precise statement is given in Lemma~\ref{lem:52}.

Recall that a locally integrable function $f$ is said to be of \emph{bounded mean oscillation} if
\[
\| f \|_{\mathrm{BMO}} := \sup_{B} \frac{1}{|B|} \int_B | f - f_B | \, dx < \infty,
\]
where the supremum is taken over all balls $B \subset \R^d$, $|B|:=\calL^d(B)$, and $f_B := \frac{1}{|B|}\int_B f$ denotes the average of $f$ over $B$.
Note that $L^\infty(\R^d) \subset \mathrm{BMO}(\R^d)$, and the inclusion is strict.
For $\beta \in C^\infty_c(\R^d; \bigwedge^m\R^d)$, we set
\[
\| D \beta \|_{\mathrm{BMO}} := \max_{1 \leq i_0, \dots, i_m \leq d} \left\| \frac{\partial \beta_{i_1, \dots, i_m}}{\partial x_{i_0}} \right\|_{\mathrm{BMO}}.
\]

\begin{Lemma}
\label{lem:52}
    Let $\omega \in C^\infty_c(\R^d; \bigwedge^m \R^d)$.
    There exists a decomposition $\omega = \alpha+ \beta$, where
    \begin{itemize}
        \item[\upshape{(A)}] $\alpha, \beta \in C^\infty_c(\R^d; \bigwedge^m \R^d)$.
        \item[\upshape{(B)}] $d\alpha = 0$ and $d\beta = d \omega$.
        \item[\upshape{(C)}] $\| \alpha \|_\infty \leq C \|\omega\|_\infty$ and $\| \beta \|_\infty \leq C \|\omega \|_\infty$.
        \item[\upshape{(D)}] $\| D \beta \|_{\mathrm{BMO}} \leq C \| d \omega \|_\infty$.
    \end{itemize}
\end{Lemma}

\begin{proof}
If $d\omega = 0$, we simply take $\alpha = \omega$ and $\beta = 0$.
We henceforth assume that $d\omega \neq 0$, and we introduce a length scale $L > 0$ to be chosen at the end of the proof.
For $h \in \R^d$, let $\tau_h \colon x \mapsto x + h$ denote the translation by $h$, and let $\iota_h$ denote the interior product with the constant vector field $h$.
By the homotopy formula for differential forms \cite[4.1.9]{Federer1969}, one has, for each form $\zeta \in C^\infty_c(\R^d; \bigwedge^{\ell} \R^d)$,
\begin{equation}
\label{eq:cartan_translation}
\tau_h^\# \zeta - \zeta = d(K_h \zeta) + K_h(d\zeta),
\end{equation}
where $K_h \colon C^\infty_c(\R^d ; \bigwedge^{\ell} \R^d) \to C^\infty_c(\R^d ; \bigwedge^{\ell-1} \R^d)$ is the homotopy operator
\[
K_h (\zeta) = \int_0^1 \tau_{th}^\# (\iota_h \zeta) \, dt.
\]
In other words,
\[
K_h(\zeta)(x) (v_1, \dots, v_{\ell-1}) = \int_0^1 \zeta(x + th)(h, v_1, \dots, v_{\ell-1}) \, dt
\]
for all $x \in \R^d$ and $v_1, \dots, v_{\ell-1} \in \R^d$.

Applying~\eqref{eq:cartan_translation} to $\zeta = d\omega$, we obtain $\tau_h^\# d\omega - d\omega = d(K_h (d\omega))$, that is,
\begin{equation}
    \label{eq:domega}
d\left( \tau_h^\# \omega - K_h( d\omega )\right) = d\omega
\qquad \text{for all } h \in \R^d.
\end{equation}
We now average over $h$, as in de Rham's regularization homotopy formula~\cite[Chapter~III, \S~15, Theorem~12]{deRham1984}, and set
\begin{align*}
\beta & := \int_{\R^d} \rho_L(h) \left( \tau_h^\# \omega - K_h (d\omega) \right)  dh \\
& = \omega * \rho_L - \int_{\R^d} \rho_L(h)  K_h (d\omega) \, dh,
\end{align*}
where we have used that $\rho$ is even.
Then $\beta$ is smooth and compactly supported, and~\eqref{eq:domega} implies that $d\beta = d\omega$.
So the form $\alpha := \omega - \beta$ is closed.
This proves~(A) and~(B).

\medskip
(C) Since $\|\tau_h^\# \omega\|_\infty = \|\omega\|_\infty$ and $\|K_h d\omega\|_\infty \leq |h| \, \|d\omega\|_\infty$, and since $\rho_L$ is a probability density supported in $B(0, L)$, one has
\[
\|\beta\|_\infty \leq \int_{\R^d} \rho_L(h) \bigl( \|\omega\|_\infty
+ |h| \, \|d\omega\|_\infty \bigr) \, dh
\leq \|\omega\|_\infty + L \|d\omega\|_\infty,
\]
and therefore $\|\alpha\|_\infty \leq 2 \|\omega\|_\infty + L \|d\omega\|_\infty$.

\medskip
(D) The first term $\omega * \rho_L$ in the definition of $\beta$ is Lipschitz, with
\begin{equation}
\label{eq:52D4}
\|D(\omega * \rho_L)\|_\infty \leq C \|\omega\|_\infty \, \|D\rho_L\|_{L^1}
= \frac{C}{L} \|\omega\|_\infty,
\end{equation}
so that $\|D(\omega * \rho_L)\|_{\mathrm{BMO}} \leq 2 \|D(\omega * \rho_L)\|_\infty \leq \frac{C}{L} \|\omega\|_\infty$.
We estimate the second term, which for fixed $L$ only depends on $d\omega$, using second-order Riesz transforms.
Its coefficients are
\begin{equation}
\label{eq:52D1}
\left( \int_{\R^d} \rho_L(h) \, K_h (d\omega) \, dh \right)_{i_1, \dots, i_m}(x)
= \sum_{i = 1}^d \int_{\R^d} \int_0^1 \rho_L(h) \, h_{i} \,
(d\omega)_{i, i_1, \dots, i_m}(x + th) \, dt \, dh,
\end{equation}
where $(d\omega)_{i, i_1, \dots, i_m}$ are the components of $d\omega$, following the antisymmetric convention (see \S\ref{subsec:flatforms}).

Fix $j \in \{1, \dots, d\}$.
The derivative of~\eqref{eq:52D1} with respect to $x_j$ has the form
\begin{equation}
    \label{eq:52D2}
\frac{\partial}{\partial x_j} \sum_{i=1}^d \int_{\R^d} \int_{0}^1 \rho_L(h) h_{i} (d\omega)_{i, i_1, \dots, i_m}(x + th) \, dt \, dh = \sum_{i=1}^d T_{i, j} \left( (d\omega)_{i, i_1, \dots, i_m} \right),
\end{equation}
where $T_{i,j} \colon C^\infty_c(\R^d) \to C^\infty_c(\R^d)$ are the operators
\[
T_{i, j}(f)(x) = \frac{\partial}{\partial x_j}\int_{\R^d} \int_0^1 \rho_L(h) h_i f(x + th) \, dt \, dh.
\]
We compute the Fourier transform of $T_{i,j}(f)$, using the convention of~\S\ref{subsec:fourier}.
Differentiation under the integral and Fubini's theorem are justified by the smoothness and compact support of $f$ and $\rho_L$.
Using the evenness of $\rho_L$ and the standard properties of the Fourier transform, we obtain
\begin{align*}
\widehat{T_{i,j}(f)}(\xi)
&= 2\mathrm{i}\pi \xi_j \, \widehat f(\xi) \int_0^1 \widehat{h_i \rho_L}(-t\xi) \, dt \\
&= \xi_j \widehat f(\xi) \int_0^1 (\partial_i \widehat{\rho_L})(t\xi) \, dt.
\end{align*}
Since $\rho_L$ is radial, so is its Fourier transform, and we write $\widehat{\rho_L}(\xi) = q_L(|\xi|)$.
As $q_L(0) = 1$, it follows that, for $\xi \neq 0$,
\begin{align*}
\widehat{T_{i,j}(f)}(\xi)
&= \frac{\xi_i\xi_j}{|\xi|} \widehat f(\xi) \int_0^1 q_L'(t|\xi|) \, dt \\
&= \frac{\xi_i\xi_j}{|\xi|^2} \bigl(\widehat{\rho_L}(\xi)-1\bigr) \widehat f(\xi).
\end{align*}
Denoting by $R_i$ the Riesz transform with Fourier multiplier $-\mathrm{i}\xi_i/|\xi|$, we thus have
\[
T_{i,j}(f) = R_i R_j(f - \rho_L * f).
\]
The second-order Riesz transforms $R_i R_j$ are Calder\'on--Zygmund operators (up to a multiple of the identity, which is also bounded from $L^\infty$ to $\mathrm{BMO}$), and hence are bounded from $L^\infty$ to $\mathrm{BMO}$ by~\cite[Theorem~8.2.7]{Grafakos2014Modern}.
Consequently,
\begin{equation}
\label{eq:52D3}
\|T_{i,j}(f)\|_{\mathrm{BMO}} \leq C \|f - \rho_L * f\|_\infty \leq 2C \|f\|_\infty,
\end{equation}
where the constant $C$ is independent of $L$, since $\rho_L$ is a probability density.
Combining~\eqref{eq:52D4}, \eqref{eq:52D2} and~\eqref{eq:52D3}, we obtain
\[
\|D\beta\|_{\mathrm{BMO}} \leq C \left( \frac{\|\omega\|_\infty}{L} + \|d\omega\|_\infty \right).
\]
We finally choose
\[
L := \frac{\|\omega\|_\infty}{\|d\omega\|_\infty},
\]
which yields both the estimates in (C) and the estimate in (D).
\end{proof}

For fixed $L$, the formulas defining $\alpha$ and $\beta$ are linear in $\omega$, but the choice of $L$ depends on $\omega$, so that the decomposition constructed above is in general nonlinear.

\subsection{\texorpdfstring{From $\mathrm{BMO}$ to $L^\infty$}{From BMO to L-infinity}} \label{subsec:54}
Lemma~\ref{lem:52} only controls the $\mathrm{BMO}$ seminorm of the total derivative of the form $\beta$, so we need tools to pass from a $\mathrm{BMO}$ bound to an $L^\infty$ estimate.
This can be done by convolution with suitable kernels, which is the purpose of Lemmas~\ref{lem:BMOtoLinfty} and~\ref{lem:estimBMO}.
Note that Lemma~\ref{lem:BMOtoLinfty} is almost a restatement of the definition of $\mathrm{BMO}$.

We use the standard multi-index notation: for $p, s \in \N^d$, we write $|p| = p_1 + \cdots + p_d$, $\partial^{|p|}/\partial x^p$, $s \leq p$ (componentwise), and $\binom{p}{s}$, as well as multinomial coefficients.

\begin{Lemma}
    \label{lem:BMOtoLinfty}
    Let $f \in \mathrm{BMO}(\R^d)$ and $\phi \in C^\infty_c(\R^d)$.
    Suppose that $\phi$ is supported in a ball $B(0, \delta)$, with $\delta > 0$, and that $\int_{\R^d} \phi = 0$ and
    \[
    \|\phi\|_\infty \leq \frac{K}{\delta^d},
    \]
    for a constant $K \geq 0$.
    Then $f * \phi \in L^\infty(\R^d)$ and
    \[
    \| f * \phi \|_{\infty} \leq C K \| f \|_{\mathrm{BMO}},
    \] with the constant $C$ depending only on $d$.
\end{Lemma}

\begin{proof}
    For any $x \in \R^d$, one has
    \begin{align*}
    |(f * \phi)(x)| & = \left|\int_{\R^d} \phi(y) f(x - y) \, dy \right| \\
    & = \left|\int_{\R^d} \phi(y) \left( f(x-y) - f_{B(x, \delta)} \right) dy \right|\\
    & \leq \| \phi \|_\infty \int_{B(x, \delta)} |f(y) - f_{B(x, \delta)} | \, dy \\ & 
    \leq \frac{K}{\delta^d} \calL^d (B(x, \delta)) \| f \|_{\mathrm{BMO}} \\
    & \leq CK \| f\|_{\mathrm{BMO}}. \qedhere
    \end{align*}
\end{proof}

\begin{Lemma}
\label{lem:estimBMO}
    Let $f \in C^\infty_c(\R^d)$, and let $F$ denote the function $f * \rho_\delta$, regarded as a function of both the spatial variable $x \in \R^d$ and the scale $\delta > 0$:
    \[
    F \colon (x, \delta) \in \R^d \times \RZP \mapsto f * \rho_\delta(x) = \frac{1}{\delta^d}\int_{\R^d} \rho\left( \frac{y}{\delta}\right) f(x-y)\, dy. 
    \]
    Then $F \in C^\infty(\R^d \times \RZP)$ and
    \begin{equation}
        \label{eq:54conclusion}
    \left\|
    \frac{\partial^{|p|}}{\partial x^p} \frac{\partial^q F}{\partial \delta^q} \right\|_{L^\infty(\R^d_x)} \leq
    C \frac{\| Df \|_{\mathrm{BMO}}}{\delta^{|p| + q - 1}}
    \end{equation}
    for all $\delta > 0$, for every multi-index $p = (p_1, \dots, p_d)$ and every $q \geq 0$, such that $|p| + q \geq 1$ and $(|p|, q) \neq (1, 0)$.
    The constant $C$ in~\eqref{eq:54conclusion} depends on $d, p, q$ but not on $\delta$.
\end{Lemma}

\begin{proof}
    That $F$ is smooth on $\R^d \times \RZP$ follows from standard arguments.
    We therefore focus on proving~\eqref{eq:54conclusion}.

    We start with the case where $p \neq 0$.
    There is $i \in \{1, \dots, d\}$ such that $p_i \geq 1$.
    Let $p'$ denote the multi-index such that $p_i' = p_i - 1$ and $p_j' = p_j$ for every other index $j \in \{1, \dots, d\} \setminus \{i\}$.
    One can transfer the derivative with respect to $x_i$ onto $f$:
    \begin{equation}
        \label{eq:54transfer}
     \frac{\partial^{|p|}}{\partial x^p} \frac{\partial^q F}{\partial \delta^q}=
    \frac{\partial^{|p|}}{\partial x^p} \frac{\partial^q}{\partial \delta^q} (f * \rho_\delta) = \frac{\partial f}{\partial x_i} * \frac{\partial^q}{\partial \delta^q} \frac{\partial^{|p|-1}}{\partial x^{p'}} (\rho_\delta),
    \end{equation}
    where one computes
    \[
    \frac{\partial^{|p|-1}}{\partial x^{p'}} (\rho_\delta) = \frac{1}{\delta^{d + |p| - 1}} \frac{\partial^{|p|-1} \rho}{\partial x^{p'}} \left( \frac{x}{\delta} \right).
    \]
    By the Leibniz rule, we derive the following estimate:
    \begin{align}
    \left\| \frac{\partial^q}{\partial \delta^q} \frac{\partial^{|p|-1}}{\partial x^{p'}} (\rho_\delta) \right\|_{L^\infty(\R^d_x)} & \leq \frac{C}{\delta^{d + |p| + q - 1}} \max_{0 \leq \ell \leq q} \| D^{|p|-1 + \ell} \rho \|_\infty \notag \\
    & \leq \frac{C}{\delta^{d + |p| + q - 1}}. \label{eq:54:1}
    \end{align}
    In order to apply Lemma~\ref{lem:BMOtoLinfty}, we need to check that our kernel has zero mean.
    If $|p| = 1$, \ie $p' = 0$ (and therefore $q \geq 1$ as $(|p|, q) \neq (1, 0)$ by assumption), then this is true because
    \[
    \int_{\R^d} \frac{\partial^q}{\partial \delta^q} \rho_\delta(x) \, dx = \frac{d^q}{d \delta^q} \int_{\R^d} \rho_\delta = 0
    \]
    as $\int_{\R^d} \rho_\delta = 1$.

    If $|p| \geq 2$, this is even simpler:
    \[
    \int_{\R^d} \frac{\partial^{|p| - 1}}{ \partial x^{p'}} \left( \frac{\partial^q}{\partial \delta^q} (\rho_\delta(x))\right) \, dx = 0
    \]
    as the integral of a derivative of a smooth compactly supported function.
    In either case ($|p| = 1$ or $|p| \geq 2$), owing to~\eqref{eq:54transfer} and~\eqref{eq:54:1}, we can apply Lemma~\ref{lem:BMOtoLinfty} and conclude that~\eqref{eq:54conclusion} holds.

    We proceed with the case $p = 0$ and $q \geq 1$.
    We first compute
    \[
    \frac{\partial}{ \partial \delta} (\rho_\delta(x)) = - \frac{d}{\delta^{d+1}} \rho \left( \frac{x}{\delta} \right) - \frac{1}{\delta^{d+2}} \nabla \rho \left( \frac{x}{\delta} \right) \cdot x.
    \]
    A short computation shows that this $\delta$-derivative can be written as a spatial divergence:
    \[
    \frac{\partial}{\partial \delta} (\rho_\delta(x)) = - \frac{1}{\delta^{d+1}} \rmdiv_x \left(  \rho \left( \frac{x}{\delta}\right) x\right).
    \]
    Hence
    \begin{align*}
        \frac{\partial F}{\partial \delta}  & = f * \frac{\partial}{\partial \delta} (\rho_\delta) \\
        & = - \frac{1}{\delta^{d+1}}f * \rmdiv_x \left( \rho \left(\frac{x}{\delta}\right) x\right) \\
        & = - \frac{1}{\delta^{d+1}}\sum_{k=1}^d \frac{\partial f}{\partial x_k} *  \left( \rho\left( \frac{x}{\delta}\right) x_k\right).
    \end{align*}
    Therefore, we need to estimate
    \[
    \frac{\partial^q F}{\partial \delta^q} = - \sum_{k=1}^d
    \frac{\partial f}{\partial x_k} * \frac{\partial^{q-1}}{\partial \delta^{q-1}} \left( \frac{1}{\delta^{d+1}} \rho \left(\frac{x}{\delta} \right) x_k \right).
    \]

    With Lemma~\ref{lem:BMOtoLinfty} in mind, we study the kernel in the previous expression.
    We have
    \begin{align*}
        \left\| \frac{\partial^{q-1}}{\partial \delta^{q-1}} \left( \frac{1}{\delta^{d+1}} \rho \left(\frac{x}{\delta} \right) x_k \right) \right\|_{L^\infty(\R^d_x)} & = \left\| \frac{\partial^{q-1}}{\partial \delta^{q-1}} \left( \frac{1}{\delta^{d}} \rho \left(\frac{x}{\delta} \right) \frac{x_k}{\delta} \right) \right\|_{L^\infty(\R^d_x)} \\
        & \leq \frac{C}{\delta^{d+q-1}} \max_{0 \leq \ell \leq q-1} \| D^\ell (\rho(x) x_k) \|_\infty \\
        & \leq \frac{C}{\delta^{d+q-1}}.
    \end{align*}
    The first inequality comes from Leibniz's rule.
    Finally, we have
    \begin{align*}
    \int_{\R^d}  \frac{\partial^{q-1}}{\partial \delta^{q-1}} \left( \frac{1}{\delta^{d+1}} \rho \left(\frac{x}{\delta} \right) x_k \right) \, dx & =  \frac{\partial^{q-1}}{\partial \delta^{q-1}} \int_{\R^d} \frac{1}{\delta^{d+1}} \rho \left(\frac{x}{\delta} \right) x_k  \, dx\\ &= 
    \frac{\partial^{q-1}}{\partial \delta^{q-1}} \int_{\R^d} \rho(x) x_k  \, dx \\
    & = 0.
    \end{align*}
    The last equality comes from the fact that our $\rho$ was chosen to be even in \S\ref{subsec:notation}, and thus the integral $\int_{\R^d} \rho(x) x_k \, dx$ is zero.
    Consequently, we can apply Lemma~\ref{lem:BMOtoLinfty} again and this proves~\eqref{eq:54conclusion} in the case $p = 0$.
\end{proof}

\subsection{A naive solution}\label{subsec:naive}
To any sufficiently regular function $\Psi \colon (\R^d)^{m+1} \to \R$, one can associate a form
\[
\eta = \sum_{1 \le i_1, \dots, i_m \le d} \frac{\partial^m \Psi}{\partial x^{(1)}_{i_1} \cdots \partial x^{(m)}_{i_m}}\, dx^{(1)}_{i_1} \wedge \cdots \wedge dx^{(m)}_{i_m},
\]
which is of type $(0,1,\dots,1)$, and whose exterior derivative
\[
d\eta = \sum_{1 \le i_0, \dots, i_m \le d} \frac{\partial^{m+1} \Psi}{\partial x^{(0)}_{i_0} \cdots \partial x^{(m)}_{i_m}}\, dx^{(0)}_{i_0} \wedge dx^{(1)}_{i_1} \wedge \cdots \wedge dx^{(m)}_{i_m}
\]
is, as expected, of type $(1,1,\dots,1)$.
In fact, the converse also holds (although we will not need it here): any form $\eta$ such that $\eta$ and $d\eta$ satisfy these type constraints must arise from such a potential $\Psi$.
This follows from $m$ repeated applications of the Poincaré lemma, once one observes that $\eta$ is closed in the variables $x^{(1)}, \dots, x^{(m)}$.

The function $\Psi$ is a potential for $\eta$.
As explained in~\S\ref{rem:dual-functions}, it is a more fundamental object than $\eta$ itself, and we shall accordingly solve the equation $\Delta_m^\# \eta = \omega$ by constructing a suitable potential $\Psi$.

A naive solution, and in a sense the only canonical one, is given by
\[
\Psi_{\mathrm{naive}}(\boldx) = \bigl\langle \llbracket x^{(0)}, \dots,
x^{(m)} \rrbracket, \omega \bigr\rangle,
\]
where $\llbracket x^{(0)}, \dots, x^{(m)} \rrbracket \in \bF_m(\R^d)$ denotes the oriented simplex with vertices $x^{(0)}, \dots, x^{(m)}$, see~\cite[4.1.11]{Federer1969}.
Suppose that $\omega$ is smooth.
Let $S_m = \{t \in [0,1]^m : \sum_{k=1}^m t_k \leq 1\}$ denote the standard simplex, and let $A_{\boldx} \colon S_m \to \R^d$ be the affine map defined by $A_{\boldx}(t) = x^{(0)} + \sum_{k=1}^m t_k(x^{(k)} - x^{(0)})$.
By the definition of integration over an oriented simplex, we have
\[
\Psi_{\mathrm{naive}}(\boldx) = \langle \Sigma(\boldx), \overline\omega(\boldx) \rangle,
\]
where
\begin{equation}
    \label{eq:def_Sigma}
\Sigma(\boldx) = \frac{1}{m!}(x^{(1)} - x^{(0)}) \wedge \cdots \wedge (x^{(m)} - x^{(0)})
\end{equation}
and
\[
\overline\omega(\boldx) = m! \int_{S_m} \omega(A_{\boldx}(t))\,dt.
\]
Note that the norm of $\Sigma(\boldx)$ is the $m$-volume of the simplex $\llbracket x^{(0)}, \dots, x^{(m)} \rrbracket$, and that $\Sigma(\boldx)$ carries its orientation.
Note that $\overline\omega$ is smooth and that $\overline\omega \circ \Delta_m = \omega$.

More generally, given any smooth $\Omega \colon (\R^d)^{m+1} \to \bigwedge^m \R^d$, consider the potential $\Psi = \langle \Sigma, \Omega \rangle$.
Since all partial derivatives of $\Sigma$ of order strictly less than $m$ vanish on the diagonal, and since
\[
\frac{\partial^m \Sigma}{\partial x^{(1)}_{i_1} \cdots \partial x^{(m)}_{i_m}} = \frac{1}{m!} e_{i_1} \wedge \cdots \wedge e_{i_m},
\]
the Leibniz formula yields
\begin{equation}
    \label{eq:potential_diagonal}
\frac{\partial^m \Psi}{\partial x^{(1)}_{i_1} \cdots \partial x^{(m)}_{i_m}}(\Delta_m(x)) = \frac{1}{m!}\langle e_{i_1} \wedge \cdots \wedge e_{i_m}, \Omega(\Delta_m(x)) \rangle.
\end{equation}
Applying this identity with $\Omega = \overline\omega$ and using the classical pullback of smooth forms, we infer that the smooth differential form
\[
\eta_{\mathrm{naive}} = \sum_{1 \leq i_1, \dots, i_m \leq d} \frac{\partial^m \Psi_{\mathrm{naive}}}{\partial x^{(1)}_{i_1} \cdots \partial x^{(m)}_{i_m}}\, dx^{(1)}_{i_1} \wedge \cdots \wedge dx^{(m)}_{i_m}
\]
satisfies
\[
\Delta_m^\# \eta_{\mathrm{naive}} = \frac{1}{m!} \sum_{1 \leq i_1, \dots, i_m \leq d} \omega_{i_1, \dots, i_m}\, dx_{i_1} \wedge \cdots \wedge dx_{i_m} = \omega.
\]
The problem is that the flat norm of $\eta_{\mathrm{naive}}$ is not controlled by that of $\omega$; it may even be infinite.

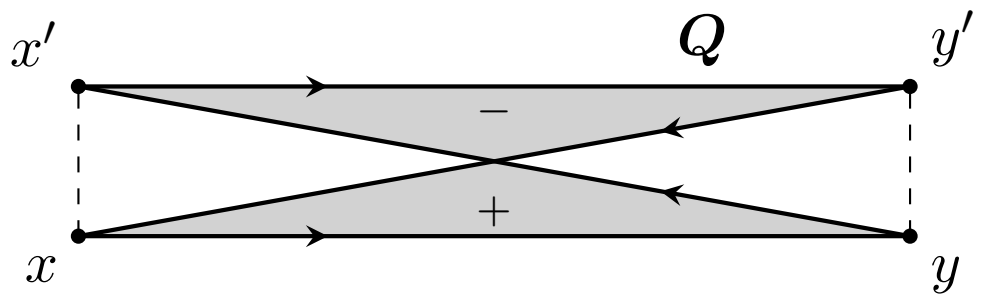
\begin{figure}[H]
\centering
\begin{tikzpicture}[scale=1.1,
    mid arrow/.style={postaction={decorate}, decoration={markings,
      mark=at position 0.3 with {\arrow{stealth}}}}]
  \def\e{0.9}
  \def\h{5}
  \coordinate (x)  at (0,0);
  \coordinate (y)  at (\h,0);
  \coordinate (xp) at (0,\e);
  \coordinate (yp) at (\h,\e);
  \coordinate (c)  at (\h/2,\e/2);
  \fill[gray!35] (x) -- (y) -- (c) -- cycle;
  \fill[gray!35] (c) -- (xp) -- (yp) -- cycle;
  \node at (\h/2,\e/6) {\scriptsize $+$};
  \node at (\h/2,5*\e/6) {\scriptsize $-$};
  \draw[dashed] (x) -- (xp);
  \draw[dashed] (y) -- (yp);
  \draw[thick, mid arrow] (x) -- (y);
  \draw[thick, mid arrow] (y) -- (xp);
  \draw[thick, mid arrow] (xp) -- (yp);
  \draw[thick, mid arrow] (yp) -- (x);
  \foreach \p in {x,xp,y,yp} \fill (\p) circle (1.3pt);
  \node[below left]  at (x)  {$x$};
  \node[below right] at (y)  {$y$};
  \node[above left]  at (xp) {$x'$};
  \node[above right] at (yp) {$y'$};
  \node[above] at (0.75*\h,\e) {$\boldsymbol{Q}$};
\end{tikzpicture}
\caption{The area of the shaded region $\boldsymbol{S}$, which fills the crossed quadrilateral $\boldsymbol{Q}$, is not $O(|x - x'|\,|y - y'|)$.}
\label{fig:bowtie}
\end{figure}

To see this, let $m = 1$, and write $(x, y)$ for a point of $\R^d \times \R^d$.
For $x, x', y, y' \in \R^d$, the rectangular increment of $\Psi_{\mathrm{naive}}$ is
\[
\Psi_{\mathrm{naive}}(x, y) - \Psi_{\mathrm{naive}}(x', y)
- \Psi_{\mathrm{naive}}(x, y') + \Psi_{\mathrm{naive}}(x', y')
= \langle \boldsymbol{Q}, \omega \rangle,
\]
where $\boldsymbol{Q} := \llbracket x, y \rrbracket + \llbracket y, x' \rrbracket + \llbracket x', y' \rrbracket + \llbracket y', x \rrbracket$ is the skew quadrilateral with vertices $x, y, x', y'$, whose diagonals are $\llbracket x, x' \rrbracket$ and $\llbracket y, y' \rrbracket$.
By~\S\ref{rem:dual-functions}, a bound on $\| d\eta_{\mathrm{naive}} \|_{\infty}$ amounts to an estimate $|\langle \boldsymbol{Q}, \omega \rangle| \leq \Lambda  |x - x'| \, |y - y'|$.
Since $\boldsymbol{Q}$ is a cycle, one has $\langle \boldsymbol{Q}, \omega \rangle = \langle \boldsymbol{S}, d\omega \rangle$ whenever $\boldsymbol{\partial S} = \boldsymbol{Q}$, so such an estimate, with $\Lambda \leq C \|\omega\|_{\mathrm{flat}}$, would follow if $\boldsymbol{Q}$ could always be filled by a $2$-chain $\boldsymbol{S}$ with $\bM(\boldsymbol{S}) \leq C |x - x'| \, |y - y'|$.
This is not possible, even when $d = 2$, because of bowtie configurations, see Figure~\ref{fig:bowtie}.
For an explicit example, take $m = 1$, $d = 2$, and consider the flat form $\omega = \cos(x_2)\,dx_1$, so that $\|\omega\|_\infty = \|d\omega\|_\infty = 1$.
The naive potential is given by
\[
\Psi_{\mathrm{naive}}(x,y) = (y_1-x_1)\int_0^1 \cos((1-t)x_2+ty_2)\,dt.
\]
Differentiating under the integral sign, we obtain
\[
\frac{\partial^2\Psi_{\mathrm{naive}}}{\partial x_2 \partial y_2}(x,y) = -(y_1-x_1)\int_0^1 t(1-t)\cos((1-t)x_2+ty_2)\,dt.
\]
In particular, for every $r>0$,
\[
\frac{\partial^2\Psi_{\mathrm{naive}}}{\partial x_2 \partial y_2}((0,0),(r,0)) = -\frac r6.
\]
Since this partial derivative is the coefficient of $dx_2 \wedge dy_2$ in $d\eta_{\mathrm{naive}}$, we conclude that $\|d\eta_{\mathrm{naive}}\|_\infty = \infty$.
The idea of the construction in~\S\ref{subsec:construction} is to mollify $\omega$ at a scale comparable to the diameter of the simplex, so that the inverse powers of the smoothing scale appearing in the estimates of the higher-order derivatives compensate for the powers of the diameter arising in the differentiation of the potential.

\subsection{Construction of a potential}\label{subsec:construction}
The next lemmas will be used to solve the equation $\Delta_m^\# \eta = \omega$, where $\omega$ is a smooth, compactly supported $m$-form on $\R^d$, with bounds on $\eta$ and $d\eta$ involving only $\|\omega\|_\infty$, $\|d\omega\|_\infty$ and $\|D\omega\|_{\mathrm{BMO}}$.
They will allow us to treat the $\mathrm{BMO}$-controlled part in the decomposition given by Lemma~\ref{lem:52}.
The form $\eta$ will be constructed by means of a potential $\Psi$.

We first define the map $W \colon \R^d \times \R \to \bigwedge^m \R^d$ by
\begin{equation}\label{eq:defW}
W(x,t) = \int_{\R^d} \rho(z) \omega(x-tz)\,dz.
\end{equation}
Note that $W(x,t) = (\omega * \rho_t)(x)$ for $t>0$, that $W(x,0) = \omega(x)$, and that $W$ is smooth and, owing to the evenness of $\rho$, even in its second variable.
We next define the distance function $\delta \colon (\R^d)^{m+1} \to \R$ to the diagonal $\Delta_m(\R^d)$,
\begin{equation}
    \label{eq:defdelta}
\delta(\boldx) = \operatorname{dist}(\boldx, \Delta_m(\R^d)) = \left(\sum_{k=0}^m \left| x^{(k)} - \bar{\boldx}\right|^2 \right)^{1/2}
\qquad \text{with } \bar{\boldx} = \frac{x^{(0)} + \cdots + x^{(m)}}{m+1}.
\end{equation}
Since the evaluation functionals $\delta_x$ in Lipschitz-free spaces play no role in the rest of the paper, this clash of notation should not cause any confusion.
Note that $\delta(\boldx)$ is comparable to the diameter $\operatorname{diam}(\boldx) := \max_{k, l} |x^{(k)} - x^{(l)}|$ of the support of the simplex $\llbracket x^{(0)}, \dots, x^{(m)} \rrbracket$.

We then define the map $\Omega \colon (\R^d)^{m+1} \to \bigwedge^m \R^d$,
\begin{equation}
    \label{eq:defOmega}
\Omega(\boldx) = W\left(\bar{\boldx}, \delta(\boldx) \right).
\end{equation}
We claim that $\Omega$ is smooth, including on the diagonal.
Indeed, recall that if $F(x,t)$ is smooth and even in $t$, then the map $(x,y) \mapsto F(x,|y|)$ is smooth.
This follows by induction on the order of differentiation, upon observing that
\[
\frac{\partial}{\partial y_j}F(x,|y|) = y_j G(x,|y|),
\]
where
\[
G(x,t) = \int_0^1 \frac{\partial^2 F}{\partial t^2}(x,st)\,ds
\]
is again smooth and even in $t$ (the derivative identity also holds at $y=0$, since $F(x,t)-F(x,0)=O(t^2)$ as $t\to0$).
Since $\delta(\boldx)$ is the Euclidean norm of the orthogonal projection of $\boldx$ onto the orthogonal complement of the diagonal, the claim follows.
Furthermore, $\Omega \circ \Delta_m = \omega$.
Finally, recalling the definition of $\Sigma$ in~\eqref{eq:def_Sigma}, we define the smooth potential
\begin{equation}
    \label{eq:defPsi0}
\Psi_0(\boldx) = \langle \Sigma(\boldx), \Omega(\boldx) \rangle.
\end{equation}

Compared with the naive potential $\Psi_{\mathrm{naive}}$, we have replaced the average $\overline\omega(\boldx)$ of $\omega$ over the parametrized simplex by its convolution at the barycenter of the simplex, at a scale comparable to its diameter.
The advantage of the convolution is that we can apply Lemma~\ref{lem:estimBMO} to estimate the derivatives of $\Omega$.

The potential $\Psi_0$ has, however, one drawback: the estimate on its derivatives of order $m$ that we shall obtain in Lemma~\ref{lem:58}(B) grows linearly with $\delta(\boldx)$, and therefore does not guarantee that the associated form $\eta_0$ is bounded.
The actual potential $\Psi$ will be obtained by multiplying $\Psi_0$ by a cut-off function of $\delta(\boldx)$.

Before that, we need to estimate the derivatives of $\Psi_0$, and hence those of $\delta$, $\Omega$ and $\Sigma$; this computational task is carried out in the next subsection.

\subsection{Controlling derivatives}
In this subsection, we use the multi-index notation of~\S\ref{subsec:54} for functions of $\boldx \in (\R^d)^{m+1}$; such multi-indices are elements of $\N^{d(m+1)}$, and we write them in boldface, such as $\boldsymbol{p}$ and $\boldsymbol{s}$.

\begin{Lemma}
\label{lem:derivative_delta}
    The function $\delta$ defined in~\eqref{eq:defdelta} is smooth off the diagonal, and for any multi-index $\boldsymbol{s} \in \N^{d(m+1)}$, one has
    \[
    \left|\frac{\partial^{|\boldsymbol{s}|} \delta}{\partial \boldx^{\boldsymbol{s}}}\right| \leq \frac{C}{\delta^{| \boldsymbol{s}| - 1}} \qquad \text{ on } (\R^d)^{m+1} \setminus \Delta_m(\R^d),
    \]
    with a constant $C$ that may depend on $\boldsymbol{s}$, $m$, and $d$.
\end{Lemma}

\begin{proof}
    The case $\boldsymbol{s} = 0$ is obvious.
    The case $|\boldsymbol{s}| = 1$ is easy because $\delta$ is $1$-Lipschitz, being a distance function.
    The rest is proven by induction on $|\boldsymbol{s}|$.
    Suppose $|\boldsymbol{s}| \geq 2$ and that the result holds for any multi-index $\boldsymbol{r}$ such that $|\boldsymbol{r}| < |\boldsymbol{s}|$.

    We differentiate $\delta^2$, using the Leibniz formula
    \[
    \frac{\partial^{|\boldsymbol{s}| }}{\partial \boldx^{\boldsymbol{s}}} (\delta^2) = \sum_{ \boldsymbol{r} \leq \boldsymbol{s}} \binom{\boldsymbol{s}}{\boldsymbol{r}} \frac{\partial^{|\boldsymbol{r}| } \delta}{\partial \boldx^{\boldsymbol{r}}} \frac{\partial^{|\boldsymbol{s}| - |\boldsymbol{r}| } \delta}{\partial \boldx^{\boldsymbol{s} - \boldsymbol{r}}}.
    \]
    Isolating $\partial^{\boldsymbol{s}} \delta$, we obtain
    \[
     \frac{\partial^{|\boldsymbol{s}| } \delta}{\partial \boldx^{\boldsymbol{s}}} = \frac{1}{2 \delta} \left( \frac{\partial^{|\boldsymbol{s}| }}{\partial \boldx^{\boldsymbol{s}}} (\delta^2) - \sum_{ \substack{\boldsymbol{r} \leq \boldsymbol{s} \\ \boldsymbol{r} \not\in \{ 0, \boldsymbol{s} \}}} \binom{\boldsymbol{s}}{\boldsymbol{r}} \frac{\partial^{|\boldsymbol{r}| } \delta}{\partial \boldx^{\boldsymbol{r}}} \frac{\partial^{|\boldsymbol{s}| - |\boldsymbol{r}| } \delta}{\partial \boldx^{\boldsymbol{s} - \boldsymbol{r}}}\right).
    \]
    Because $\delta^2$ is a quadratic form by~\eqref{eq:defdelta}, the derivative $\partial^{\boldsymbol{s}}(\delta^2)$ is zero if $|\boldsymbol{s}| \geq 3$, in which case the induction hypothesis yields
    \[
    \left| \frac{\partial^{|\boldsymbol{s}| } \delta}{\partial \boldx^{\boldsymbol{s}}} \right| \leq \frac{C}{2 \delta} \sum_{ \substack{\boldsymbol{r} \leq \boldsymbol{s} \\ \boldsymbol{r} \not\in \{ 0, \boldsymbol{s} \}}} \frac{1}{\delta^{|\boldsymbol{r}| - 1} \delta^{|\boldsymbol{s}| - |\boldsymbol{r}| - 1}} = \frac{C}{\delta^{|\boldsymbol{s}| - 1}}.
    \]
    The case $|\boldsymbol{s}| = 2$ is treated similarly, upon noticing that $\partial^{\boldsymbol{s}}(\delta^2)$ is constant.
\end{proof}

\Needspace{5\baselineskip}
\begin{Lemma}
    \label{lem:derivative_Omega}
    The following hold.
    \begin{itemize}
        \item[\upshape{(A)}] \emph{First-order derivative of $\Omega$}: let $k \in \{0, \dots, m\}$ and $i \in \{1, \dots, d\}$.
        For all $\boldx \in (\R^d)^{m+1} \setminus \Delta_m(\R^d)$, one has
        \begin{equation}
            \label{eq:56_1}
        \left\| \frac{\partial \Omega}{ \partial x^{(k)}_i}(\boldx) - \frac{1}{m+1} \frac{\partial W}{\partial x_i} \left( \bar{\boldx} , \delta(\boldx)\right) \right\| \leq C \|D \omega\|_{\mathrm{BMO}}
        \end{equation}
        and
        \begin{equation}
            \label{eq:56_2}
        \left\| \frac{\partial \Omega}{ \partial x^{(k)}_i} (\boldx) \right\| \leq C \left( \frac{\| \omega \|_\infty}{\delta(\boldx)} + \|D\omega \|_{\mathrm{BMO}}\right).
        \end{equation}
        \item[\upshape{(B)}] \emph{Higher-order derivatives of $\Omega$}: let $\boldsymbol{s} \in \N^{d(m+1)}$ be a multi-index of weight $|\boldsymbol{s}| \geq 2$.
        One has
        \begin{equation}
            \label{eq:56_new}
        \left\| \frac{\partial^{|\boldsymbol{s}|}\Omega}{\partial \boldx^{\boldsymbol{s}}} (\boldx) \right\| \leq \frac{C \| D\omega\|_{\mathrm{BMO}}}{\delta(\boldx)^{|\boldsymbol{s} |- 1}}
        \end{equation}
        for all $\boldx$ off the diagonal.
        \end{itemize}
\end{Lemma}

\begin{proof}
    (A) Differentiating $\Omega$ yields
    \begin{equation}
        \label{eq:decompdomegadxi}
    \frac{\partial \Omega}{\partial{x^{(k)}_i}} (\boldx) = \frac{1}{m+1}\frac{ \partial W}{\partial x_i} (\bar{\boldx}, \delta(\boldx)) + \frac{\partial W}{\partial \delta} (\bar{\boldx}, \delta(\boldx)) \frac{\partial \delta}{\partial x^{(k)}_i} (\boldx).
    \end{equation}
    By Lemma~\ref{lem:estimBMO} (applied to $(p, q) = (0, 1)$) and Lemma~\ref{lem:derivative_delta}, one estimates
    \begin{equation}
    \label{eq:Wdeltabounded}
    \left\| \frac{\partial W}{\partial \delta} \right\| \leq C \| D\omega \|_{\mathrm{BMO}}, \qquad \left| \frac{\partial \delta}{\partial x^{(k)}_i}\right| \leq C.
    \end{equation}
    Thus the second term in~\eqref{eq:decompdomegadxi} is bounded by $C \| D \omega \|_{\mathrm{BMO}}$.
    This gives~\eqref{eq:56_1}.

    As for the first term, one has, for all $(x, \delta) \in \R^d \times \RZP$,
    \[
    \frac{\partial W}{ \partial x_i}(x, \delta) = \omega * \frac{\partial \rho_\delta}{\partial x_i}(x).
    \]
    Consequently, by the Young inequality,
    \[
    \sup_{x \in \R^d} \left\| \frac{\partial W}{ \partial x_i}(x, \delta) \right\| \leq \| \omega\|_\infty \left\| \frac{\partial \rho_\delta}{\partial x_i} \right\|_{L^1(\R^d)} = \frac{1}{ \delta} \| \omega \|_\infty \left\| \frac{\partial \rho}{\partial x_i} \right\|_{L^1(\R^d)}
    \leq \frac{C}{\delta} \| \omega \|_\infty.
    \]
    Thus we deduce~\eqref{eq:56_2}.

    \medskip
    (B) An induction on $|\boldsymbol{s}|$ proves that $\partial^{\boldsymbol{s}} \Omega$ is a linear combination of terms of the form
    \begin{equation}
       \label{eq:56_term}
    \frac{\partial^p}{\partial x^p} \frac{\partial^q W}{\partial \delta^q } \left( \frac{x^{(0)} + \cdots + x^{(m)}}{m+1} , \delta(\boldx)\right) \prod_{i=1}^q \frac{\partial^{|\boldsymbol{r}_i|} \delta}{\partial \boldx^{\boldsymbol{r}_i}}(\boldx),
    \end{equation}
    where $p \in \N^d$ is a multi-index, $q \in \N$, $\boldsymbol{r}_1, \dots, \boldsymbol{r}_q$ are multi-indices in $\N^{d(m+1)}$ of positive weight such that
    \begin{equation}
        \label{eq:56_indices}
    |p| + \sum_{i=1}^q |\boldsymbol{r}_i| = |\boldsymbol{s}|.
    \end{equation}
    In particular, $(|p|, q) \neq (1, 0)$ when $|\boldsymbol{s}| \geq 2$, so we can apply Lemma~\ref{lem:estimBMO} to estimate
    \[
    \left\|\frac{\partial^p}{\partial x^p} \frac{\partial^q W}{\partial \delta^q } \left( \frac{x^{(0)} + \cdots + x^{(m)}}{m+1} , \delta(\boldx)\right) \right\| \leq C \frac{\| D \omega \|_{\mathrm{BMO}}}{\delta(\boldx)^{|p|+q-1}}.
    \]
    We now control the derivatives of $\delta$ with Lemma~\ref{lem:derivative_delta}, so we can assert that the terms in~\eqref{eq:56_term} have norm bounded by
    \[
    C \frac{\| D \omega\|_{\mathrm{BMO}}}{\delta(\boldx)^{|p|+q-1}} \prod_{i=1}^q \frac{1}{\delta(\boldx)^{|\boldsymbol{r}_i| - 1}} = \frac{C \|D \omega\|_{\mathrm{BMO}}}{\delta(\boldx)^{|\boldsymbol{s}|-1}},
    \]
    where the equality follows from~\eqref{eq:56_indices}.
\end{proof}

\Needspace{5\baselineskip}
\begin{Lemma}
    \label{lem:derivative_Sigma}
    The following hold.
    \begin{itemize}
        \item[\upshape{(A)}] For any multi-index $\boldsymbol{p} \in \N^{d(m+1)}$ and $\boldx \in (\R^d)^{m+1}$, one has
        \begin{equation}
            \label{eq:estimDSigma}
        \left\| \frac{\partial^{|\boldsymbol{p}|}\Sigma}{\partial \boldx^{\boldsymbol{p}}}(\boldx)\right\| \leq C \delta(\boldx)^{m - |\boldsymbol{p}|} \qquad \text{if } |\boldsymbol{p}| \leq m.
        \end{equation}
        On the other hand, $\partial^{\boldsymbol{p}} \Sigma = 0$ if $|\boldsymbol{p}| \geq m+1$.
        \item[\upshape{(B)}] Let $i_0, \dots, i_m \in \{1, \dots, d\}$.
        Denote by $\calD_k$ the partial derivative
        \begin{equation}
            \label{eq:defDk}
        \calD_k = \frac{\partial^m}{\partial x^{(0)}_{i_0} \cdots \partial x^{(k-1)}_{i_{k-1}} \partial x^{(k+1)}_{i_{k+1}} \cdots \partial x^{(m)}_{i_m}},
        \end{equation}
        where the $k$-th block is absent.
        Then
        \[
        \calD_k \Sigma = \frac{(-1)^k}{m!} e_{i_0} \wedge \cdots \wedge e_{i_{k-1}} \wedge e_{i_{k+1}} \wedge \cdots \wedge e_{i_m}
        \]
        on $(\R^d)^{m+1}$.
    \end{itemize}
\end{Lemma}

\begin{proof}
    (A) The formula~\eqref{eq:def_Sigma} makes it clear that $\Sigma$ is a polynomial of degree $m$ in $\boldx$, so $\partial^{\boldsymbol{p}}\Sigma = 0$ whenever $|\boldsymbol{p}| \geq m+1$.

    Let us now treat the case $|\boldsymbol{p}| \leq m$.
    First we observe that the quadratic forms $\delta^2$ and
    \[
    q \colon \boldx \mapsto \sum_{k=1}^m |x^{(k)} - x^{(0)}|^2,
    \]
    both defined on $(\R^d)^{m+1}$, are nonnegative and have the same kernel $\Delta_m(\R^d)$.
    Thus there is a constant $C > 0$ such that
    \[
    \frac{\delta}{C} \leq \sqrt{q} \leq C \delta.
    \]
    This is because $\delta$ and $\sqrt q$ induce equivalent norms on the quotient $(\R^d)^{m+1} / \Delta_m(\R^d)$.

    Applying the Leibniz formula, we obtain
    \[
     \frac{\partial^{|\boldsymbol{p}|}\Sigma}{\partial \boldx^{\boldsymbol{p}}}(\boldx) = \frac{1}{m!} \sum_{\boldsymbol{p}_1 + \cdots + \boldsymbol{p}_m = \boldsymbol{p}} \binom{\boldsymbol{p}}{\boldsymbol{p}_1, \dots, \boldsymbol{p}_m} \bigwedge_{k=1}^m \frac{\partial^{|\boldsymbol{p}_k|}}{\partial \boldx^{\boldsymbol{p}_k}}(x^{(k)} - x^{(0)}).
    \]
    Because each $x^{(k)} - x^{(0)}$ is linear, only the terms for which $|\boldsymbol{p}_k| \leq 1$ for all $1 \leq k \leq m$ remain.
    If $|\boldsymbol{p}_k| = 0$, then
    \[
    \left|\frac{\partial^{|\boldsymbol{p}_k|}}{\partial \boldx^{\boldsymbol{p}_k}}(x^{(k)} - x^{(0)})\right| = \left| x^{(k)} - x^{(0)} \right| \leq \sqrt{q(\boldx)} \leq C \delta(\boldx)
    \]
    whereas $\frac{\partial^{|\boldsymbol{p}_k|}}{\partial \boldx^{\boldsymbol{p}_k}}(x^{(k)} - x^{(0)})$ is constant if $\boldsymbol{p}_k$ has weight~$1$.
    Since there are exactly $m - |\boldsymbol{p}|$ indices $k$ such that $\boldsymbol{p}_k = 0$, and $|\boldsymbol{p}|$ many indices $k$ such that $|\boldsymbol{p}_k| = 1$, this gives the estimate~\eqref{eq:estimDSigma}.

    \medskip
    (B) By expanding the exterior products in~\eqref{eq:def_Sigma}, one finds
    \begin{multline}
    \label{eq:Sigma_expanded}
    \Sigma(\boldx) = \frac{1}{m!} \Big( x^{(1)} \wedge \cdots \wedge x^{(m)}  \\- \sum_{k=1}^m x^{(1)} \wedge \cdots \wedge x^{(k-1)} \wedge x^{(0)} \wedge x^{(k+1)} \wedge \cdots \wedge x^{(m)} \Big).
    \end{multline}
    First we treat the case $k = 0$ by differentiating the first term in~\eqref{eq:Sigma_expanded}:
    \[
    \calD_0 \Sigma = \frac{1}{m!} e_{i_1} \wedge \cdots \wedge e_{i_m}.
    \]
    If $k \geq 1$, we differentiate the $k$-th term in~\eqref{eq:Sigma_expanded} to obtain
    \begin{align*}
    \calD_k \Sigma & = - \frac{1}{m!} e_{i_1} \wedge \cdots \wedge e_{i_{k-1}} \wedge e_{i_0} \wedge e_{i_{k+1}} \wedge \cdots \wedge e_{i_m}\\
    & = \frac{(-1)^k}{m!} e_{i_0} \wedge \cdots \wedge e_{i_{k-1}} \wedge e_{i_{k+1}} \wedge \cdots \wedge e_{i_m}. \qedhere
    \end{align*}
\end{proof}

We now proceed to compute the coefficients of the smooth differential $m$-form $\eta_0$ on $(\R^d)^{m+1}$ associated with $\Psi_0$:
\[
\eta_0 (\boldx) = \sum_{1 \leq i_1, \dots , i_m \leq d} \frac{\partial^m \Psi_0}{\partial x^{(1)}_{i_1} \cdots \partial x^{(m)}_{i_m}} (\boldx) \, dx^{(1)}_{i_1} \wedge \cdots \wedge dx^{(m)}_{i_m}
\]
and those of $d \eta_0$.

\begin{Lemma}
\label{lem:58}
Let $i_1, \dots, i_m \in \{1, \dots, d\}$.
    \begin{itemize}
        \item[\upshape{(A)}] For all $x \in \R^d$, one has
        \[
        \frac{\partial^m \Psi_0}{\partial x^{(1)}_{i_1} \cdots \partial x^{(m)}_{i_m}} (\Delta_m(x)) = \frac{1}{m!}\omega_{i_1, \dots, i_m} (x)
        \]
        \item[\upshape{(B)}] Let $\boldsymbol{p} \in \N^{d(m+1)}$ be a multi-index of weight $|\boldsymbol{p}| \leq m$ and $\boldx \in (\R^d)^{m+1} \setminus \Delta_m(\R^d)$.
        One has
        \begin{equation}
            \label{eq:58B}
            \left|\frac{\partial^{|\boldsymbol{p}|} \Psi_0}{\partial \boldx^{\boldsymbol{p}}} (\boldx) \right| \leq C \left( \delta(\boldx)^{m - |\boldsymbol{p}|} \| \omega \|_\infty + \delta(\boldx)^{m+1 - |\boldsymbol{p}|} \| D\omega\|_{\mathrm{BMO}} \right).
        \end{equation}
        \item[\upshape{(C)}] Let $i_0 \in \{1, \dots, d\}$.
        \[
        \left\|\frac{\partial^{m+1} \Psi_0}{\partial x^{(0)}_{i_0} \cdots \partial x^{(m)}_{i_m}} \right\|_\infty \leq C \left( \| d \omega \|_\infty + \| D \omega \|_{\mathrm{BMO}} \right).
        \]
    \end{itemize}
\end{Lemma}

\begin{proof}
    (A) This follows from identity~\eqref{eq:potential_diagonal}, since $\Psi_0 = \langle \Sigma, \Omega \rangle$ and $\Omega \circ \Delta_m = \omega$.
    \medskip

    (B) The Leibniz formula readily gives
    \begin{equation}
        \label{eq:58_leibniz}
    \frac{\partial^{|\boldsymbol{p}|}\Psi_0}{\partial \boldx^{\boldsymbol{p}}} = \sum_{\boldsymbol{s} \leq \boldsymbol{p}} \binom{\boldsymbol{p}}{\boldsymbol{s}} \left\langle \frac{\partial^{|\boldsymbol{p}| - |\boldsymbol{s}|}\Sigma}{\partial \boldx^{\boldsymbol{p}- \boldsymbol{s}}}, \frac{\partial^{|\boldsymbol{s}|}\Omega}{\partial \boldx^{\boldsymbol{s}}}\right\rangle
    \end{equation}
    for a multi-index $\boldsymbol{p} \in \N^{d(m+1)}$.
    First, inequalities~\eqref{eq:56_2} and~\eqref{eq:56_new} from Lemma~\ref{lem:derivative_Omega} give
    \begin{equation}\label{eq:forgotten}
    \left\| \frac{\partial^{|\boldsymbol{s}|} \Omega}{\partial \boldx^{\boldsymbol{s}}} (\boldx)\right\| \leq C \left( \frac{\| \omega \|_\infty}{ \delta(\boldx)^{|\boldsymbol{s}|}} + \frac{\| D \omega \|_{\mathrm{BMO}}}{\delta(\boldx)^{|\boldsymbol{s}|-1}} \right)
    \end{equation}
    whenever $\boldsymbol{s} \neq 0$.
    The inequality~\eqref{eq:forgotten} is also valid whenever $\boldsymbol{s} = 0$, as $\|\Omega\|_\infty \leq \| \omega\|_\infty$.
    On the other hand, by~\eqref{eq:estimDSigma}, since $|\boldsymbol{p}-\boldsymbol{s}| \leq m$, we have
    \[
    \left\| \frac{\partial^{|\boldsymbol{p}|-|\boldsymbol{s}|} \Sigma}{\partial \boldx^{\boldsymbol{p} - \boldsymbol{s}}} (\boldx)\right\| \leq C \delta(\boldx)^{m - |\boldsymbol{p}| + |\boldsymbol{s}|}.
    \]
    Together with~\eqref{eq:58_leibniz}, this gives~\eqref{eq:58B}.

    \medskip
    (C) Fix a point $\boldsymbol{a}$ off the diagonal, and abbreviate $b = \bar{\boldsymbol{a}}$ and $t = \delta(\boldsymbol{a})$.
    Consider the affine differential $m$-form on $\R^d$ given by
    \[
    P(x) = W(b,t) + \sum_{i=1}^d (x_i-b_i)\frac{\partial W}{\partial x_i}(b,t).
    \]
    We decompose the potential $\Psi_0 = \Phi + \calR$, where
    \[
    \Phi(\boldx) = \langle \Sigma(\boldx), P(\bar{\boldx}) \rangle, \qquad \calR(\boldx) = \langle \Sigma(\boldx), G(\boldx) \rangle,
    \]
    and $G(\boldx) = \Omega(\boldx) - P(\bar{\boldx})$.
    The potentially uncontrolled first-order spatial derivatives of $W$ are now entirely contained in $\Phi$.

    We first estimate the derivatives of $\calR$ at $\boldsymbol{a}$.
    One has $G(\boldsymbol{a}) = 0$, and Lemma~\ref{lem:derivative_Omega}(A) yields
    \[
    \left\| \frac{\partial G}{\partial x_i^{(k)}}(\boldsymbol{a}) \right\| \leq C \|D\omega\|_{\mathrm{BMO}}.
    \]
    Since $P$ is affine and the barycenter is linear, Lemma~\ref{lem:derivative_Omega}(B) gives, more generally,
    \[
    \left\| \frac{\partial^{|\boldsymbol{s}|}G}{\partial \boldx^{\boldsymbol{s}}}(\boldsymbol{a}) \right\| \leq C \delta(\boldsymbol{a})^{1-|\boldsymbol{s}|} \|D\omega\|_{\mathrm{BMO}}
    \]
    whenever $|\boldsymbol{s}| \geq 1$.
    Combining this with Lemma~\ref{lem:derivative_Sigma}(A) and the Leibniz formula, in which the derivatives of $\Sigma$ of order $m+1-|\boldsymbol{s}|$ are bounded by $C \delta(\boldsymbol{a})^{|\boldsymbol{s}|-1}$ for $|\boldsymbol{s}|\geq1$, we obtain
    \[
    \left|\frac{\partial^{m+1}\calR}{\partial x^{(0)}_{i_0} \cdots \partial x^{(m)}_{i_m}}(\boldsymbol{a})\right| \leq C \|D\omega\|_{\mathrm{BMO}}.
    \]

    We now turn to $\Phi$.
    The function $\Phi$ is a polynomial of degree at most $m+1$, and is alternating with respect to permutations of the vertices, because $\Sigma$ is alternating and the barycenter is symmetric.
    Consequently, the coefficients
    \[
    c_{i_0,\dots,i_m} = \frac{\partial^{m+1}\Phi}{\partial x^{(0)}_{i_0} \cdots \partial x^{(m)}_{i_m}}
    \]
    are constant and alternating in their indices.
    Denote by $\eta_\Phi$ the differential form associated with $\Phi$.
    Using the classical pullback, by~\eqref{eq:potential_diagonal} applied to the covector field $\boldx \mapsto P(\bar{\boldx})$, we have $\Delta_m^\# \eta_\Phi = P$.
    Since the exterior derivative commutes with the classical pullback,
    \[
    dP = \Delta_m^\# d\eta_\Phi = \sum_{1 \leq i_0, \dots, i_m \leq d} c_{i_0,\dots,i_m}\, dx_{i_0} \wedge \cdots \wedge dx_{i_m}.
    \]
    As the coefficients are alternating, this means precisely that
    \[
    c_{i_0,\dots,i_m} = \frac{1}{(m+1)!}(dP)_{i_0,\dots,i_m}.
    \]
    But $dP = ((d\omega)*\rho_t)(b)$, viewed as a constant differential form, so that $|c_{i_0,\dots,i_m}| \leq C \|d\omega\|_\infty$.
    Together with the estimate for $\calR$, this yields the desired bound at $\boldsymbol{a}$, and hence on the entire product space by smoothness of $\Psi_0$.
\end{proof}

\subsection{Final arguments}\label{subsec:final}

The differential form $\eta_0$ of type $(0, 1, \dots, 1)$ induced by the potential $\Psi_0$ is not necessarily flat.
As explained in~\S\ref{subsec:construction}, we multiply $\Psi_0$ by a cut-off function.
We henceforth assume that $\omega \neq 0$ (otherwise we simply take $\eta=0$).
To this end, we introduce the length scale
\[
L_0 = \frac{\| \omega \|_\infty}{\| D \omega \|_{\mathrm{BMO}} + \| d \omega \|_\infty}.
\]
This length scale is positive and finite, since $\omega$ is nonzero, smooth and compactly supported, and $\|D\omega\|_{\mathrm{BMO}}=0$ would imply that all its first-order partial derivatives are constant, hence zero.
We define the potential $\Psi \in C^\infty((\R^d)^{m+1})$ by
\begin{equation}
    \label{eq:defPsi}
\Psi(\boldx) = \chi(\delta(\boldx) / L_0) \Psi_0(\boldx)
\end{equation}
for all $\boldx \in (\R^d)^{m+1}$, where
\begin{equation}
\label{eq:def_chi}
\chi \in C^\infty(\mathopen{[}0, \infty\mathclose{)}), \quad \chi(t) = 1 \text{ for }t \leq 1 \text{ and }\chi(t) = 0\text{ for }t \geq 2.
\end{equation}
The potential $\Psi$ is smooth on the entire product space, since $\Psi_0$ is smooth and the cut-off function is constant in a neighborhood of the diagonal.
We define the smooth form $\eta$ of type $(0, 1, \dots, 1)$ on $(\R^d)^{m+1}$ by
\begin{equation}
    \label{eq:defeta}
\eta (\boldx) = \sum_{1 \leq i_1, \dots , i_m \leq d} \frac{\partial^m \Psi}{\partial x^{(1)}_{i_1} \cdots \partial x^{(m)}_{i_m}} (\boldx) \, dx^{(1)}_{i_1} \wedge \cdots \wedge dx^{(m)}_{i_m}.
\end{equation}
In the next lemma, we show that $\eta$ is indeed a flat form on $(\R^d)^{m+1}$, and hence belongs to $\bH^{m,d}$.
\begin{Lemma}
\label{lem:eta_is_flat}
    One has
    \[
    \| \eta \|_\infty \leq C \| \omega \|_\infty, \qquad
    \| d\eta \|_\infty \leq C \left( \|d\omega\|_\infty + \| D \omega \|_{\mathrm{BMO}} \right).
    \]
\end{Lemma}

\begin{proof}
    Let $\boldsymbol{p} \in \N^{d(m+1)}$ be a multi-index corresponding to the partial differentiation operator $\partial^m_{x^{(1)}_{i_1}, \dots, x^{(m)}_{i_m}}$.
    By the Leibniz formula,
    \[
    \frac{\partial^m \Psi}{\partial x^{(1)}_{i_1} \cdots \partial x^{(m)}_{i_m}}(\boldx) = \sum_{\boldsymbol{s} \leq \boldsymbol{p}} \binom{\boldsymbol{p}}{\boldsymbol{s}}\frac{\partial^{|\boldsymbol{s}|} \Psi_0}{\partial \boldx^{\boldsymbol{s}}} (\boldx)  \frac{\partial^{m - |\boldsymbol{s}|}}{\partial \boldx^{\boldsymbol{p} - \boldsymbol{s}}} \left( \chi \left( \frac{ \delta(\boldx)}{L_0} \right)\right),
    \]
    with
    \[
    \left| \frac{\partial^{m - |\boldsymbol{s}|}}{\partial \boldx^{\boldsymbol{p} - \boldsymbol{s}}} \left( \chi \left( \frac{ \delta(\boldx)}{L_0} \right)\right) \right|     = \left| \frac{\partial^{m - |\boldsymbol{s}|}}{\partial \boldx^{\boldsymbol{p} - \boldsymbol{s}}} \left( \chi \circ \delta \left( \frac{\boldx}{L_0} \right) \right)\right| \leq \frac{C}{L_0^{m - |\boldsymbol{s}|}}.
    \]
    From~\eqref{eq:58B} and the smoothness of $\Psi_0$, we obtain
    \[
    \left|
    \frac{\partial^{|\boldsymbol{s}|} \Psi_0}{\partial \boldx^{\boldsymbol{s}}} (\boldx) \right| \leq C \left( L_0^{m - |\boldsymbol{s}|} \| \omega\|_\infty + L_0^{m+1 - |\boldsymbol{s}|} \| D \omega \|_{\mathrm{BMO}} \right)
    \]
    on the set $\{ \boldx : \delta(\boldx) \leq 2L_0\}$ where $\Psi$ is supported.

    Putting everything together, we have
    \[
    \left|
    \frac{\partial^m \Psi}{\partial x^{(1)}_{i_1} \cdots \partial x^{(m)}_{i_m}}(\boldx) \right| \leq C \left( \| \omega \|_\infty + L_0 \| D\omega \|_{\mathrm{BMO}} \right) \leq C \| \omega \|_\infty,
    \]
    where the last inequality is a consequence of the definition of $L_0$.

    We turn to the inequality on $\|d \eta\|_\infty$.
    Let us recall that the components of $d\eta$ have the form $\partial^{m+1}_{x^{(0)}_{i_0}, \dots, x^{(m)}_{i_m}} \Psi$.
    We now denote by $\boldsymbol{p}$ the multi-index in $\N^{d(m+1)}$ that corresponds to this differential operator.
    Using the Leibniz formula again,
    \[
    \frac{\partial^{m+1} \Psi}{\partial x^{(0)}_{i_0} \cdots \partial x^{(m)}_{i_m}} = \frac{\partial^{m+1} \Psi_0}{\partial x^{(0)}_{i_0} \cdots \partial x^{(m)}_{i_m}} \chi(\delta(\boldx)/L_0) + \sum_{ \substack{\boldsymbol{s} \leq \boldsymbol{p} \\ \boldsymbol{s} \neq \boldsymbol{p}}} \binom{\boldsymbol{p}}{\boldsymbol{s}}
    \frac{\partial^{|\boldsymbol{s}|} \Psi_0}{\partial \boldx^{\boldsymbol{s}}} (\boldx)  \frac{\partial^{m+1 - |\boldsymbol{s}|}}{\partial \boldx^{\boldsymbol{p} - \boldsymbol{s}}} \left( \chi \left( \frac{ \delta(\boldx)}{L_0} \right)\right).
    \]
    We use Lemma~\ref{lem:58}(C) to control the first term
    \[
    \left| \frac{\partial^{m+1} \Psi_0}{\partial x^{(0)}_{i_0} \cdots \partial x^{(m)}_{i_m}} \chi(\delta(\boldx)/L_0) \right| \leq C \left( \| d \omega \|_\infty + \| D \omega \|_{\mathrm{BMO}} \right).
    \]
    Arguing as in the first part of the proof, one shows that each term in the second sum is bounded by
    \begin{align*}
    \left|
        \frac{\partial^{|\boldsymbol{s}|} \Psi_0}{\partial \boldx^{\boldsymbol{s}}} (\boldx)  \frac{\partial^{m+1 - |\boldsymbol{s}|}}{\partial \boldx^{\boldsymbol{p} - \boldsymbol{s}}} \left( \chi \left( \frac{ \delta(\boldx)}{L_0} \right)\right) \right| & \leq C \left( L_0^{m - |\boldsymbol{s}|} \| \omega \|_\infty + L_0^{m+1 - |\boldsymbol{s}|} \|D \omega\|_{\mathrm{BMO}}\right) \frac{1}{L_0^{m+1 - |\boldsymbol{s}|}}\\
        & \leq C \left( \frac{\| \omega\|_\infty}{L_0} + \| D \omega\|_{\mathrm{BMO}} \right)\\
        & \leq C \left( \|d\omega\|_\infty + \| D \omega \|_{\mathrm{BMO}} \right).
    \end{align*}
    This concludes the proof.
    \end{proof}

\begin{proof}[Proof of Theorem~\ref{thm:DeltaSharpSurjective}]
    We now return to the proof of $(\calH_m)$, which we argue by induction on $m$.
    Let $1 \leq m \leq d$ and suppose $(\calH_{m-1})$.
    Let $\omega \in C^\infty_c(\R^d; \bigwedge^m \R^d)$, and consider the decomposition $\omega = \alpha + \beta$ given by Lemma~\ref{lem:52}.
    Since $\alpha$ is closed, Lemma~\ref{lem:51} provides $\eta_\alpha \in \bH^{m,d}$ such that
\[
    \Delta_m^\# \eta_\alpha = \alpha, \qquad d\eta_\alpha = 0, \qquad
    \| \eta_\alpha \|_\infty \leq C \| \alpha \|_\infty .
\]
Thus $\|\eta_\alpha\|_\infty \leq C \| \omega \|_\infty$ by Lemma~\ref{lem:52}(C).
If $\beta=0$, we simply take $\eta_\beta=0$.
Suppose now that $\beta\neq 0$; since $\beta$ is smooth and compactly supported, we can repeat the construction of $W$ (see~\eqref{eq:defW}), $\Omega$ (see~\eqref{eq:defOmega}), $\Psi_0$ (see~\eqref{eq:defPsi0}), $\Psi$ (see~\eqref{eq:defPsi}) and $\eta$ (see~\eqref{eq:defeta}) with $\omega$ replaced by $\beta$.
We denote the resulting form by $\eta_\beta$, and we write $\Psi_\beta$ and $\Psi_{0, \beta}$ instead of $\Psi$ and $\Psi_0$.

By Lemma~\ref{lem:eta_is_flat}, $\eta_\beta$ is a flat form on $(\R^d)^{m+1}$ and one has moreover $\| \eta_\beta \|_\infty \leq C \| \beta \|_\infty$ and $\| d \eta_\beta \|_\infty \leq C (\| D\beta\|_{\mathrm{BMO}} + \| d \beta \|_\infty)$.
By Lemma~\ref{lem:52}(B)(C)(D), this implies that
\[
\| \eta_\beta \|_\infty \leq C \| \omega \|_\infty,\qquad \| d \eta_\beta \|_\infty \leq C \| d \omega \|_\infty.
\]
Moreover, $\eta_\beta$ is of type $(0, 1, \dots, 1)$ and $d\eta_\beta$ is of type $(1, \dots, 1)$, so that $\eta_\beta \in \bH^{m,d}$.
Furthermore, the potentials $\Psi_\beta$ and $\Psi_{0, \beta}$ coincide on a neighborhood of the diagonal $\Delta_m(\R^d)$.
By Lemma~\ref{lem:58}(A), and since the pullback of a smooth flat form agrees with the classical pullback, one has
\[
\Delta_m^\# \eta_\beta = \frac{1}{m!} \sum_{1 \leq i_1, \dots, i_m \leq d} \beta_{i_1, \dots, i_m} dx_{i_1} \wedge \cdots \wedge dx_{i_m} = \beta.
\]
The same conclusions hold trivially when $\beta=0$.
This shows that $\eta := \eta_\alpha + \eta_\beta$ is a solution satisfying~\eqref{eq:bounds}.

Now, suppose that $\omega \in \bF^m(\R^d)$ is not necessarily smooth and compactly supported.
By Lemma~\ref{lem:approxFlat}, there is a sequence $(\omega_n)$ in $C^\infty_c(\R^d; \bigwedge^m \R^d)$ such that $\omega_n \wstarto \omega$ and
\[
\| \omega_n \|_\infty \to \|\omega\|_\infty, \qquad
\| d \omega_n \|_\infty \to \| d \omega \|_\infty
\]
as $n \to \infty$.
By the previous discussion, we can find $\eta_n \in \bH^{m, d}$ for each $n$ such that
\[
\Delta_m^\# \eta_n = \omega_n, \qquad \| \eta_n \|_\infty \leq C \| \omega_n \|_\infty, \qquad \| d \eta_n \|_\infty \leq C \|d \omega_n \|_\infty.
\]
Thus the sequence $(\eta_n)$ is bounded in $\bF^m( (\R^d)^{m+1})$.
By the Banach--Alaoglu theorem and the separability of $\bF_m((\R^d)^{m+1})$ (Theorem~\ref{thm:flat-chains-representation}), there is a subsequence, still denoted $(\eta_n)$, that converges weak* to some $\eta \in \bF^{m}((\R^d)^{m+1})$.
The weak* limit $\eta$ is in $\bH^{m, d}$ by Lemma~\ref{lem:weak*closed}.
Moreover, by lower semicontinuity,
\[
\| \eta \|_\infty \leq \liminf_{n \to \infty} \| \eta_n \|_\infty \leq C \lim_{n \to \infty} \| \omega_n \|_\infty \leq C \| \omega \|_\infty
\]
and likewise $\| d \eta \|_\infty \leq C \| d \omega \|_\infty$.
Finally the weak* continuity of $\Delta_m^\#$ implies that $\Delta_m^\# \eta = \omega$.
Thus ($\calH_m$) is established.
Since $(\calH_m)$ holds for every $m$, the operator $\Delta_m^\#$ is onto, which proves Theorem~\ref{thm:DeltaSharpSurjective}.
\end{proof}

\section{Rectifiable and integral currents}
\label{sec:rectifiable}
We have established that, in Euclidean space, nuclearity characterizes flat chains among metric currents.
In this last section, we observe that strengthening the continuity axiom of Ambrosio and Kirchheim by requiring nuclearity does not affect the classes of rectifiable and integral currents in arbitrary complete separable metric spaces.

\subsection{Nuclearity of rectifiable currents}
We first recall a connection between linear extension operators for Lipschitz functions and operators between Lipschitz-free spaces.
Such extension operators play an important role in the study of the approximation property of Lipschitz-free spaces; see Godefroy~\cite{Godefroy2015extensions}.

Let $A$ be a nonempty compact subset of $\R^m$.
Upon translating $A$, we may assume that it contains the origin, which we take as its base point.
The classical Whitney extension construction provides continuous linear extension operators
\[
\begin{aligned}
E_b&\colon\rmLipb(A)\to\rmLipb(\R^m),\\
E_0&\colon\rmLip_0(A)\to\rmLip_0(\R^m),
\end{aligned}
\]
whose norms are bounded by a constant depending only on $m$.
Indeed, in Whitney's construction, the value of the extension at a point of the complement of $A$ is a finite convex combination of values of the original function at points of $A$.
In addition to providing the required supremum norm estimate for bounded functions, this observation shows that both extension operators are weak* continuous: composing an evaluation functional with either extension operator yields a finite linear combination of evaluation functionals, and the linear spans of the latter are dense in the respective preduals.
Consequently, they are the adjoints of continuous linear operators
\[
\begin{aligned}
P_b&\colon\calFb(\R^m)\to\calFb(A),\\
P&\colon\calF(\R^m)\to\calF(A),
\end{aligned}
\]
respectively.
Letting $\iota\colon A\hookrightarrow\R^m$ denote the inclusion map, we have
\[
P_b\circ\calFb(\iota)=\operatorname{id}_{\calFb(A)},\qquad P\circ\calF(\iota)=\operatorname{id}_{\calF(A)}.
\]
In other words, the linear extension operators provide projections, through the canonical embeddings, onto the corresponding Lipschitz-free spaces of $A$.

\begin{Proposition}
\label{prop:rectifiable-nuclear}
    There exists a constant $c(m)$, depending only on $m$, such that, whenever $X$ is a complete separable metric space and $T$ is a rectifiable metric $m$-current in the sense of Ambrosio and Kirchheim, $T$ is nuclear and
    \begin{equation}
    \label{eq:rectifiable-nuclear-mass}
    \calFnucl(T)\leq c(m)\calM(T).
    \end{equation}
\end{Proposition}
\begin{proof}
    The assertion is immediate when $m=0$, since every metric zero-current is nuclear and $\calFnucl(T)\leq\calM(T)$.
    We henceforth assume that $m\geq1$.

    \noindent (A) We first consider the case where $X$ is a compact subset $A$ of $\R^m$.
    Let $T\in\calM_m(A)$ and denote by $\iota$ the inclusion of $A$ into $\R^m$.
    By Theorems~\ref{thm:FCC-top} and~\ref{thm:main}, the metric current $\iota_\#T$ is nuclear, and
    \begin{align*}
    \calFnucl(\iota_\#T)&\leq c(m)\bF(C_m(\iota_\#T))\\
    &\leq c(m)\bM(C_m(\iota_\#T))\\
    &\leq c(m)\calM(T).
    \end{align*}
    Here we used the boundedness of $\Upsilon_m$, the inequality between flat norm and mass, and Proposition~\ref{prop:comparison}(C).
    We claim that $T$ itself is nuclear.
    Indeed, denoting by $E_b,E_0,P_b,P$ the operators considered above, we have
    \[
    T(f,\pi_1,\dots,\pi_m)=(\iota_\#T)(E_bf,E_0\pi_1,\dots,E_0\pi_m)
    \]
    for all $f\in\rmLipb(A)$ and $\pi_1,\dots,\pi_m\in\rmLip_0(A)$.
    Consequently, if $u\in\calFb(\R^m)\hat\otimes_\pi\calF(\R^m)^{\hat\otimes_\pi m}$ is a representative of $\iota_\#T$, then
    \[
    (P_b\otimes_\pi P\otimes_\pi\cdots\otimes_\pi P)(u)
    \]
    is a representative of $T$.
    Taking the infimum over all such representatives $u$, we obtain
    \[
    \calFnucl(T)\leq\|P_b\|\,\|P\|^m\calFnucl(\iota_\#T)\leq c(m)\calM(T).
    \]

    \noindent (B) In the general case, we rely on the parametric representation of rectifiable currents of Ambrosio and Kirchheim~\cite[Theorem~4.5]{AmbrosioKirchheim2000}.
    Furthermore, by Kirchheim's decomposition theorem~\cite[Lemma~4]{Kirchheim1994}, followed by a linear change of coordinates in each parameter space, we may assume that the Lipschitz constants of the parametrizations and their inverses are bounded by a dimensional constant (using the uniform equivalence, up to linear isomorphisms, of $m$-dimensional norms).
    Thus there exist compact subsets $A_j\subseteq\R^m$, bi-Lipschitz maps $\varphi_j\colon A_j\to X$, and metric currents $T_j\in\calM_m(A_j)$ such that
    \[
    T=\sum_{j=1}^\infty(\varphi_j)_\#T_j,\qquad\calM(T)=\sum_{j=1}^\infty\calM((\varphi_j)_\#T_j),
    \]
    and
    \[
    \max\{\rmLip\varphi_j,\rmLip\varphi_j^{-1}\}\leq c(m).
    \]
    It follows from (A) and Proposition~\ref{prop:pushforward-nuclear} that
    \begin{align*}
    \calFnucl((\varphi_j)_\#T_j)&\leq c(m)\calFnucl(T_j)\\
    &\leq c(m)\calM(T_j)\\
    &\leq c(m)\calM((\varphi_j)_\#T_j).
    \end{align*}
    Consequently, the series defining $T$ converges in the nuclear norm, by the completeness of $\calDnucl_m(X)$ and~\eqref{eq:injective-nuclear-norm}.
    This proves the assertion.
\end{proof}

\subsection{Boundary rectifiability and the Plateau problem}
\label{subsec:integral-currents}
We adopt the definitions of rectifiable, integer rectifiable and integral currents of Ambrosio and Kirchheim.
We denote by $\calI_m(X)$ the group of integral metric $m$-currents.
Proposition~\ref{prop:rectifiable-nuclear} shows that these classes of currents are unchanged when we replace the continuity axiom of Ambrosio and Kirchheim by the nuclearity axiom.
In particular, their boundary rectifiability theorem~\cite[Theorem~8.6]{AmbrosioKirchheim2000} and closure theorem~\cite[Theorem~8.5]{AmbrosioKirchheim2000} apply without modification.
Together with their compactness theorem~\cite[Theorem~5.2]{AmbrosioKirchheim2000}, they imply that any sequence of integral nuclear currents with bounded normal masses, whose mass measures and boundary mass measures are uniformly tight, has a subsequence converging on all test tuples to an integral nuclear current.

Likewise, their existence results for the generalized Plateau problem in compact metric spaces and certain dual Banach spaces~\cite[\S~10]{AmbrosioKirchheim2000}, and the subsequent generalizations by Ambrosio and Schmidt~\cite[Theorems~1.1 and~1.3]{AmbrosioSchmidt2013} and Wenger~\cite[Theorems~1.1 and~1.3]{Wenger2014}, hold in the class of integral nuclear currents, under their respective hypotheses.
Indeed, both the admissible currents and the minimizers in these problems are integral currents and hence nuclear, by Proposition~\ref{prop:rectifiable-nuclear}.
The minimization problems themselves are therefore unchanged.

The compactness results in dual Banach spaces of Ambrosio and Schmidt~\cite[Theorem~1.4]{AmbrosioSchmidt2013} (combined with the closure theorem of Ambrosio and Kirchheim) and Wenger~\cite[Theorem~1.2]{Wenger2014} also apply to integral nuclear currents.
Here convergence is understood in the sense of those authors, namely convergence on tuples of Lipschitz functions which are weak* continuous with respect to the dual Banach space structure of the ambient space.
All these assertions are understood within the setting of complete separable metric spaces considered in this paper.

\subsection{Compactness in the nuclear norm}
\label{subsec:nuclear-compactness}
The estimate~\eqref{eq:rectifiable-nuclear-mass} also has a consequence for the convergence of integral currents in the nuclear norm.
Recall that the integral flat norm of $T\in\calI_m(X)$ is defined by
\begin{multline*}
\calF_{\Z}(T):=\inf\{\calM(R)+\calM(S): T=R+\partial S,\\
R\in\calI_m(X),\ S\in\calI_{m+1}(X)\}.
\end{multline*}

\begin{Corollary}
\label{cor:integral-flat-nuclear}
    There exists a dimensional constant $c(m)$ such that, for every complete separable metric space $X$ and every $T\in\calI_m(X)$,
    \begin{equation}
    \label{eq:integral-flat-nuclear}
    \calFnucl(T)\leq c(m)\calF_{\Z}(T).
    \end{equation}
\end{Corollary}
\begin{proof}
    Whenever $T=R+\partial S$ is a decomposition as above, Proposition~\ref{prop:rectifiable-nuclear} and the contractivity of the boundary operator for the nuclear norm yield
    \begin{align*}
    \calFnucl(T)&\leq\calFnucl(R)+\calFnucl(S)\\
    &\leq c(m)(\calM(R)+\calM(S)),
    \end{align*}
    where we choose the constant $c(m)$ to accommodate the estimates in both degrees $m$ and $m+1$.
    Taking the infimum over all such decompositions gives~\eqref{eq:integral-flat-nuclear}.
\end{proof}

As an immediate consequence of this estimate and of Wenger's compactness theorem~\cite[Theorem~1.2]{Wenger2011}, we obtain the following.

\begin{Corollary}
\label{cor:nuclear-compactness}
    Let $m\geq1$, let $(X_j)$ be a sequence of complete separable metric spaces, and let $T_j\in\calI_m(X_j)$ be such that
    \[
    \sup_j\calN(T_j)<\infty,\qquad\sup_j\operatorname{diam}(\rmspt T_j)<\infty.
    \]
    Then there exist a subsequence $(T_{j_k})$, a complete separable metric space $Z$, isometric embeddings $\varphi_k\colon X_{j_k}\to Z$, and an integral current $T\in\calI_m(Z)$ such that
    \[
    \lim_{k\to\infty}\calFnucl((\varphi_k)_\#T_{j_k}-T)=0.
    \]
\end{Corollary}
\begin{proof}
    By Wenger's theorem, we can find such a subsequence, a complete metric space $Z$, isometric embeddings $\varphi_k$ and an integral current $T\in\calI_m(Z)$ such that
    \[
    \lim_{k\to\infty}\calF_{\Z}((\varphi_k)_\#T_{j_k}-T)=0.
    \]
    We may assume that $Z$ is separable, upon replacing it with the closure of the union of the images of the $X_{j_k}$, the support of $T$, and the supports of a countable family of integral currents realizing, up to arbitrarily small errors, the preceding flat norm estimates.
    The conclusion now follows from Corollary~\ref{cor:integral-flat-nuclear}.
\end{proof}

Thus, in addition to recovering the classical flat chains in Euclidean space, the nuclearity axiom preserves the classes of rectifiable and integral currents in metric spaces and provides a Banach space topology in which a version of Wenger's compactness theorem holds.

\appendix

\section{Table of notation}
\label{appendix:a}

The following table lists the main notation used in the paper, grouped by the section in which it is introduced.
Notation used only within a single proof is omitted.

\begin{longtable}{@{}>{\raggedright\arraybackslash}p{.24\textwidth}%
                   >{\raggedright\arraybackslash}p{.56\textwidth}%
                   >{\raggedright\arraybackslash}p{.14\textwidth}@{}}
\toprule
Notation & Meaning & Ref. \\
\midrule
\endfirsthead
\toprule
Notation & Meaning & Ref. \\
\midrule
\endhead
\endfoot
\bottomrule
\endlastfoot
%
\multicolumn{3}{@{}l}{\itshape General conventions} \\[2pt]
$\calL^d$ & Lebesgue outer measure on $\R^d$ & \S\ref{subsec:notation} \\
$|\cdot|$ & Euclidean norm on $\R^d$ & \S\ref{subsec:notation} \\
$B(x,r)$ & Closed ball with center $x$ and radius $r$ in a metric space & \S\ref{subsec:notation} \\
$\alpha(d)$ & Lebesgue measure of the unit ball in $\R^d$ & \S\ref{subsec:notation} \\
$\langle \cdot, \cdot \rangle$ & Duality bracket; the dual space is placed in second position & \S\ref{subsec:notation} \\
$\rho$, $\rho_\varepsilon$ & Fixed radial mollifier on $\R^d$, supported in $B(0,1)$, and its rescaling $\rho_\varepsilon(x) = \varepsilon^{-d}\rho(x/\varepsilon)$ & \S\ref{subsec:notation} \\
\addlinespace
\multicolumn{3}{@{}l}{\itshape Tensor products} \\[2pt]
$L(X_0, \dots, X_m; Z)$ & Space of continuous $(m+1)$-linear maps $X_0 \times \cdots \times X_m \to Z$ & \S\ref{subsec:tensor} \\
$\hat\otimes_\varepsilon$, $\|\cdot\|_\varepsilon$ & Injective tensor product of Banach spaces, injective norm & \S\ref{subsec:tensor} \\
$\hat\otimes_\pi$, $\|\cdot\|_\pi$ & Projective tensor product of Banach spaces, projective norm & \S\ref{subsec:tensor} \\
$J$ & Canonical map from the projective to the injective tensor product & \eqref{eq:J}, \eqref{eq:J2} \\
$T_0 \otimes_\pi \cdots \otimes_\pi T_m$ & Operator induced on projective tensor products by bounded operators $T_0, \dots, T_m$ & \S\ref{subsec:tensor} \\
\addlinespace
\multicolumn{3}{@{}l}{\itshape Multivectors, de Rham currents and flat chains} \\[2pt]
$\bigwedge_m \R^d$, $\bigwedge^m \R^d$ & Spaces of $m$-vectors and $m$-covectors of $\R^d$ & \S\ref{subsec:mass} \\
$\|\xi\|$, $\|\omega\|$ & Mass of an $m$-vector $\xi$; comass of an $m$-covector $\omega$ & \S\ref{subsec:mass} \\
$\calDDR_m(\R^d)$ & Space of de Rham $m$-currents on $\R^d$ (written in boldface, \eg $\boldsymbol{T}$) & \S\ref{subsec:flat_chains} \\
$\bM(\boldsymbol{T})$ & Mass of a de Rham current $\boldsymbol{T}$ & \eqref{eq:mass(T)} \\
$\|\boldsymbol{T}\|$, $\vec{\boldsymbol{T}}$ & Variation measure and orientation of a de Rham current $\boldsymbol{T}$ of finite mass & \S\ref{subsec:flat_chains} \\
$\calL^d \wedge \xi$ & The de Rham $m$-current $\omega \mapsto \int_{\R^d} \langle \xi, \omega \rangle \, d\calL^d$, for $\xi \in L^1(\R^d; \bigwedge_m \R^d)$ & \eqref{eq:Ldwedgexi} \\
$\boldsymbol{\partial}\boldsymbol{T}$ & Boundary of a de Rham current $\boldsymbol{T}$ & \S\ref{subsec:flat_chains} \\
$\bN(\boldsymbol{T})$ & Normal mass of a de Rham current $\boldsymbol{T}$ & \S\ref{subsec:flat_chains} \\
$\bN_m(\R^d)$ & Space of normal $m$-currents on $\R^d$ (support not assumed compact) & \S\ref{subsec:flat_chains} \\
$\|\omega\|_{\mathrm{flat}}$ & Flat norm $\max\{\|\omega\|_\infty, \|d\omega\|_\infty\}$ of a differential form $\omega$ & \S\ref{subsec:flat_chains} \\
$\bF(\boldsymbol{T})$ & Flat norm of a de Rham current $\boldsymbol{T}$ & \S\ref{subsec:flat_chains} \\
$\bF_m(\R^d)$ & Banach space of flat $m$-chains on $\R^d$ (support not assumed compact) & \S\ref{subsec:flat_chains} \\
$F_\# \boldsymbol{T}$ & Pushforward of a flat chain $\boldsymbol{T}$ by a Lipschitz map $F$ & \S\ref{subsec:flat_chains} \\
\addlinespace
\multicolumn{3}{@{}l}{\itshape Flat forms} \\[2pt]
$d\omega$ & Distributional exterior derivative of a form $\omega$ with distributional coefficients & \S\ref{subsec:flatforms} \\
$\bF^m(U)$ & Banach space of flat $m$-forms on an open set $U \subset \R^d$; for $U = \R^d$, the dual of $\bF_m(\R^d)$ & \S\ref{subsec:flatforms} \\
$F^\#\omega$ & Pullback of a flat form $\omega$ by a Lipschitz map $F$, adjoint to the pushforward $F_\#$ & \S\ref{subsec:flatforms} \\
\addlinespace
\multicolumn{3}{@{}l}{\itshape Lipschitz-free spaces} \\[2pt]
$(X, d, 0_X)$ & Pointed complete metric space, assumed separable from Section~\ref{sec:nuclear} on & \S\ref{subsec:LFspaces} \\
$\rmLip F$ & Lipschitz constant of a map $F$ & \S\ref{subsec:LFspaces} \\
$\rmLip_0(X)$ & Space of Lipschitz functions on $X$ vanishing at $0_X$, normed by $\rmLip$ & \S\ref{subsec:LFspaces} \\
$\rmLipb(X)$ & Space of bounded Lipschitz functions on $X$, normed by $\max\{\|\cdot\|_\infty, \rmLip\}$ & \S\ref{subsec:LFspaces} \\
$B_E$ & Closed unit ball of a Banach space $E$ & \S\ref{subsec:LFspaces} \\
$\delta_x$ & Evaluation functional at $x \in X$, regarded as an element of $\calF(X)$ or of $\calFb(X)$ depending on the context & \S\ref{subsec:LFspaces}, \S\ref{subsec:Lipb} \\
$\calF(X)$ & Lipschitz-free space over $X$, the canonical predual of $\rmLip_0(X)$ & \S\ref{subsec:LFspaces} \\
$\calF(F)$ & Operator $\calF(X) \to \calF(Y)$ induced by a Lipschitz map $F \colon X \to Y$, with $\delta_x \mapsto \delta_{F(x)} - \delta_{F(0_X)}$ & \S\ref{subsec:LFspaces} \\
$\calFb(X)$ & Canonical predual of $\rmLipb(X)$ & \S\ref{subsec:Lipb} \\
$\gamma^*$, $\gamma$ & The map $\varphi \mapsto \varphi - \varphi(0_X)$ from $\rmLipb(X)$ to $\rmLip_0(X)$, and its preadjoint $\gamma \colon \calF(X) \to \calFb(X)$ & \eqref{eq:gamma*} \\
$\calFb(F)$ & Operator $\calFb(X) \to \calFb(Y)$ induced by a Lipschitz map $F \colon X \to Y$, with $\delta_x \mapsto \delta_{F(x)}$ & \S\ref{subsec:Lipb} \\
$T_h$ & Element $\varphi \mapsto \int_{\R^d} h \varphi$ of $\calFb(\R^d)$ induced by $h \in L^1(\R^d)$ & \S\ref{subsec:Lipb} \\
$\rmdiv$ & Depending on the context: the operator $L^1(\R^d; \R^d) \to \calF(\R^d)$ (\S\ref{subsec:LFspaces}), the operator $L^1(\R^d; \R^d) \to \calFb(\R^d)$ (\S\ref{subsec:Lipb}), or the classical or distributional divergence & \\
\addlinespace
\multicolumn{3}{@{}l}{\itshape Metric currents} \\[2pt]
$\calD_m(X)$ & Banach space of metric $m$-currents on $X$ (no finite mass assumption) & \S\ref{subsec:metric} \\
$K_X$ & Product of the closed unit balls of $\rmLipb(X)$ and of $m$ copies of $\rmLip_0(X)$, each with its weak$^*$ topology & \eqref{eq:KX} \\
$\calM_m(X)$ & Space of metric $m$-currents of finite mass & \S\ref{subsec:metric} \\
$\|T\|$, $\calM(T)$ & Mass measure and mass of a metric current $T \in \calM_m(X)$ & \S\ref{subsec:metric} \\
$\calDnucl_m(X)$ & Space of nuclear metric $m$-currents & \S\ref{subsec:metric} \\
$\calFnucl$ & Norm on $\calDnucl_m(X)$ (quotient of the projective norm) & \S\ref{subsec:metric} \\
$\llbracket \xi \rrbracket$ & Nuclear metric current associated with $\xi$: the current of Theorem~\ref{thm:xi-nuclear} for $\xi \in L^1(\R)$, and $\Upsilon_m(\calL^d \wedge \xi)$ for $\xi \in L^1(\R^d; \bigwedge_m \R^d)$ & \eqref{eq:[[xi]]} \\
$\partial T$ & Boundary of a metric current $T$ & \S\ref{subsec:boundary} \\
$\calN(T)$ & Normal mass of a metric current $T$ & \S\ref{subsec:boundary} \\
$\calN_m(X)$ & Space of normal metric $m$-currents & \S\ref{subsec:boundary} \\
$F_\# T$ & Pushforward of a metric current $T$ by a Lipschitz map $F$ & Prop.~\ref{prop:pushforward-nuclear} \\
$\tau_h$ & Translation $x \mapsto x + h$ of $\R^d$ & \eqref{eq:convol} \\
$T * \rho_\varepsilon$ & Convolution of a metric current $T \in \calD_m(\R^d)$ with $\rho_\varepsilon$ & \eqref{eq:convol} \\
$C_m(T)$ & de Rham $m$-current associated with a metric $m$-current $T$ (comparison map) & \S\ref{subsec:metric2FF} \\
\addlinespace
\multicolumn{3}{@{}l}{\itshape Product space and the operator $\Upsilon_m$} \\[2pt]
$\boldx = (x^{(0)}, \dots, x^{(m)})$ & Typical point of $(\R^d)^{m+1}$; $x^{(k)}_i$ is the $i$-th coordinate of $x^{(k)}$ & \S\ref{subsec:Hmd} \\
$\operatorname{pr}_k$ & Projection $(\R^d)^{m+1} \to \R^d$ onto the $k$-th factor, $0 \leq k \leq m$ & \S\ref{subsec:Hmd} \\
$\bH^{m,d}$ & Flat $m$-forms $\omega$ on $(\R^d)^{m+1}$ of type $(0, 1, \dots, 1)$ with $d\omega$ of type $(1, \dots, 1)$; dual of $\calFb(\R^d) \hat\otimes_\pi \calF(\R^d)^{\hat\otimes_\pi m}$ & \S\ref{subsec:Hmd} \\
$\Delta_m$ & Diagonal map $x \mapsto (x, \dots, x)$ from $\R^d$ to $(\R^d)^{m+1}$ & \S\ref{subsec:Upsilon} \\
$\Delta_m^\#$ & Pullback by $\Delta_m$, restricted to $\bH^{m,d} \to \bF^m(\R^d)$ & \eqref{eq:Deltasharp} \\
$\Upsilon_m$ & Preadjoint of $\Delta_m^\#$, mapping a flat $m$-chain to the associated nuclear metric $m$-current & \S\ref{subsec:Upsilon} \\
\addlinespace
\multicolumn{3}{@{}l}{\itshape Proof of Theorem~\ref{thm:DeltaSharpSurjective}} \\[2pt]
$(\calH_m)$ & Induction hypothesis: solvability of $\Delta_m^\# \eta = \omega$ with the bounds~\eqref{eq:bounds} & \S\ref{sec:proofDelta} \\
$\|f\|_{\mathrm{BMO}}$ & Bounded mean oscillation seminorm of a locally integrable function $f$ & \S\ref{sec:proofDelta} \\
$\|D\beta\|_{\mathrm{BMO}}$ & Maximum of the $\mathrm{BMO}$ seminorms of the first-order partial derivatives of the coefficients of $\beta$ & \S\ref{sec:proofDelta} \\
$\Sigma(\boldx)$ & The $m$-vector $\frac{1}{m!}(x^{(1)} - x^{(0)}) \wedge \cdots \wedge (x^{(m)} - x^{(0)})$ of the simplex with vertices $x^{(0)}, \dots, x^{(m)}$ & \eqref{eq:def_Sigma} \\
$\overline\omega(\boldx)$ & Average of $\omega$ over the parametrized simplex with vertices $x^{(0)}, \dots, x^{(m)}$ & \S\ref{subsec:naive} \\
$W(x,t)$ & Regularization $\int_{\R^d}\rho(z)\omega(x-tz)\,dz$ of $\omega$ at scale $t \in \R$ & \eqref{eq:defW} \\
$\delta(\boldx)$ & Distance from $\boldx$ to the diagonal $\Delta_m(\R^d)$ & \eqref{eq:defdelta} \\
$\bar{\boldx}$ & Barycenter $(x^{(0)} + \cdots + x^{(m)})/(m+1)$ of $\boldx$ & \eqref{eq:defdelta} \\
$\Omega(\boldx)$ & The $m$-covector $W(\bar{\boldx}, \delta(\boldx))$ & \eqref{eq:defOmega} \\
$\Psi_0$, $\Psi$ & Potential $\langle \Sigma, \Omega \rangle$ and its truncation near the diagonal & \eqref{eq:defPsi0}, \eqref{eq:defPsi} \\
$L_0$ & Length scale $\|\omega\|_\infty / (\|D\omega\|_{\mathrm{BMO}} + \|d\omega\|_\infty)$ of the truncation & \S\ref{sec:proofDelta} \\
\addlinespace
\multicolumn{3}{@{}l}{\itshape Integral currents} \\[2pt]
$\calI_m(X)$ & Group of integral metric $m$-currents & \S\ref{subsec:integral-currents} \\
$\calF_{\Z}$ & Integral flat norm & \S\ref{subsec:nuclear-compactness} \\
\end{longtable}

\section{AI disclosure}
\label{appendix:B}
The theory developed in this paper, and in particular the definition of nuclear currents, is due to the authors.
AI tools were used in two ways.
First, for routine assistance: editing, proofreading, and searching the mathematical literature.
Second, and more substantially, in developing mathematical proofs, particularly the proof of Theorem~\ref{thm:DeltaSharpSurjective}.
The authors used an LLM to produce a proof in the special case $m = 1$, starting from their own idea of how to proceed.
The decomposition Lemma~\ref{lem:52} was suggested by the LLM and was critical to the final argument.
The authors extended the proof to general $m$ by induction.
They subsequently simplified the argument and cleaned up the presentation.
AI tools also assisted in developing the alternative proof of the top-dimensional flat chain conjecture presented in~\S\ref{subsec:FCC}.
It goes without saying that the authors take full responsibility for the correctness of all results and proofs.

We also wish to clarify that neither of us is among the anonymous colleagues referred to in the ``Release statement'' of Alberti, Bellettini, Marchese and Tak\'a\v{c}~\cite{ABMT26}, and that we do not know their identities.
\printbibliography

@book{Ryan2002,
  author    = {Ryan, R. A.},
  title     = {Introduction to Tensor Products of Banach Spaces},
  series    = {Springer Monographs in Mathematics},
  publisher = {Springer London},
  year      = {2002},
  doi       = {10.1007/978-1-4471-3903-4}
}

@book{Federer1969,
  author    = {Federer, H.},
  title     = {Geometric Measure Theory},
  series    = {Die Grundlehren der mathematischen Wissenschaften},
  volume    = {153},
  publisher = {Springer-Verlag},
  address   = {New York},
  year      = {1969},
}

@article{Lang2011,
  author  = {Lang, U.},
  title   = {Local currents in metric spaces},
  journal = {J. Geom. Anal.},
  volume  = {21},
  number  = {3},
  pages   = {683--742},
  year    = {2011},
  doi     = {10.1007/s12220-010-9164-x},
}

@article{AmbrosioKirchheim2000,
  author  = {Ambrosio, L. and Kirchheim, B.},
  title   = {Currents in metric spaces},
  journal = {Acta Math.},
  volume  = {185},
  number  = {1},
  pages   = {1--80},
  year    = {2000},
  doi     = {10.1007/BF02392711},
}

@book{Whitney1957,
  author    = {Whitney, H.},
  title     = {Geometric Integration Theory},
  publisher = {Princeton University Press},
  address   = {Princeton, NJ},
  year      = {1957},
}

@misc{Takac2025,
  author = {Tak\'a\v{c}, J.},
  title  = {Failure of {L}ang's Flat Chain Conjecture and non-regularity of the prescribed {J}acobian equation},
  year   = {2025},
  eprint = {2506.13718},
  archivePrefix = {arXiv},
  primaryClass  = {math.FA},
  note          = {Preprint}
}

@article{GodefroyKalton2003,
  author  = {Godefroy, G. and Kalton, N. J.},
  title   = {Lipschitz-free {B}anach spaces},
  journal = {Studia Math.},
  volume  = {159},
  number  = {1},
  pages   = {121--141},
  year    = {2003},
}

@article{GodefroyOzawa2014,
  author  = {Godefroy, G. and Ozawa, N.},
  title   = {Free {B}anach spaces and the approximation properties},
  journal = {Proc. Amer. Math. Soc.},
  volume  = {142},
  number  = {5},
  pages   = {1681--1687},
  year    = {2014},
}

@article{bouafia2026another,
  author  = {Bouafia, P. and De Pauw, Th.},
  title   = {Another simple proof of the 1-dimensional flat chain conjecture},
  journal = {J. Funct. Anal.},
  year    = {2026},
  month   = sep,
  % volume  = {},
  % number  = {},
  eid     = {111672},
  doi     = {10.1016/j.jfa.2026.111672}
}

@article{cuth2017isometric,
  author  = {C{\'u}th, M. and Kalenda, O. F. K. and Kaplick{\'y}, P.},
  title   = {Isometric representation of {L}ipschitz-free spaces over convex domains in finite-dimensional spaces},
  journal = {Mathematika},
  volume  = {63},
  number  = {2},
  pages   = {538--552},
  year    = {2017},
  doi     = {10.1112/S0025579317000031},
  url     = {https://doi.org/10.1112/S0025579317000031}
}

@article{godefroy2018some,
  author  = {Godefroy, G. and Lerner, N.},
  title   = {Some natural subspaces and quotient spaces of {$L^1$}},
  journal = {Adv. Oper. Theory},
  volume  = {3},
  number  = {1},
  pages   = {61--74},
  year    = {2018},
  doi     = {10.22034/aot.1702-1124}
}

@misc{depauw2026divergence,
  author        = {De Pauw, Th.},
  title         = {On divergence operators: free space and vanishing charges},
  year          = {2026},
  eprint        = {2603.18441},
  archivePrefix = {arXiv},
  primaryClass  = {math.AP},
  note          = {Preprint},
  doi           = {10.48550/arXiv.2603.18441}
}

@book{weaver2018lipschitz,
  author    = {Weaver, N.},
  title     = {Lipschitz Algebras},
  edition   = {2},
  publisher = {World Scientific Publishing Co. Pte. Ltd.},
  address   = {Hackensack, NJ},
  year      = {2018}
}

@book{Treves1967,
  author    = {Tr{\`e}ves, F.},
  title     = {Topological Vector Spaces, Distributions and Kernels},
  publisher = {Academic Press},
  address   = {New York},
  year      = {1967},
  series    = {Pure and Applied Mathematics},
  volume    = {25}
}

@book{megginson1998introduction,
  author    = {Megginson, R. E.},
  title     = {An Introduction to Banach Space Theory},
  series    = {Graduate Texts in Mathematics},
  volume    = {183},
  publisher = {Springer-Verlag},
  address   = {New York},
  year      = {1998},
  isbn      = {978-0-387-98431-6},
  doi       = {10.1007/978-1-4612-0603-3}
}

@article{FF60,
  author  = {Federer, H. and Fleming, W. H.},
  title   = {Normal and integral currents},
  journal = {Ann. of Math. (2)},
  volume  = {72},
  number  = {3},
  pages   = {458--520},
  year    = {1960},
  doi     = {10.2307/1970227}
}

@article{Sch16,
  author  = {Schioppa, A.},
  title   = {Metric currents and {A}lberti representations},
  journal = {J. Funct. Anal.},
  volume  = {271},
  number  = {11},
  pages   = {3007--3081},
  year    = {2016},
  doi     = {10.1016/j.jfa.2016.08.022}
}

@article{MM26,
  author  = {Marchese, A. and Merlo, A.},
  title   = {A simple proof of the $1$-dimensional flat chain conjecture},
  journal = {Adv. Calc. Var.},
  volume  = {19},
  number  = {1},
  pages   = {61--69},
  year    = {2026},
  doi     = {10.1515/acv-2025-0025}
}

@article{DPR16,
  author  = {De Philippis, G. and Rindler, F.},
  title   = {On the structure of {$\mathscr{A}$}-free measures and applications},
  journal = {Ann. of Math. (2)},
  volume  = {184},
  number  = {3},
  pages   = {1017--1039},
  year    = {2016},
  doi     = {10.4007/annals.2016.184.3.10}
}

@article{ABM25,
  author  = {Alberti, G. and Bate, D. and Marchese, A.},
  title   = {On the closability of differential operators},
  journal = {J. Funct. Anal.},
  volume  = {289},
  number  = {7},
  pages   = {Paper No. 111029},
  year    = {2025},
  doi     = {10.1016/j.jfa.2025.111029}
}

@misc{ARB25,
  author        = {Arroyo-Rabasa, A. and Bouchitt{\'e}, G.},
  title         = {Structural properties of one-dimensional metric currents:
                   {SBV}-representations, connectedness and the flat chain
                   conjecture},
  year          = {2025},
  eprint        = {2508.08212},
  archivePrefix = {arXiv},
  primaryClass  = {math.MG},
  note          = {Preprint}
}

@misc{BCTVW25,
  author        = {Bate, D. and Caputo, E. and Tak{\'a}{\v{c}}, J.
                   and Valentine, Ph. and Wald, P.},
  title         = {Structure of metric $1$-currents: approximation by normal
                   currents and representation results},
  year          = {2025},
  eprint        = {2508.08017},
  archivePrefix = {arXiv},
  primaryClass  = {math.MG},
  note          = {Preprint}
}

@article{PankkaSoultanis2020,
  author  = {Pankka, P. and Soultanis, E.},
  title   = {Metric currents and polylipschitz forms},
  journal = {Calc. Var. Partial Differential Equations},
  volume  = {59},
  number  = {2},
  year    = {2020},
  pages   = {Paper No. 76, 38},
  issn    = {0944-2669},
  doi     = {10.1007/s00526-020-01741-5},
  eprint  = {1902.06106},
  archivePrefix = {arXiv}
}

@article{DePauwCompactness,
  author  = {De Pauw, Th.},
  title   = {Quantified compactness in {Lipschitz}-free spaces of $[-1,1]^n$},
  journal = {Trans. Amer. Math. Soc.},
  year    = {2026},
  doi     = {10.1090/tran/9782},
  note    = {Published electronically September 14, 2026}
}

@book{BottTu1982,
  author    = {Bott, R. and Tu, L. W.},
  title     = {Differential Forms in Algebraic Topology},
  series    = {Graduate Texts in Mathematics},
  volume    = {82},
  publisher = {Springer-Verlag},
  address   = {New York},
  year      = {1982},
  doi       = {10.1007/978-1-4757-3951-0}
}

@article{BourgainBrezis2003,
  author  = {Bourgain, J. and Brezis, H.},
  title   = {On the equation {$\operatorname{div} Y = f$} and application to control of phases},
  journal = {J. Amer. Math. Soc.},
  volume  = {16},
  number  = {2},
  pages   = {393--426},
  year    = {2003},
  doi     = {10.1090/S0894-0347-02-00411-3}
}

@article{McMullen1998,
  author  = {McMullen, C. T.},
  title   = {Lipschitz maps and nets in {E}uclidean space},
  journal = {Geom. Funct. Anal.},
  volume  = {8},
  number  = {2},
  pages   = {304--314},
  year    = {1998},
  doi     = {10.1007/s000390050058}
}

@article{Godefroy2015survey,
  author  = {Godefroy, G.},
  title   = {A survey on {L}ipschitz-free {B}anach spaces},
  journal = {Comment. Math.},
  volume  = {55},
  number  = {2},
  year    = {2015},
  pages   = {89--118},
  doi     = {10.14708/cm.v55i2.1104}
}

@book{FrizHairer2014,
  author    = {Friz, P. K. and Hairer, M.},
  title     = {A Course on Rough Paths: With an Introduction to Regularity Structures},
  series    = {Universitext},
  publisher = {Springer, Cham},
  year      = {2014},
  doi       = {10.1007/978-3-319-08332-2}
}

@article{Bouafia-FractionalCurrents,
  author  = {Bouafia, P.},
  title   = {Fractional currents and {Y}oung geometric integration},
  journal = {Ann. Sc. Norm. Super. Pisa Cl. Sci. (5)},
  year    = {2026},
  note    = {Published online April 2026},
  eprint  = {2503.09298},
  archivePrefix = {arXiv}
}

@misc{Bouafia-NonAbsolute,
  author        = {Bouafia, P.},
  title         = {Non-absolute integration and application to {Y}oung geometric integration},
  year          = {2026},
  eprint        = {2602.09151},
  archivePrefix = {arXiv},
  primaryClass  = {math.FA},
  doi           = {10.48550/arXiv.2602.09151},
  note          = {Preprint}
}

@article{Zust2011,
  author  = {Z{\"u}st, R.},
  title   = {Integration of {H}{\"o}lder forms and currents in snowflake spaces},
  journal = {Calc. Var. Partial Differential Equations},
  volume  = {40},
  number  = {1--2},
  pages   = {99--124},
  year    = {2011},
  doi     = {10.1007/s00526-010-0335-y},
  eprint  = {0811.1237},
  archivePrefix = {arXiv},
  primaryClass  = {math.FA}
}

@book{Grafakos2014Modern,
  author    = {Grafakos, L.},
  title     = {Modern {F}ourier Analysis},
  edition   = {2},
  series    = {Graduate Texts in Mathematics},
  volume    = {250},
  publisher = {Springer, New York},
  year      = {2009},
  doi       = {10.1007/978-0-387-09434-2},
}

@article{Morgan1988,
  author  = {Morgan, F.},
  title   = {Area-minimizing surfaces, faces of {G}rassmannians, and calibrations},
  journal = {Amer. Math. Monthly},
  volume  = {95},
  number  = {9},
  year    = {1988},
  pages   = {813--822},
}

@book{deRham1984,
  author    = {de Rham, G.},
  title     = {Differentiable Manifolds: Forms, Currents, Harmonic Forms},
  series    = {Grundlehren der mathematischen Wissenschaften},
  volume    = {266},
  publisher = {Springer-Verlag, Berlin},
  year      = {1984},
  doi       = {10.1007/978-3-642-61752-2},
}

@misc{ABMT26,
  author        = {Alberti, G. and Bellettini, M.
                   and Marchese, A. and Tak{\'a}{\v{c}}, J.},
  title         = {Non-flat metric currents in {E}uclidean spaces},
  year          = {2026},
  eprint        = {2612.13549},
  archivePrefix = {arXiv},
  primaryClass  = {math.AP},
  note          = {Preprint}
}

@article{BNS19,
  author  = {Bru{\`e}, E. and Nguyen, Q.-H. and Stefani, G.},
  title   = {A maximal function characterisation of absolutely continuous measures and {S}obolev functions},
  journal = {Atti Accad. Naz. Lincei Rend. Lincei Mat. Appl.},
  volume  = {30},
  number  = {3},
  pages   = {599--614},
  year    = {2019},
  doi     = {10.4171/RLM/862}
}

@book{Grafakos2014Classical,
  author    = {Grafakos, L.},
  title     = {Classical {F}ourier Analysis},
  edition   = {3},
  series    = {Graduate Texts in Mathematics},
  volume    = {249},
  publisher = {Springer, New York},
  year      = {2014},
  doi       = {10.1007/978-1-4939-1194-3}
}

@article{Godefroy2015extensions,
  author  = {Godefroy, G.},
  title   = {Extensions of {L}ipschitz functions and {G}rothendieck's bounded approximation property},
  journal = {North-West. Eur. J. Math.},
  volume  = {1},
  pages   = {29--36},
  year    = {2015},
}

@article{Kirchheim1994,
  author  = {Kirchheim, B.},
  title   = {Rectifiable metric spaces: local structure and regularity of the {H}ausdorff measure},
  journal = {Proc. Amer. Math. Soc.},
  volume  = {121},
  number  = {1},
  pages   = {113--123},
  year    = {1994},
  doi     = {10.1090/S0002-9939-1994-1189747-7},
}

@article{AmbrosioSchmidt2013,
  author  = {Ambrosio, L. and Schmidt, T.},
  title   = {Compactness results for normal currents and the {P}lateau problem in dual {B}anach spaces},
  journal = {Proc. Lond. Math. Soc.},
  series  = {3},
  volume  = {106},
  number  = {5},
  pages   = {1121--1142},
  year    = {2013},
  doi     = {10.1112/plms/pds066},
}

@article{Wenger2011,
  author  = {Wenger, S.},
  title   = {Compactness for manifolds and integral currents with bounded diameter and volume},
  journal = {Calc. Var. Partial Differential Equations},
  volume  = {40},
  pages   = {423--448},
  year    = {2011},
  eprint  = {0809.3257},
  archivePrefix = {arXiv},
}

@article{Wenger2014,
  author  = {Wenger, S.},
  title   = {{P}lateau's problem for integral currents in locally non-compact metric spaces},
  journal = {Adv. Calc. Var.},
  volume  = {7},
  pages   = {227--240},
  year    = {2014},
  eprint  = {1203.5330},
  archivePrefix = {arXiv},
}

\end{document}